\documentclass{article}
\usepackage{graphicx}
\usepackage{amsthm,amsmath,amsfonts,amssymb}
\usepackage[a4paper, margin=1in]{geometry}
\usepackage{enumitem}
\usepackage{dsfont}
\usepackage{subcaption}
\usepackage{xcolor}
\usepackage{hyperref}
\hypersetup{
    colorlinks=true,
    linkcolor=blue,
    filecolor=magenta,
    urlcolor=cyan,
    pdftitle={Cycle statistics of butterfly permutations},
    }
\usepackage{tikz}
\usetikzlibrary{positioning}
\usetikzlibrary{backgrounds}
\usepackage{pgfplots}
\pgfplotsset{compat=1.17}

\usepackage{cleveref}

\def\V#1{{\mathbf #1}}

\def\Bern{\operatorname{Bern}}
\def\Unif{\operatorname{Unif}}
\def\Haar{\operatorname{Haar}}
\def\Var{\operatorname{Var}}
\def\P{\mathbb{P}}
\def\E{\mathbb{E}}

\def\B{\operatorname{B}}
\def\Binom{\operatorname{Bin}}

\DeclareMathOperator*{\argmax}{arg\,max}

\newcommand{\figorbox}[2]{\IfFileExists{#2}{\includegraphics[width=#1]{#2}}{\fbox{\parbox[c][#1][c]{\dimexpr#1-2\fboxsep-2\fboxrule\relax}{\centering\footnotesize\color{red}\texttt{\detokenize{#2}}}}}}
\newtheorem{theorem}{Theorem}[section]
\newtheorem{lemma}[theorem]{Lemma}
\newtheorem{proposition}[theorem]{Proposition}
\newtheorem{corollary}[theorem]{Corollary}

\theoremstyle{remark}
\newtheorem{remark}[theorem]{Remark}
\newtheorem{example}[theorem]{Example}
\AddToHook{env/lemma/begin}{\crefalias{theorem}{lemma}}
\AddToHook{env/proposition/begin}{\crefalias{theorem}{proposition}}
\AddToHook{env/corollary/begin}{\crefalias{theorem}{corollary}}
\AddToHook{env/remark/begin}{\crefalias{theorem}{remark}}
\AddToHook{env/example/begin}{\crefalias{theorem}{example}}

\allowdisplaybreaks

\title{Cycle statistics of butterfly permutations}
\author{John Peca-Medlin\thanks{Department of Mathematics, University of California, San Diego, \href{mailto:jpecamedlin@ucsd.edu}{jpecamedlin@ucsd.edu}}\and Chenyang Zhong\thanks{Department of Industrial Engineering and Operations Research, University of California, Berkeley, \href{mailto:cyzhong@berkeley.edu}{cyzhong@berkeley.edu}}}
\date{}

\begin{document}

\maketitle

\begin{abstract}
Butterfly permutations are generated by cyclic block shifts on a rooted tree, and in the binary case they arise from Gaussian elimination with partial pivoting (GEPP) on random butterfly matrices. For prime arity $p$, they form a $p$-Sylow subgroup of $S_{p^n}$, so the cycle statistics of a uniform butterfly permutation are those of a uniform element of any $p$-Sylow subgroup. GEPP counts the cycles of a permutation through its pivot movements, and running it on the block structure shows how the cycles split level by level, which for iid labels gives exact recursions and a branching process for the cycles. For uniform labels, the number of cycles is a Bienaym\'e--Galton--Watson process, as in the orbit tree of Ab\'ert and Vir\'ag, and we describe its non-Gaussian limit, which, up to scaling, is the centralizer limit law of P\'alfy and Szalay. For biased binary labels, which give a Mallows measure, the cycles form a branching process with infinitely many types and a reducible mean matrix. We find the exact growth of the cycle count and its limit law, with two phase transitions in the bias. Between them, the growth comes from cycles of arbitrarily large type and the limit is positive almost surely, while otherwise the limit has an atom at zero. We find an explicit eigenvector of the mean matrix and show that the normalized number of cycles converges to the limit of the corresponding martingale. We also study fixed points and the shortest, typical and longest cycles.
\end{abstract}

\medskip

\tableofcontents

\section{Introduction}

For a permutation $\pi \in S_N$, let $C_k(\pi)$ denote the number of cycles of length $k$ in its disjoint cycle decomposition, and write
\[
C(\pi) = \sum_{k=1}^N C_k(\pi)
\]
for the total number of cycles. For permutations picked uniformly at random from $S_N$, the cycle structure is well understood. By Goncharov's central limit theorem (see, e.g., \cite[\S 5.1.1]{Sachkov} and \cite{Durrett_2010}), the number of cycles has mean and variance of order $\log N$ and a Gaussian limit, and the counts $C_k$ of cycles of fixed lengths converge jointly to independent Poisson random variables \cite{Goncharov,mukherjee}. At the other end, the longest cycles have length of order $N$, and their lengths divided by $N$ converge to the Poisson--Dirichlet law $\mathrm{PD}(1)$ \cite{arratia2003logarithmic}.

\begin{figure}[t]
    \centering
    \subcaptionbox{$\Unif(\B_{n,s}^{(2)})$\label{fig:s bin permuton}}{\figorbox{0.235\textwidth}{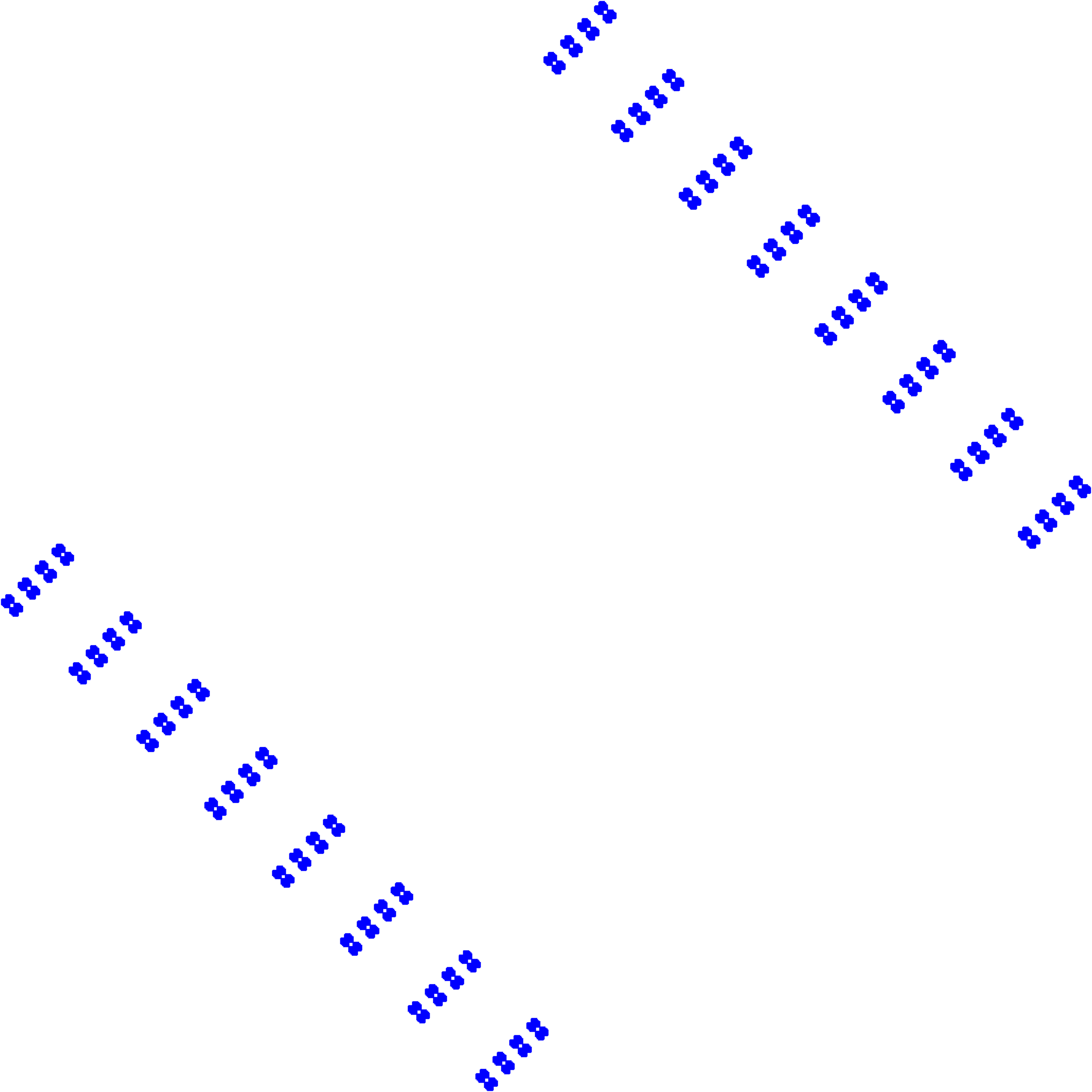}}
    \hfill
    \subcaptionbox{$\Unif(\B_n^{(2)})$\label{fig:ns bin permuton}}{\figorbox{0.235\textwidth}{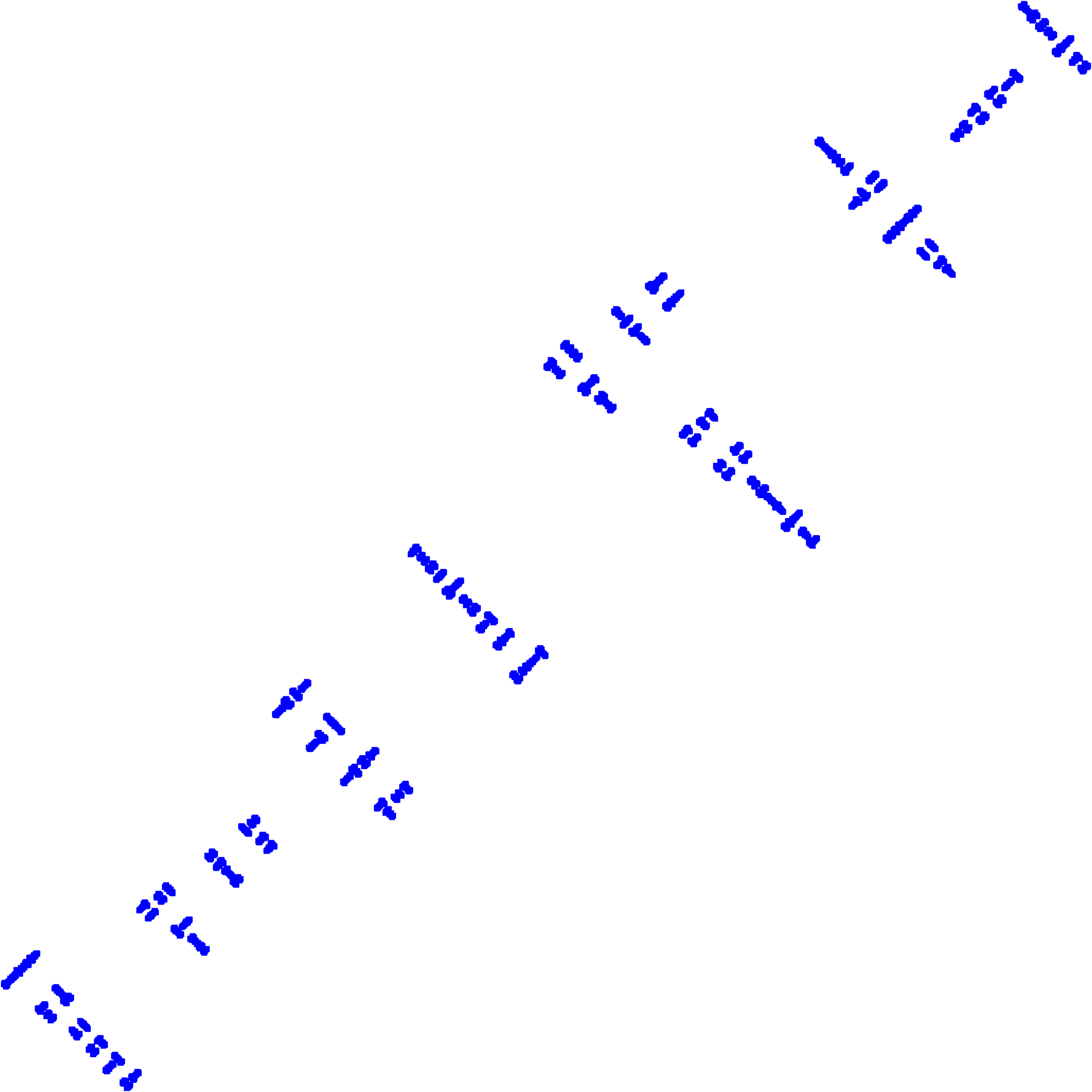}}
    \hfill
    \subcaptionbox{$\Unif(\B_{n}^{(3)})$\label{fig:ns tern permuton}}{\figorbox{0.235\textwidth}{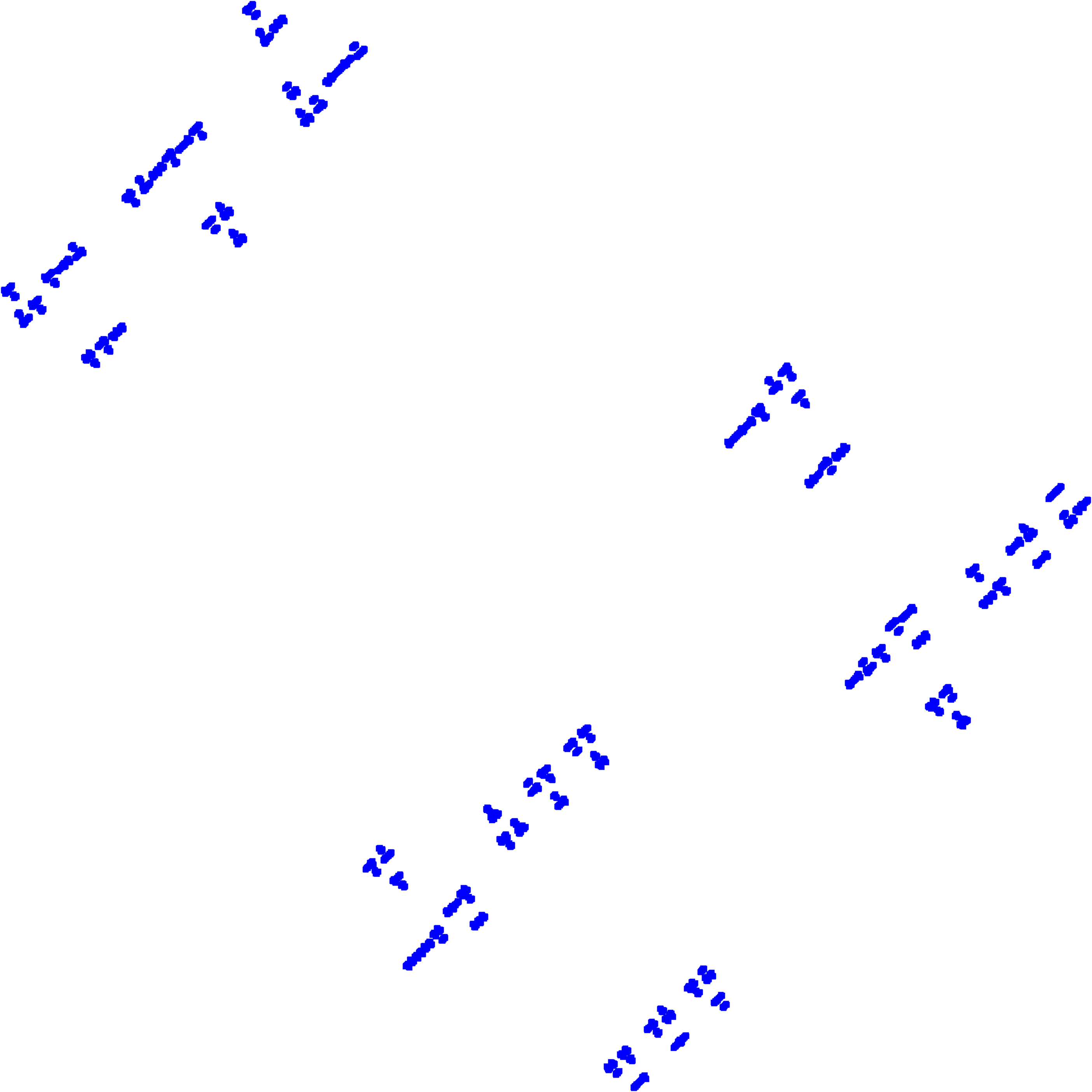}}
    \hfill
    \subcaptionbox{$\operatorname{Separable}(N)$\label{fig:sep permuton}}{\figorbox{0.235\textwidth}{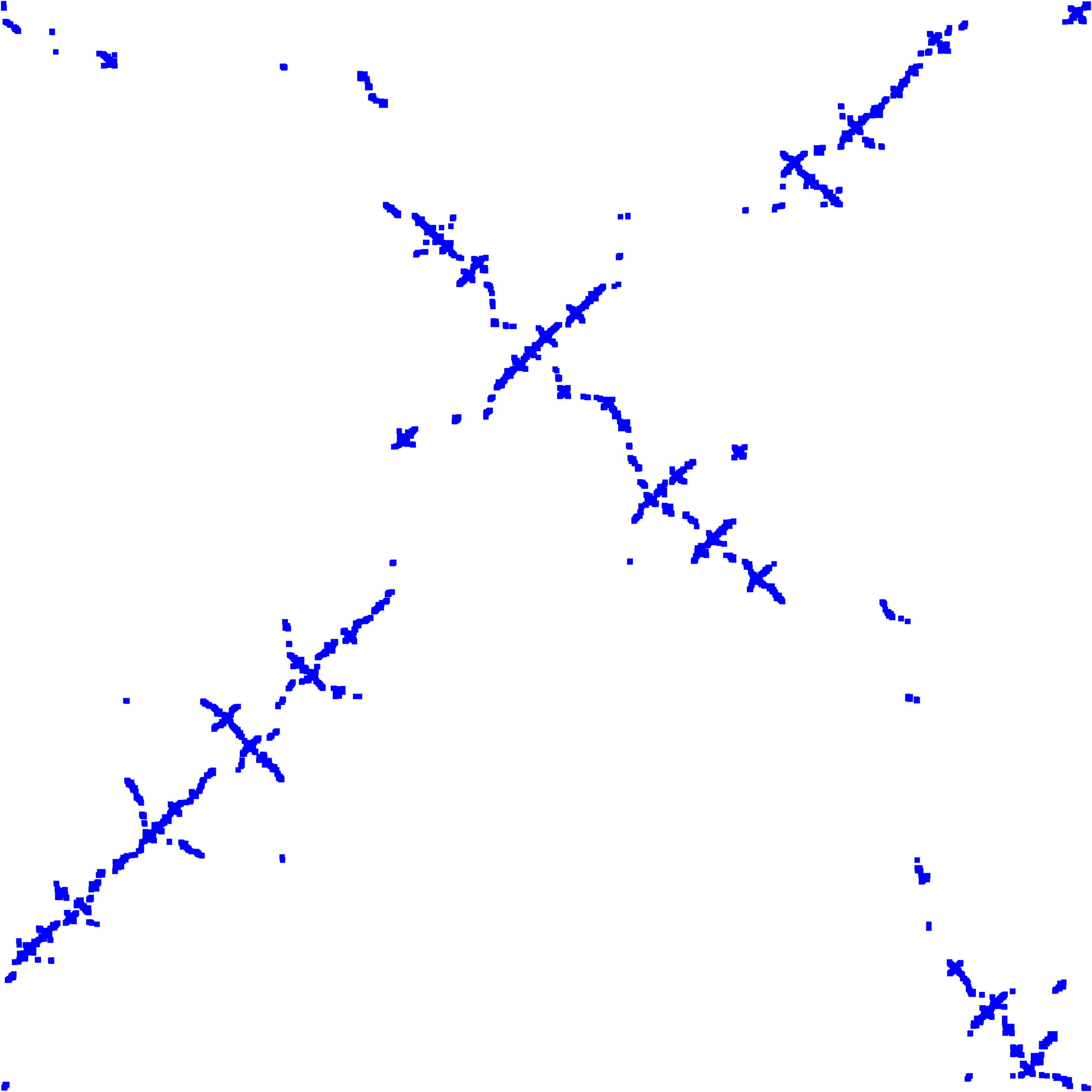}}
    \caption{Diagrams $\{(j,\pi(j))/N\}$ for (a) simple binary and (b) general binary butterfly permutations of size $N = 2^{14}$, (c) a general ternary butterfly permutation of size $N = 3^9$, and (d) a uniform separable permutation of size $N = 2^{14}$.}
    \label{fig:permutons}
\end{figure}

In this paper, we study the cycle structure of \textit{butterfly permutations}. These are the elements of the iterated wreath product $C_m \wr \cdots \wr C_m$, built by cyclically shifting blocks at each vertex of a regular rooted tree. For prime $m = p$ they form a $p$-Sylow subgroup of $S_{p^n}$. For $m = 2$, they also arise as the permutations that Gaussian elimination with partial pivoting (GEPP) produces on random butterfly matrices \cite{P24,pz_lis,kenji}. We look at the total number of cycles, the number of fixed points and of cycles of fixed lengths, and the distribution of cycle lengths on a logarithmic scale, both for uniform labels and for iid labels with a general law. \Cref{fig:permutons} shows diagrams $\{(j,\pi(j))/N : j \in [N]\} \subset [0,1]^2$ of random butterfly permutations $\pi \in S_N$, next to a uniform separable permutation (see \Cref{sec: separable}).

We briefly describe the construction here, since the results below use its notation, and give the details in \Cref{sec: butterfly perms}. Fix $m \ge 2$, let $C_m = \mathbb Z/m\mathbb Z$, and write $\zeta_m = (1\ 2\ \cdots\ m)$. A butterfly permutation of size $N = m^n$ is determined by labels $x_{\V v} \in C_m$ at the vertices $\V v$ of depth less than $n$ in the rooted $m$-ary tree. Write the label vector as $\V x = (\V x_1,\ldots,\V x_m,t)$, where $t = x_\varnothing$ is the root label and $\V x_j$ holds the labels on the subtree of the $j$th child of the root. Then
\begin{equation}
\label{eq: butterfly recursion}
\pi(\V x) = \left(\zeta_m^{t} \otimes \mathbf{1}_{m^{n-1}}\right) \cdot \bigoplus_{j=1}^m\pi(\V x_j), \qquad \pi_0 = \V 1_1,
\end{equation}
where $\oplus$ and $\otimes$ are the direct sum and Kronecker product of permutation matrices (\Cref{sec: notation}). The root label cyclically shifts the $m$ child blocks, and the other labels act within them. In the binary case, $t = 0$ gives a direct sum and $t = 1$ a skew sum, so $\pi(\V x)$ is the separable permutation of the perfect binary tree with these $\oplus/\ominus$ labels (\Cref{fig:sep_binary_tree}). These permutations form the group $\B_n^{(m)} \cong C_m \wr \cdots \wr C_m$, which for prime $m = p$ is a $p$-Sylow subgroup of $S_{p^n}$. We write $\pi_n \sim \B_n^{(m)}(\eta)$ when the labels are iid with law $\eta$ on $C_m$, so that uniform labels give $\Unif(\B_n^{(m)})$, and we write $\eta^{*k}$ for the $k$-fold convolution of $\eta$. Using one infinite labeled tree for every $n$ couples the $\pi_n$, and we then say they are \textit{coupled by the generating tree}, with $\pi_{n+1}$ obtained from $\pi_n$ by revealing the labels at depth $n$. We also define there the \textit{simple} butterfly permutations, which use one label per level and form the subgroup $\B_{n,s}^{(m)}$.

Tur\'an asked about the order of a random element of a Sylow $p$-subgroup of $S_{p^n}$. P\'alfy and Szalay \cite{PS83} studied this question and conjectured the growth exponent of the order, and Ab\'ert and Vir\'ag \cite{Abert_Virag_2005} later proved their conjecture. Cycle statistics are conjugation invariant, so a uniform butterfly permutation is a concrete model for a uniform element of \textit{any} $p$-Sylow subgroup, and its tree structure gives exact recursions. For $p = 2$, reversing the order of the bits also identifies $\B_n^{(2)}$ with the invertible T-functions used to build stream ciphers \cite{KlimovShamir2002}, so our results also describe the cycles of a uniformly random invertible T-function (\Cref{rmk: t-functions}).

We can also ask how far the logarithmic picture for uniform permutations extends under wreath products. For a single wreath product $\Gamma \wr S_k$ with $\Gamma$ fixed, the number of cycles of a uniform element is a sum of iid cycle counts from $\Gamma$, with one term for each cycle of a uniform element of $S_k$ (see Diaconis and Tung \cite{Diaconis_Tung_2024}). The mean and variance are then still logarithmic as $k \to \infty$, with a Gaussian limit. Butterfly permutations instead grow by adding wreath factors, $\B_{n+1}^{(p)} = \B_n^{(p)} \wr C_p$, where now the outer group is fixed and the inner group grows. The number of cycles then grows polynomially in the permutation size, with a non-Gaussian limit.

In the binary case, we also bias the labels. Take each label to be $0$, a direct sum $\oplus$, with probability $q = \eta(0)$, and $1$, a skew sum $\ominus$, otherwise. This iid label model is a Mallows measure on the Sylow subgroup $\B_n^{(2)}$. For $0 < q < 1$, its probabilities are proportional to $\theta^{\ell(\pi)}$ with $\theta = (1-q)/q$, where $\ell$ is the word length for the generators that swap the two subtrees at a single vertex (\Cref{prop: mallows}). As $q$ goes from $1$ to $0$, it moves from the identity through the uniform measure ($q = 1/2$) to the reverse permutation, just as the Mallows measure with Kendall's tau does on $S_N$ \cite{mallows1957non,diaconis1988group}. The cycle structure of Mallows permutations on $S_N$ has been studied in \cite{gladkich2018cycle,mukherjee,he2023cycles}, so the biased model brings this question to the Sylow subgroups. Products of independent label fields now have a different bias, and the number of cycles becomes a branching process with infinitely many types (\Cref{thm: intro biased}). The types are the cycle lengths, which can only grow, and for a whole interval of biases the growth comes from the cycles that keep getting longer.

This work started from numerical linear algebra. If GEPP applied to $A \in \mathbb R^{n\times n}$ produces the factorization $P_\pi A = LU$, then the number of pivot movements $\Pi(A)$ satisfies $\Pi(A) = n - C(\pi)$ \cite{P24}. Pivot movements can take up a large share of the runtime of GEPP \cite{baboulin}, and the number of cycles of the GEPP permutation tells us how many are needed. Random butterfly matrices were introduced by Parker \cite{Pa95} as random preconditioners that let Gaussian elimination avoid pivoting, and their spectral and numerical properties were studied in \cite{Tr19}. The first author and Trogdon \cite{PT23} studied GEPP on random butterfly matrices, along with the growth factors of Gaussian elimination with and without pivoting. There the GEPP permutations of simple butterfly matrices were found to be the simple butterfly permutations of \Cref{sec: simple} \cite[Proposition SM2.1]{PT23}, and their pivot movements were counted in \cite{P24}. For general (scalar) butterfly matrices with iid uniform angles, the GEPP permutation is itself a uniform butterfly permutation \cite[Theorem 5]{kenji}, and our results give the limiting number of pivot movements GEPP needs on these matrices (\Cref{cor: gepp butterfly matrix}).

We also use this connection the other way around, to compute statistics of the permutations through GEPP. Since $C(\pi) = N - \Pi(P_\pi)$, we can count the cycles of a butterfly permutation by counting the pivot movements GEPP makes on its permutation matrix. Running GEPP one block at a time, for prime arity the number of cycles is either a sum over the child blocks or the number of cycles of an ordered product of them (\Cref{prop: gepp general blocks} and \Cref{prop: number cycles butterfly}, with \Cref{rmk: gepp composite} for composite arity). Products of independent label fields convolve (\Cref{prop: convolution}), and this gives recursive distributional equations for the number of cycles. A butterfly permutation also has a second block form, with blocks of size $p$ at the leaves. Applying the same elimination lemma to this form shows how each cycle changes when one more level of labels is revealed (\Cref{prop: orbit branching}). This gives the branching-process structure of the number of cycles, which for uniform labels is the orbit tree of Ab\'ert and Vir\'ag \cite{Abert_Virag_2005} and the cycle-count process of Evans \cite{Evans2002} (see \Cref{rmk: root induction martingale}).

\subsection{Main results}
\label{sec: main results}

We state the main results here, with pointers to where they are proved. Throughout this subsection, the arity $p$ is prime.

\paragraph{The cycle recursion.} Our main tool is an exact recursion for the number of cycles, which we read off from the pivot movements GEPP makes on the block structure of a butterfly permutation matrix (\Cref{sec: gepp}). If the root label is zero, cycle counts of the $p$ child blocks add. Otherwise the number of cycles is that of an ordered product of the child permutations, and products of independent butterfly permutations are again butterfly permutations with convolved label law.

\begin{proposition}
    [Cycle recursion]
\label{thm: intro recursion}
Let $p$ be prime and $\pi_n \sim \B_n^{(p)}(\eta)$ for $n \ge 0$. Then
\[
C(\pi_{n+1}) \stackrel{d}{=} \epsilon \sum_{j=1}^p C(\pi_n^{(j)}) + (1 - \epsilon)\, C(\tilde \pi_n),
\]
where $\pi_n^{(1)},\ldots,\pi_n^{(p)} \sim \B_n^{(p)}(\eta)$, $\tilde\pi_n \sim \B_n^{(p)}(\eta^{*p})$, and $\epsilon \sim \Bern(\eta(0))$ are independent.
\end{proposition}

This is \Cref{prop: random number cycles gen}, which combines \Cref{prop: number cycles butterfly} and \Cref{prop: convolution}. For uniform labels, $\eta^{*p} = \eta$, and the recursion closes.

\paragraph{Biased binary labels.} For nonuniform labels, the cycle recursion of \Cref{thm: intro recursion} need not close, since the product branch has label law $\eta^{*p}$, which in general differs from $\eta$. Instead, we treat the length of a cycle as its type, so that the fixed points are the cycles of type $0$. In the binary case, when one more level of labels is revealed, a cycle of length $2^k$ becomes two cycles of the same length with probability $q_k = \eta^{*2^k}(0) = \frac12 + \frac12(2q-1)^{2^k}$, and otherwise becomes one cycle of twice the length. The cycles then form a branching process with infinitely many types, and its behavior depends on which type grows fastest.

\begin{theorem}[Biased binary labels]
\label{thm: intro biased}
Let $\pi_n \sim \B_n^{(2)}(\eta)$ be coupled by the generating tree, with $q = \eta(0) \in (0,1)$, and let $q_- = (1 - 1/\sqrt 2)/2$ and $R(q) = \max(3/2, 2q, 1 + (2q-1)^2)$.
\begin{enumerate}[label=(\roman*)]
\item $\E[C(\pi_n)] \sim c(q)\, R(q)^n$ for an explicit constant $c(q) \in (0,\infty)$ when $q \notin \{q_-, 3/4\}$, and $\E[C(\pi_n)] \asymp n\,(3/2)^n$ at $q \in \{q_-, 3/4\}$. In particular, $R(q) = 3/2$ exactly on $[q_-, 3/4]$.
\item For every $q \in (0,1)$, $C(\pi_n)/\E[C(\pi_n)]$ converges in $L^1$ to a mean-one, nondegenerate limit $M_\infty(q)$. If $q_- < q < 3/4$, then $M_\infty(q) > 0$ almost surely. If $q \ge 3/4$, then $M_\infty(q)$ is the limit of the normalized number of fixed points, and $\P(M_\infty(q) = 0) = (1-q)/q$. If $q \le q_-$, then $M_\infty(q)$ is carried by the descendants of the cycles of length two, and $\P(M_\infty(q) = 0) \in (0,1)$ is explicit.
\end{enumerate}
\end{theorem}

This is \Cref{prop: biased exponent,prop: biased mean order} and \Cref{thm: biased limit}. At $q = 1/2$ the labels are uniform, every cycle splits with probability $1/2$ regardless of its length, and the types are not needed. We treat this case, and general prime $p$, next. In the middle regime, every type contributes to the limit and the mean is the right normalization everywhere. Outside it, one type dominates, and with positive probability it dies out, in which case $C(\pi_n)$ is of smaller order than its mean.

\paragraph{Uniform labels.} We write $\lambda_p = 2 - 1/p$ and let $\xi$ denote the offspring variable with $\P(\xi = p) = 1/p$ and $\P(\xi = 1) = 1 - 1/p$.

\begin{theorem}[Uniform cycle counts]
\label{thm: intro uniform}
Let $p$ be prime and let $\pi_n \sim \Unif(\B_n^{(p)})$ be coupled by the generating tree, and write $T_n = C(\pi_n)$. Then $T_0 = 1$ and
\begin{equation}
\label{eq: intro rde}
T_{n+1} \stackrel{d}{=} T_n^{(1)} + \epsilon \sum_{j=2}^p T_n^{(j)}, \qquad \epsilon \sim \Bern(1/p),
\end{equation}
where the $T_n^{(j)}$ are iid copies of $T_n$, independent of $\epsilon$. In particular,
\[
\E[T_n] = \lambda_p^n, \qquad \Var(T_n) = \frac{(p-1)^2}{2p-1}\left(\lambda_p^{2n} - \lambda_p^n\right).
\]
Moreover, $(T_n)_{n \ge 0}$ is a Bienaym\'e--Galton--Watson (BGW) process with offspring $\xi$ adapted to the filtration $(\mathcal F_n)$ of \eqref{eq: filtration}, and $W_n(p) = T_n/\lambda_p^n$ is a mean-one martingale with respect to $(\mathcal F_n)$ that converges almost surely and in $L^2$ to a positive random variable $W(p)$ with $\Var(W(p)) = (p-1)^2/(2p-1)$.
\end{theorem}

This collects \Cref{prop: uniform rde,prop: orbit branching}, \Cref{cor: BGW identification,cor: joint BGW}, and \Cref{thm: cycles uniform}, with the positivity of $W(p)$ from \Cref{prop: W(p) density}. At permutation size $N = p^n$, the mean is $N^{\log_p \lambda_p}$ and the fluctuations are of the same order as the mean, which is far from the logarithmic mean and Gaussian fluctuations of uniform permutations, and from a single wreath product (\Cref{sec: cycles background}). The BGW statement follows from GEPP applied to two block forms of a butterfly permutation, at the root and at the leaves of the tree, and for uniform labels it agrees with the orbit tree of \cite{Abert_Virag_2005}. For iid labels with any law, the same computation gives the recursion of \Cref{thm: intro recursion}, the fixed-point process, and the multitype structure behind \Cref{thm: intro biased}.

\begin{theorem}[The limit law $W(p)$]
\label{thm: intro W}
Let $p$ be prime and let $W(p)$ be as in \Cref{thm: intro uniform}.
\begin{enumerate}[label=(\roman*)]
\item $W(p) \stackrel{d}{=} \lambda_p^{-1}\sum_{j=1}^{\xi} W_j$ with $W_j$ iid copies of $W(p)$ independent of $\xi$, and $W(p)$ is the unique such fixed point on $[0,\infty)$ with mean one. Its moments $m_k = \E[W(p)^k]$ satisfy $m_0 = m_1 = 1$ and the recursion \eqref{eq: final cycles moment recursion}, and they determine the law of $W(p)$.
\item The moment generating function $M_p(z) = \E[e^{zW(p)}]$ is entire and satisfies $M_p(\lambda_p z) = (1 - \frac1p)M_p(z) + \frac1p M_p(z)^p$.
\item $W(p)$ has a continuous positive density $f_p$ on $(0,\infty)$, and $\lambda_p^n\,\P(C(\pi_n) = y_n) \to (p-1) f_p(t)$ whenever $(y_n)$ is a sequence of positive integers with $y_n \equiv 1 \pmod{p-1}$ and $y_n/\lambda_p^n \to t > 0$.
\item With $\sigma_p = \log(p/(p-1))/\log\lambda_p$ and $\tau_p = \log p/\log \lambda_p$, there are positive, continuous, multiplicatively periodic functions $V_p$ and $H_p^*$ such that
\begin{gather*}
f_p(t) = t^{\sigma_p - 1}\left(V_p(t) + o(1)\right) \text{ as } t \to 0^+,\\
-\log \P(W(p) > x) = x^{\tau_p/(\tau_p - 1)}\left(H_p^*(x) + o(1)\right) \text{ as } x \to \infty.
\end{gather*}
In particular, $f_2(t) \to 0$ as $t \to 0^+$, while $f_p(t) \to \infty$ for every $p \ge 3$.
\end{enumerate}
\end{theorem}

These are proved in \Cref{sec: W(p)} (\Cref{prop: smoothing transform fixed point,prop: cycles mgf entire,prop: W(p) density,prop: tails} and \Cref{cor: moment convergence cycles}). Parts (iii) and (iv) use the BGW identification together with classical results on BGW martingale limits \cite{Athreya1971,Dubuc1971AIF,DubucSeneta1976,Jones2004,FW07}. Up to scaling, $W(p)$ is also the limit law that P\'alfy and Szalay \cite{PS89} found for the logarithm of the order of the centralizer of a uniform element of a $p$-Sylow subgroup, which grows at the same rate $\lambda_p^n$. They described it through a functional equation for its characteristic function, which is our fixed-point equation (\Cref{rmk: palfy szalay}), and the results above describe their limit law as well. The exact law of $C(\pi_n)$ is given by the $p$-butterfly Stirling numbers, which play the role of the Stirling numbers of the first kind (\Cref{sec: W(p)}). In the binary case, the same recursion also describes the numbers of left-to-right maxima and minima (\Cref{rmk: record counts}).

\paragraph{Further results.} Simple butterfly permutations, which form an abelian subgroup, have all of their cycles of the same length, and their cycle counts are explicit for any arity (\Cref{thm: simple cycles}). For every arity $m$ and every iid label law $\eta$, the number of fixed points is a BGW process with offspring $m\Bern(\eta(0))$, so its behavior is decided by $\eta(0)$ alone (\Cref{thm: fixed points bgw}). For uniform labels and under the generating-tree coupling, the shortest cycle has length $(\log n)^{\log_2 p + o(1)}$ almost surely, so the number of cycles of each fixed length $p^k$ tends to zero even though its mean $\binom nk (1-\frac1p)^k$ grows for $k \ge 1$ (\Cref{prop: shortest cycle} and \Cref{cor: fixed lengths vanish}), and the base-$p$ logarithms of the cycle lengths, divided by $n$, concentrate at $v_p = (p-1)/(2p-1)$ (\Cref{thm: profile cycles}). The exponent of a typical cycle length satisfies a local limit theorem on the $\sqrt n$ scale, with $\Binom(n, v_p)$ profile (\Cref{prop: profile local}). This typical exponent is strictly below the exponent $z_p$ of the longest cycle, conjectured by P\'alfy and Szalay \cite{PS83} and proved by Ab\'ert and Vir\'ag \cite{Abert_Virag_2005}, where the convergence also holds almost surely (\Cref{cor: longest cycle as}).

\paragraph{Comparison with uniform permutations.} Neither end of the picture for $S_N$ carries over. There are no nondegenerate Poisson limits for cycles of fixed length, and no cycles of length of order $N$, since the longest has length $N^{z_p + o(1)}$ and a uniformly chosen point lies in a cycle of length $N^{1 - 1/p + o(1)}$ with high probability (\Cref{rmk: cycle binomial measures}), which is shorter still. In place of the Poisson--Dirichlet law, the cycle counts in the bulk are a deterministic shape times a single random variable. For $\pi_n$ coupled by the generating tree,
\begin{equation}\label{eq: intro bulk}
C_{p^k}(\pi_n) = W(p)\,\lambda_p^n\binom nk v_p^k(1-v_p)^{n-k}\left(1 + o_{\P}(1)\right)
\end{equation}
uniformly over $|k - v_p n| \le A\sqrt n$ for each fixed $A$, where $o_{\P}(1)$ tends to zero in probability. We return to this at the end of \Cref{sec: large cycles}.

\subsection{Our contributions}
\label{sec: whats new}

Ab\'ert and Vir\'ag \cite{Abert_Virag_2005} introduced the orbit tree of a uniform element of an iterated wreath product and used it to find the order of a random element of a $p$-Sylow subgroup. Evans \cite{Evans2002} studied the eigenvalues of a uniform element of $G \wr \cdots \wr G$ through its cycle counts, which form a Galton--Watson process whose types are the cycle lengths. For uniform labels, the BGW structure of the number of cycles is already in this earlier work, and our main new results are for biased labels. Our contributions are the following.
\begin{enumerate}[label=(\arabic*)]
\item Biased binary labels, which give a Mallows measure on the Sylow subgroup for the word metric of its natural generators, outside of the Haar setting. Here the cycles form a branching process with infinitely many types and a reducible mean matrix. We find the exact order of the mean, with two phase transitions, and the limit law of the normalized number of cycles for every bias (\Cref{thm: intro biased}). In the middle regime the growth is carried by the long cycles. We find an explicit eigenvector of the mean matrix, and show that the number of cycles has the same limit as the martingale it defines.
\item A route to the cycle structure through GEPP, whose pivot movements on a permutation matrix count its cycles. On the two block forms of a butterfly permutation matrix, it gives the exact recursion of \Cref{thm: intro recursion} for every iid label law and the branching structure of the cycles (\Cref{thm: intro uniform}), as well as the limiting number of pivot movements of GEPP on a uniform butterfly matrix (\Cref{cor: gepp butterfly matrix}).
\item The limit law $W(p)$ of the number of cycles for uniform labels, which we describe through its fixed-point equation, moments, moment generating function, density, and tails, with a change in behavior at the origin between $p = 2$ and $p \ge 3$ (\Cref{thm: intro W}). Most of these properties follow from classical results on BGW martingale limits. Up to scaling, it is also the limit law of the logarithm of centralizer orders in \cite{PS89}, which they described through a functional equation for its characteristic function (\Cref{rmk: palfy szalay}).
\end{enumerate}

\paragraph{Known results we use.} For uniform labels, we use the Kesten--Stigum theorem and the results of Athreya, Dubuc, Dubuc--Seneta, Jones, and Fleischmann--Wachtel on the density, local limits and tails of BGW martingale limits \cite{Athreya_Ney,Athreya1971,Dubuc1971AIF,DubucSeneta1976,Jones2004,FW07}, together with classical results for critical and supercritical BGW processes for the fixed points, and results on branching random walks for the shortest, longest and typical cycles \cite{DekkingHost1991,Biggins77,AsmussenKaplan76a,Biggins90}. The moment recursion and the identification with \cite{PS89} are proved directly from the fixed-point equation.

For biased labels, the cycles form a multitype branching process with countably many types. A cycle never gets shorter, so the mean matrix is upper bidiagonal and every type is transient. In the outer regimes a single type grows fastest, as for the decomposable processes of Kesten and Stigum \cite{KestenStigum1967}. In the middle regime, the growth rate $3/2$ comes from cycles of arbitrarily large type, and is strictly larger than the growth rate of any single type. Many of the Kesten--Stigum theorems for countably many types \cite{Moy1967,Kesten1989,AndreDuchamps2025,BansayeBerahCloez2025} ask for an irreducible or recurrent mean matrix or a left eigenmeasure paired with the growth rate and a positive right eigenvector, and these do not hold here (\Cref{sec: biased limit law}). The general theorem of Biggins and Kyprianou \cite[Theorem 1.1]{BigginsKyprianou2004} does apply to the weighted martingale once a bounded harmonic vector is known. We find this vector from the exact mean recursion, and then use second moment bounds that are uniform over the types to compare the martingale with the actual number of cycles. At the two transitions, we follow the argument of Kesten and Stigum for decomposable processes, with the middle regime in place of their finite-type limit theorem.

\paragraph{Related work on butterfly permutations.} Kaloujnine \cite{Kaloujnine_1948} studied the group structure of the Sylow $p$-subgroups of $S_{p^n}$. P\'alfy and Szalay \cite{PS83,PS89} then studied the order of a random element and of its centralizer, and Ab\'ert and Vir\'ag \cite{Abert_Virag_2005} introduced the orbit tree. Butterfly permutations were introduced in \cite{P24}, and the simple ones arise as the GEPP permutations of random simple butterfly matrices \cite[Proposition SM2.1]{PT23}. The GEPP paper \cite{kenji} develops the connection between GEPP and random permutations more generally, including the GEPP permutations of the uniform butterfly matrices used in \Cref{cor: gepp butterfly matrix}. Under complete pivoting, the row and column permutations of a butterfly matrix can include a perfect shuffle outside the simple butterfly subgroup \cite{P24_gecp}, so their cycles are a separate question. The cycle results of our earlier preprint \cite{pz_lis} are superseded by the present paper, and its results on the longest increasing subsequence will appear separately. In the binary case, the binary search trees of butterfly permutations, which we call butterfly trees, were studied in \cite{PZ2025heights} for their heights and in \cite{peca2025horton} for their Horton--Strahler numbers. Statistics of these trees can also be read off from the permutations directly. For example, the numbers of left-to-right maxima and minima of a uniform binary butterfly permutation are the vertex counts on the two extreme root paths of its binary search tree, and both have the same law as the number of cycles (\Cref{rmk: record counts}).

\subsection{Organization and notation}
\label{sec: notation}

\Cref{sec: butterfly perms} gives the construction in detail, places butterfly permutations among separable permutations, and describes the Sylow and group structure. \Cref{sec: total cycles} derives the cycle recursion using GEPP and establishes the branching structure and the martingale limit, along with the fixed-point process and the cycles of simple butterfly permutations. \Cref{sec: W(p)} studies the limiting law $W(p)$. \Cref{sec: fixed lengths} follows the cycle lengths, from the counts of each length to the longest, shortest and typical cycles. \Cref{sec: biased} treats biased binary labels. The appendices contain the proofs that follow standard arguments and the numerical details.

For butterfly permutations, $N = m^n$ is the permutation size and $n$ is the depth of the generating tree, and $p$ always denotes a prime. When we recall results for general permutations, as in \Cref{sec: cycles background}, we instead use $n$ for a generic size, as in $S_n$. Let $\V e_i$ denote the standard basis vectors, and write $\V I$ and $\V 0$ for the identity and zero matrices, with the order given explicitly if not implicitly obvious. For matrices $A$ and $B$, let
\begin{equation*}
     A\oplus B = \begin{bmatrix}
    A & \V 0 \\ \V 0 & B
\end{bmatrix}, \qquad A\ominus B = \begin{bmatrix}
     \V 0 & B\\ A & \V 0
\end{bmatrix},
\end{equation*}
and let $A \otimes B$ denote the Kronecker product. Both $\oplus$ and $\otimes$ commute with transposition and inverses, and preserve unitary, lower triangular, and permutation matrices. The Kronecker product satisfies the mixed-product property $(A \otimes B)(C \otimes D) = (AC) \otimes (BD)$ when the respective dimensions are compatible.

Let $S_n$ denote the symmetric group on $[n] = \{1,2,\ldots,n\}$, with permutation matrices $P_\pi \V e_j = \V e_{\pi(j)}$. We use the cycle notation $(a_1 \ a_2 \ \cdots \ a_k)$, and write $[\ell]_k$ for the unique representative in $[k]$ of $\ell \pmod k$. For $\pi_1 \in S_n$ and $\pi_2 \in S_m$, the permutations $\pi_1 \oplus \pi_2, \pi_1 \ominus \pi_2 \in S_{n+m}$ and $\pi_1 \otimes \pi_2 \in S_{nm}$ are determined by $P_{\pi_1 \oplus \pi_2} = P_{\pi_1} \oplus P_{\pi_2}$, $P_{\pi_1\ominus\pi_2} = P_{\pi_1}\ominus P_{\pi_2}$, and $P_{\pi_1\otimes\pi_2} = P_{\pi_1}\otimes P_{\pi_2}$. Let $\V 1_n \in S_n$ denote the identity permutation, dropping the subscript when the length is clear.

For random variables $X, Y$, we write $X \stackrel{d}{=} Y$ (or $X \sim Y$) for equality in distribution. A \textit{Bienaym\'e--Galton--Watson (BGW) process} with offspring variable $\xi \in \{0,1,2,\ldots\}$ is a Markov chain $(Z_n)_{n \ge 0}$ with $Z_0 = 1$, where $Z_{n+1}$ is a sum of $Z_n$ iid copies of $\xi$. We say it is adapted to a filtration $(\mathcal F_n)$ if $Z_n$ is $\mathcal F_n$-measurable and this holds conditional on $\mathcal F_n$. With $\mu = \E[\xi] \in (0,\infty)$, the process is subcritical, critical or supercritical if $\mu < 1$, $\mu = 1$ or $\mu > 1$, and $Z_n/\mu^n$ is a nonnegative martingale, whose almost sure limit we call the martingale limit of the process. A critical or subcritical process (with $\xi$ not identically one) becomes extinct almost surely, and we refer to \cite{Athreya_Ney} for these and other standard facts. We use the left- and right-invariance of the Haar measure on a compact group $G$ \cite{We40}, normalized to the probability measure $\Haar(G) = \Unif(G)$ when $G$ is finite. All logarithms are natural unless their base is displayed. 

\section{Butterfly permutations}
\label{sec: butterfly perms}

This section gives the construction of butterfly permutations in detail, places them among separable permutations, and describes their group structure and the iid label model.

\subsection{Separable permutations and recursive constructions}
\label{sec: separable}

A permutation is \textit{separable} if it can be obtained from the one-element permutation by repeated direct and skew sums. For $\sigma \in S_a$ and $\tau \in S_b$, the direct sum $\sigma \oplus \tau$ places the values of $\sigma$ before and below those of $\tau$, and the skew sum $\sigma \ominus \tau$ places them before and above those of $\tau$. Equivalently, separable permutations avoid the patterns $2413$ and $3142$. Such a construction is encoded by a signed binary tree, whose leaves are singleton permutations and whose internal vertices combine their two children by $\oplus$ or $\ominus$ according to their labels. Different binary trees can encode the same permutation since these operations are associative.

Several probability measures on this class have been studied. Bassino, Bouvel, F\'eray, Gerin, and Pierrot \cite{bassino2018brownian} established the Brownian separable permuton limit of uniform separable permutations. F\'eray and Rivera-Lopez \cite{FRL23} grow a separable permutation one entry at a time, replacing a uniformly chosen entry by two adjacent entries in increasing or decreasing order (according to a fixed bias) and relabeling. Their recursive separable permuton is different from the Brownian separable permuton. Borga \cite{BorgaSkew} placed the Brownian separable permuton, along with its biased versions, in the two-parameter family of skew Brownian permutons, which also contains the Baxter permuton, the limit of uniform Baxter permutations \cite{BorgaMaazoun22}. Members of this family, including the Baxter permuton, admit constructions from SLE-decorated Liouville quantum gravity, which connects their study to models from mathematical physics \cite{BorgaSkew,BHSY23}, and further limits of constrained permutations in this family are found in \cite{BorgaEJP22}. See \cite{Borga21} for a broader overview.

Butterfly permutations instead use a \textit{fixed} tree shape. In the binary case, independent $\oplus/\ominus$ labels are placed on a perfect binary tree, and revealing one further level replaces every leaf by two children, increasing the permutation length from $2^n$ to $2^{n+1}$. For arity $m$, the local operation is a cyclic shift of $m$ child blocks, and a new level multiplies the length by $m$. The resulting permutations remain separable, since a nontrivial cyclic shift of ordered blocks is a skew sum of two direct sums, and each block is constructed recursively. In particular, for lengths at least $4$, uniform butterfly permutations are not uniform separable permutations of the same length.

The fixed tree shape also gives butterfly permutations a group structure. General separable permutations are not closed under composition, but the cyclic block operations generate an iterated wreath product. Products of independent butterfly permutations can then be handled by convolving their label laws, and we use this repeatedly for the cycle recursions below.

\subsection{The recursive construction}
\label{sec: butterfly permutations}

Butterfly permutations are separable permutations built by a recursive $m$-ary tree construction, and they can also be seen as automorphisms of the $m$-ary Ulam--Harris tree. This identifies $\B_n^{(m)}$ with an $n$-fold wreath product $C_m \wr \cdots \wr C_m$, and hence with a $p$-Sylow subgroup of $S_{p^n}$ when $m = p$ is prime. The same tree structure appears implicitly in the work of Ab\'ert--Vir\'ag \cite{Abert_Virag_2005} on uniform elements of $p$-Sylow subgroups of $S_{p^n}$. Writing it in terms of blocks lets us analyze cycle statistics recursively, and it extends to non-uniform label distributions and to general arity $m$.

When $m = p$ is prime, we also write $\mathbb F_p = \mathbb Z/p\mathbb Z$, which we use when the field structure matters (for instance, for the units $\mathbb F_p^\times$ or the inverse of a nonzero label). Let
\[
\mathcal{T} = [m]^* = \bigsqcup_{k=0}^\infty [m]^k, \qquad \mathcal{T}_{\le n} := \bigsqcup_{k=0}^{n} [m]^k,
\]
denote the infinite $m$-ary Ulam--Harris tree rooted at $\varnothing$ and its truncation to depth $n$. An $m$-ary butterfly permutation of size $N = m^n$ is determined by a label vector
\[
\mathbf{x} = (x_{\mathbf{v}})_{\mathbf{v} \in \mathcal{T}_{\le n-1}} \in C_m^{(m^n-1)/(m-1)}.
\]
The associated butterfly permutation $\pi_n = \pi(\mathbf{x}) \in S_{m^n}$ is defined recursively. For $n=1$, the root label determines $\pi_1 = \zeta_m^{x_\varnothing}$. For $n \ge 2$, we decompose the label vector as $\mathbf{x} = (\mathbf{x}_1, \ldots, \mathbf{x}_m, t)$, where $t = x_\varnothing$ is the root label and $\mathbf{x}_j$ is the label vector on the subtree rooted at child $j \in [m]$ (truncated to depth $n-2$ relative to that child), and $\pi(\mathbf{x})$ is given by \eqref{eq: butterfly recursion}, where products act from right to left. We use this explicit tree structure to generate the permutations in this paper, with recursive MATLAB functions that split the label vector as $(\mathbf{x}_1, \ldots, \mathbf{x}_m, t)$ at each step and build $\pi(\mathbf{x})$ from the permutations of the children.

The butterfly group of depth $n$ is
\begin{equation}
\label{eq: butterfly group}
\begin{split}
\B_n^{(m)} &= \{\pi(\mathbf{x}) : \mathbf{x} \in C_m^{(m^n-1)/(m-1)}\} \cong (\B_{n-1}^{(m)})^m \rtimes C_m\\
&\cong C_m \wr \cdots \wr C_m = C_m^{\wr n}, \qquad |\B_n^{(m)}| = m^{(m^n-1)/(m-1)}.
\end{split}
\end{equation}
For a prime $p$, Legendre's formula gives $\nu_p((p^n)!) = (p^n-1)/(p-1)$ for the $p$-adic valuation $\nu_p$, so $\B_n^{(p)}$ is a $p$-Sylow subgroup of $S_{p^n}$ \cite{Abert_Virag_2005,Kaloujnine_1948}. For example, $\B_1^{(2)} = S_2 \cong C_2$, and $\B_2^{(2)} \cong C_2 \wr C_2$ is the dihedral group of order 8.

Passing from level $n$ to level $n+1$, we append new labels at depth $n$: each block of $m^{n-1}$ new labels is appended to the corresponding subtree. Using one infinite labeled tree thus couples all depths, with natural filtration
\begin{equation}
\label{eq: filtration}
\mathcal F_n = \sigma(x_{\V v} : |\V v| < n), \qquad \mathcal F_0 = \{\varnothing, \Omega\},
\end{equation}
so that $\pi_n$ is $\mathcal F_n$-measurable. Appending independent labels at depth $n$ gives the transition from $\pi_n$ to $\pi_{n+1}$, and we use this level-by-level construction throughout the paper.

\paragraph{Random butterfly permutations.} A random butterfly permutation is obtained by taking $\mathbf{x}$ random. Let $\eta$ be a probability measure on $C_m$, and write $\eta(a)$ for the mass $\eta$ assigns to $a \in C_m$, so $\eta(0)$ is the probability of the identity label. We write
\[
\pi_n \sim \B_n^{(m)}(\eta)
\]
if the coordinates of $\mathbf{x}$ are iid with law $\eta$. Uniform labels $\eta = \Unif(C_m)$ give $\pi_n \sim \Unif(\B_n^{(m)})$. We write $\eta^{*k}$ for the $k$-fold convolution of $\eta$ on $C_m$, i.e., the law of $x_1 + \cdots + x_k$ for $x_j$ iid with law $\eta$.

\paragraph{Simple labels.} We call $\pi(\mathbf{x})$ a \textit{simple butterfly permutation} if the label vector is constant on each level, i.e., $x_{\mathbf{v}} = x_k$ for all $|\mathbf{v}| = k-1$, so that $\mathbf{x}$ is encoded by $(x_1,\ldots,x_n) \in C_m^n$ and
\[
\pi(\mathbf{x}) = \bigotimes_{j=1}^n \zeta_m^{x_j}.
\]
We then write $\pi(\V x)$ using the condensed vector $\V x = (x_1,\ldots,x_n)$, and denote by
\[
\B_{n,s}^{(m)} = \{\pi(\V x): \V x \in C_m^n\} \cong C_m^n
\]
the abelian subgroup of simple butterfly permutations, so $|\B_{n,s}^{(m)}| = m^n$. For random simple butterfly permutations, we write $\pi_n \sim \B_{n,s}^{(m)}(\eta)$ if $x_1,\ldots,x_n$ are iid with law $\eta$, so only the $n$ level labels are sampled. Under the identification of the leaves with $C_m^n$, a simple butterfly permutation is translation by $(x_1,\ldots,x_n)$, which gives its complete cycle structure in \Cref{sec: simple}. Unless we say simple, a butterfly permutation always means a general element of $\B_n^{(m)}$.

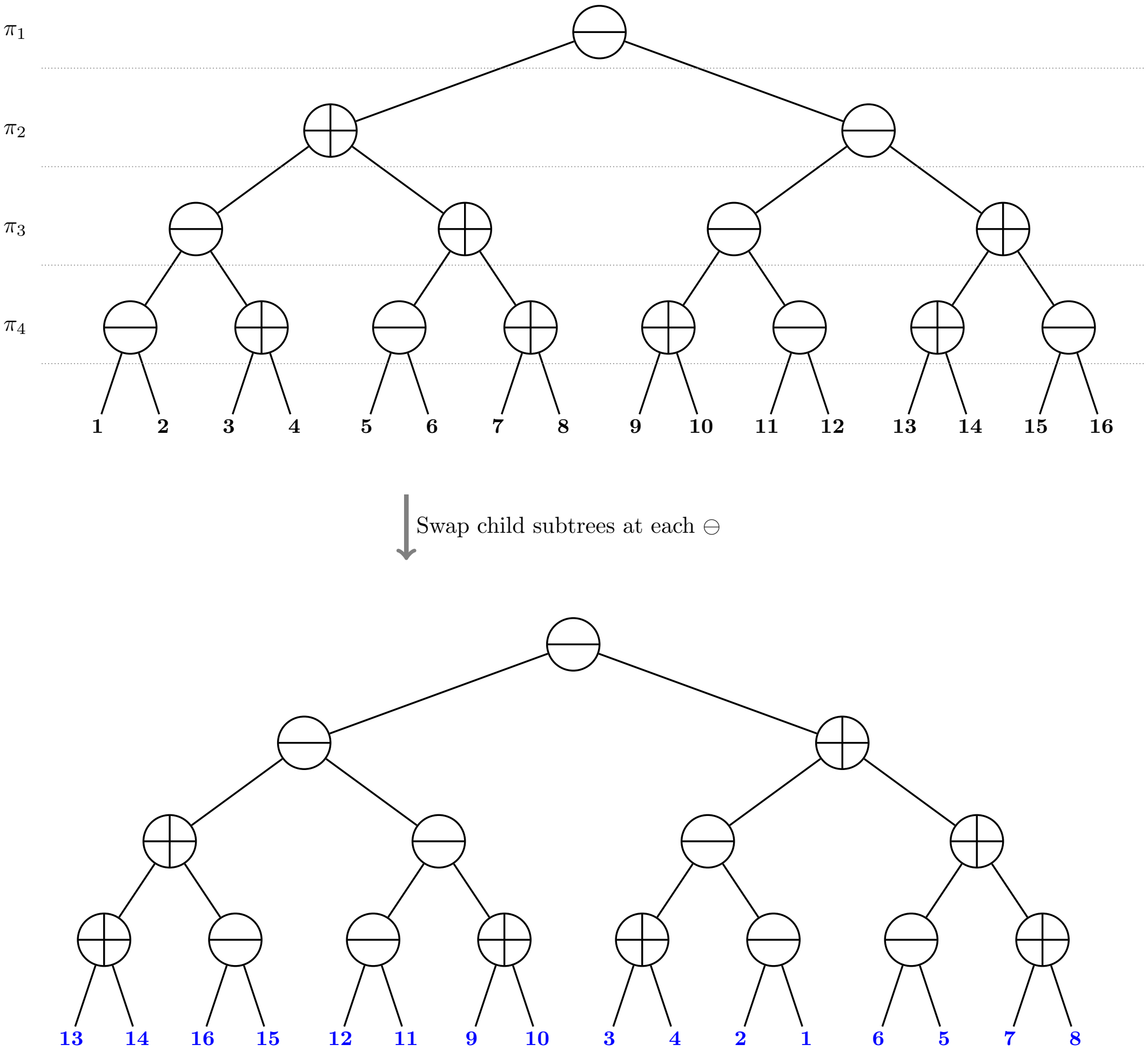
\begin{figure}[t]
\centering
\resizebox{0.9\textwidth}{!}{
\begin{minipage}{17.6cm}
\centering
\begin{tikzpicture}[
  gate/.style={circle, draw, thick, minimum size=8mm, inner sep=0pt},
  oplus/.style={gate, path picture={
    \draw[thick] (path picture bounding box.west) -- (path picture bounding box.east);
    \draw[thick] (path picture bounding box.north) -- (path picture bounding box.south);
  }},
  ominus/.style={gate, path picture={
    \draw[thick] (path picture bounding box.west) -- (path picture bounding box.east);
  }},
  leaf/.style={draw=none, inner sep=2pt, font=\small\bfseries},
  level distance=1.5cm,
  level 1/.style={sibling distance=8.2cm},
  level 2/.style={sibling distance=4.1cm},
  level 3/.style={sibling distance=2.0cm},
  level 4/.style={sibling distance=1.0cm},
  edge from parent/.style={draw, thick}
]
\node[ominus] {}
  child { node[oplus] {}
    child { node[ominus] {}
      child { node[ominus] {}
        child { node[leaf] {1} }
        child { node[leaf] {2} }
      }
      child { node[oplus] {}
        child { node[leaf] {3} }
        child { node[leaf] {4} }
      }
    }
    child { node[oplus] {}
      child { node[ominus] {}
        child { node[leaf] {5} }
        child { node[leaf] {6} }
      }
      child { node[oplus] {}
        child { node[leaf] {7} }
        child { node[leaf] {8} }
      }
    }
  }
  child { node[ominus] {}
    child { node[ominus] {}
      child { node[oplus] {}
        child { node[leaf] {9} }
        child { node[leaf] {10} }
      }
      child { node[ominus] {}
        child { node[leaf] {11} }
        child { node[leaf] {12} }
      }
    }
    child { node[oplus] {}
      child { node[oplus] {}
        child { node[leaf] {13} }
        child { node[leaf] {14} }
      }
      child { node[ominus] {}
        child { node[leaf] {15} }
        child { node[leaf] {16} }
      }
    }
  };
  % rows of labels that generate each truncation
  \foreach \k/\y in {1/0,2/-1.5,3/-3,4/-4.5} {
    \node[anchor=east] at (-8.6,\y) {$\pi_{\k}$};
    \draw[densely dotted, gray] (-8.5,\y-0.55) -- (8.3,\y-0.55);
  }
\end{tikzpicture}

\vspace{0.8cm}
\begin{tikzpicture}
  \draw[->, line width=2pt, gray] (0,0) -- (0,-1) node[midway, right, text=black] {Swap child subtrees at each $\ominus$};
\end{tikzpicture}
\vspace{0.8cm}

\begin{tikzpicture}[
  gate/.style={circle, draw, thick, minimum size=8mm, inner sep=0pt},
  oplus/.style={gate, path picture={
    \draw[thick] (path picture bounding box.west) -- (path picture bounding box.east);
    \draw[thick] (path picture bounding box.north) -- (path picture bounding box.south);
  }},
  ominus/.style={gate, path picture={
    \draw[thick] (path picture bounding box.west) -- (path picture bounding box.east);
  }},
  leaf/.style={draw=none, inner sep=2pt, font=\small\bfseries, text=blue},
  level distance=1.5cm,
  level 1/.style={sibling distance=8.2cm},
  level 2/.style={sibling distance=4.1cm},
  level 3/.style={sibling distance=2.0cm},
  level 4/.style={sibling distance=1.0cm},
  edge from parent/.style={draw, thick}
]
\node[ominus] {}
  child { node[ominus] {}
    child { node[oplus] {}
      child { node[oplus] {}
        child { node[leaf] {13} }
        child { node[leaf] {14} }
      }
      child { node[ominus] {}
        child { node[leaf] {16} }
        child { node[leaf] {15} }
      }
    }
    child { node[ominus] {}
      child { node[ominus] {}
        child { node[leaf] {12} }
        child { node[leaf] {11} }
      }
      child { node[oplus] {}
        child { node[leaf] {9} }
        child { node[leaf] {10} }
      }
    }
  }
  child { node[oplus] {}
    child { node[ominus] {}
      child { node[oplus] {}
        child { node[leaf] {3} }
        child { node[leaf] {4} }
      }
      child { node[ominus] {}
        child { node[leaf] {2} }
        child { node[leaf] {1} }
      }
    }
    child { node[oplus] {}
      child { node[ominus] {}
        child { node[leaf] {6} }
        child { node[leaf] {5} }
      }
      child { node[oplus] {}
        child { node[leaf] {7} }
        child { node[leaf] {8} }
      }
    }
  };
\end{tikzpicture}
\end{minipage}
}
\caption{Binary butterfly construction on a perfect tree. The upper tree gives the local labels, and the labels on and above the dotted line marked $\pi_k$ generate $\pi_k$. The lower tree shows the leaf order after swapping the child subtrees at each $\ominus$, so that leaf $j$ ends in position $\pi_4(j)$. The usual separable reading of the upper tree gives $\pi_4$ in one-line notation, and the leaves of the lower tree read from left to right give $\pi_4^{-1}$. In cycle notation, $\pi_4 = (1\ 12\ 5\ 14\ 2\ 11\ 6\ 13)(3\ 9\ 7\ 15\ 4\ 10\ 8\ 16)$.}
\label{fig:sep_binary_tree}
\end{figure}

\begin{example}
    The construction in \Cref{fig:sep_binary_tree} combines the binary automorphism action with the labels, where $\oplus$ corresponds to the label $0$ and $\ominus$ to the label $1$ for $x_{\V v} \in \mathbb F_2$. The corresponding vector of labels is read off from the construction tree, with $\V x = (\V x_1, \V x_2, t)$ for $t = x_\varnothing = 1$ (since $\ominus$ is at the root). Reading each subtree in the same recursive order (left subtree, right subtree, then its root) gives $\V x_1 = 1011000$ and $\V x_2 = 0110101$, so $\V x = 101100001101011$ has $\pi_4 = \pi(\V x)$. Reading the upper tree as a separable permutation in the usual way, where an $\ominus$ node places the values of its left subtree above those of its right subtree \cite{bassino2018brownian}, gives $\pi_4$ in one-line notation,
    \[
    \pi_4 = 12\ 11\ 9\ 10\ 14\ 13\ 15\ 16\ 7\ 8\ 6\ 5\ 1\ 2\ 4\ 3.
    \]
    The lower tree comes from the other common construction \cite{borgasLIS}, where the leaves are numbered from left to right, the two children of each $\ominus$ node are swapped, and the leaf numbers are then read from left to right. With the convention $P_\pi \V e_j = \V e_{\pi(j)}$ of \Cref{sec: notation}, leaf $j$ ends up in position $\pi_4(j)$, so this reading gives
    \[
    \pi_4^{-1} = 13\ 14\ 16\ 15\ 12\ 11\ 9\ 10\ 3\ 4\ 2\ 1\ 6\ 5\ 7\ 8
    \]
    instead. (For instance, for $(1 \oplus 1) \ominus 1$ the first reading gives $231$, while swapping the two subtrees at the root gives the leaf order $312 = 231^{-1}$.) The two conventions are inverse to each other, and nothing below depends on the choice. The cycle structure is the same for $\pi$ and $\pi^{-1}$, and inverting $\pi(\V x)$ just swaps the two subtrees at each node with label $1$, which preserves iid labels, so $\pi_n^{-1}$ and $\pi_n$ have the same law for every binary label law $\eta$. The labels in the first $k$ rows of the tree give the truncations $\pi_k$, which are $\pi_1 = 21$, $\pi_2 = 3421$, and $\pi_3 = 65784312$ in one-line notation, and in cycle notation
    \begin{gather*}
    \pi_1 = (1\ 2), \qquad \pi_2 = (1\ 3\ 2\ 4), \qquad \pi_3 = (1\ 6\ 3\ 7)(2\ 5\ 4\ 8),\\
    \pi_4 = (1\ 12\ 5\ 14\ 2\ 11\ 6\ 13)(3\ 9\ 7\ 15\ 4\ 10\ 8\ 16).
    \end{gather*}
    We return to this example in \Cref{fig: orbit branching}.
\end{example}

\paragraph{Separable construction trees.} As seen in \Cref{fig:sep_binary_tree}, the case $p=2$ is the only case in which a uniformly random butterfly permutation induces a uniform $\oplus/\ominus$ labeling on the corresponding separable construction tree, and here the construction tree is just the recursive block decomposition. For $p \ge 3$, a root shift $t = 0$ gives only direct sums. Each shift $1 \le t < p$ introduces a single $\ominus$, which splits the $p$ children into consecutive blocks of sizes $p-t$ and $t$, and the induced $\oplus/\ominus$ labeling is no longer uniform. In the binary case, iid labels give the separable permutations on the complete binary tree with iid $\oplus/\ominus$ labels, and the biased model of \Cref{sec: biased} is this family with $\oplus$ at each node with probability $q$.

\subsection{Sylow subgroups, conjugation, and the iid label model}
\label{sec: sylow}

The statistics $C(\pi)$ and $C_k(\pi)$ are class functions on $S_N$, and so are invariant under conjugation (and under inversion). All $p$-Sylow subgroups of $S_{p^n}$ are conjugate. So if $G$ is any $p$-Sylow subgroup, then $G = \sigma \B_n^{(p)} \sigma^{-1}$ for some $\sigma \in S_{p^n}$, and $\sigma \pi_n \sigma^{-1} \sim \Unif(G)$ whenever $\pi_n \sim \Unif(\B_n^{(p)})$. Since $C_k(\sigma\pi_n \sigma^{-1}) = C_k(\pi_n)$, the distribution of any cycle statistic for a uniform element of the \textit{particular} $p$-Sylow subgroup $\B_n^{(p)}$ then determines it for a uniform element of \textit{every} $p$-Sylow subgroup of $S_{p^n}$. This is our main reason for studying a uniform butterfly permutation. All of our distributional results for uniform labels with prime arity hold as stated for uniform $p$-Sylow elements, and the almost sure results also hold there if we apply the conjugations to the same labeled tree at every depth.

This reduction needs the uniform (Haar) measure. The iid label model $\B_n^{(m)}(\eta)$ is defined through the coordinates of the generating tree, that is, through the choice of the generator $\zeta_m$ at each vertex and of the labeling of the tree. The subgroup alone does not determine it. Conjugation carries $\B_n^{(p)}(\eta)$ to some measure on another Sylow subgroup, but for nonuniform $\eta$ this measure in general depends on those coordinates. The cycle statistics we find for nonuniform $\eta$ are statements about this specific model. (The coupling of all levels through one labeled tree, and the filtration \eqref{eq: filtration}, also belong to this model, even for uniform labels.) Even so, several of our results hold in this generality. For instance, the fixed-point process depends on $\eta$ only through $\eta(0)$ (\Cref{thm: fixed points bgw}), a quantity that is unchanged by relabeling the generator $\zeta_p \mapsto \zeta_p^a$ for any unit $a \in \mathbb F_p^\times$.

\section{Total cycle counts}
\label{sec: total cycles}

\subsection{Background}
\label{sec: cycles background}

For comparison, we recall what is known for other models. If $\pi \sim \Unif(S_n)$, then $\P(C(\pi) = k) = |s(n,k)|/n!$, where $s(n,k)$ are the Stirling numbers of the first kind, and $C(\pi)$ has mean and variance $\log n + O(1)$ and a Gaussian limit by Goncharov's theorem \cite{Goncharov,Sachkov}. The counts $C_k(\pi)$ of cycles of length $k$ jointly converge to independent Poisson random variables of mean $1/k$, and the sorted cycle lengths normalized by $n$ converge to the Poisson--Dirichlet distribution $\mathrm{PD}(1)$ \cite{arratia2003logarithmic}. For the Mallows model with Kendall's $\tau$ and parameter $q \in (0,1)$, Gladkich and Peled \cite{gladkich2018cycle} showed the cycle lengths again have a Poisson--Dirichlet limit when $(1-q)^{-2} \gg n$, while all cycles have size $o(n)$ when $(1-q)^{-2} \ll n$. In the regime $n(1-q_n) \to \beta \in \mathbb R$, Mukherjee \cite{mukherjee} showed joint Poisson limits for the counts of cycles of fixed length. For a single wreath product $S_m \wr S_n$, the stopped-sum identity of Diaconis and Tung \cite{Diaconis_Tung_2024} gives
\[
\E[C(\pi_{n,m})] = H_m^{(1)} H_n^{(1)}, \qquad \Var(C(\pi_{n,m})) = \big(H_m^{(1)} - H_m^{(2)}\big) H_n^{(1)} + \big(H_m^{(1)}\big)^2\big(H_n^{(1)} - H_n^{(2)}\big),
\]
for $\pi_{n,m} \sim \Unif(S_m \wr S_n)$, where $H_n^{(k)} = \sum_{j \le n} j^{-k}$. Here $H_m^{(1)}$ and $H_m^{(1)} - H_m^{(2)}$ are the mean and variance of the number of cycles of a uniform element of $S_m$, since that number is a sum of independent $\Bern(1/j)$ variables for $j \le m$, and the same holds for $S_n$. Since $H_n^{(1)} = \log n + O(1)$ while $H_n^{(k)} \le \zeta(k)$ stays bounded for $k \ge 2$, both the mean and the variance grow like $\log n$ as $n \to \infty$ for fixed $m$. A single wreath product then keeps the logarithmic behavior of uniform permutations, while we will see the mean for a uniform butterfly permutation of size $N = p^n$ is $N^{\log_p(2-1/p)}$.

\subsection{The cycle recursion via GEPP}
\label{sec: gepp}

Consider Gaussian elimination with partial pivoting (GEPP), a standard method for solving linear systems $A \mathbf{x} = \mathbf{b}$ with $A \in \mathbb{R}^{n \times n}$. The method computes a factorization $PA = LU$, where $L$ is unit lower triangular, $U$ is upper triangular, and $P=P_\pi$ is a permutation matrix encoding the pivoting. The associated permutation $\pi = \pi_A$ is built iteratively by row transpositions, and can be written as
\begin{equation}
\label{eq: gepp perm}
\pi_A = (n \ i_n)\cdots(2 \ i_2)(1 \ i_1) \in S_n,
\qquad
i_k = \min\left\{\argmax_{j \ge k} \left|A^{(k)}_{jk}\right|\right\},
\end{equation}
where $A^{(k)}$ denotes the intermediate form of $A$ before the $k$th step of GEPP, with $A^{(1)} = A$ and $A^{(n)} = U$. If $i_k = k$, then $k$ is fixed by the remaining factors $(j \ i_j)$ for $j \ge k$, so $k$ is necessarily the maximal element of its $\pi_A$-orbit. Otherwise the orbit of $k$ contains a larger element. Hence, if $\Pi(A) = \#\{k : i_k > k\}$ denotes the number of pivot movements performed by GEPP on $A$, then \cite{P24}
\begin{equation}\label{eq: gepp equiv}
\Pi(A) + C(\pi_A) = n.
\end{equation}
Although pivoting can be necessary for Gaussian elimination to complete and is often preferred for numerical stability, the pivot movements themselves can account for a significant portion of GEPP's overall runtime \cite{baboulin}. Understanding the cycle behavior of the induced GEPP permutation therefore offers a way to model this source of inefficiency.

If $A = P_\pi$ is a permutation matrix, then the GEPP factorization of $A$ is $P_\pi^\top A = \V I$. Only row swaps are ever needed, since at each intermediate step the pivot entry is the only nonzero entry in its column. (Note no tie strategy is needed using GEPP on a permutation matrix.) Hence $\pi_A = \pi^{-1}$, and $\Pi(P_\pi) = n - C(\pi^{-1}) = n - C(\pi)$. To find $C(\pi_n)$ for a butterfly permutation $\pi_n$, by \eqref{eq: gepp equiv} it suffices to determine $\Pi(P_{\pi_n})$.

We first find the intermediate GEPP forms $A^{(k)}$ for particular block permutation matrices.
\begin{lemma}\label{l:int_gepp}
Let $$A = P \ominus Q = \begin{bmatrix}
    \V 0 & Q\\ P & \V 0
\end{bmatrix}$$ where $P$ and $Q$ are $n \times n$ permutation matrices. After $n$ GEPP steps,
\begin{equation}
    A^{(n+1)} = \V I_n \oplus P Q.
\end{equation}
Moreover,
\begin{equation}
    \Pi(A) = n + \Pi(PQ).
\end{equation}
\end{lemma}

\begin{proof}
Note $A$ is a permutation matrix, so GEPP only uses row swaps on $A$ since no elimination steps are ever needed (after a pivot swap is used, then the pivot is the only nonzero entry in its column). Hence $A^{(k)}$ is a row permutation of $A$ whose first $k-1$ columns align with the identity matrix.

First consider $Q = \V I$ and write $P = P_\pi$. The first $n$ GEPP steps only consider the first half of the columns of $A$, and so the row pivot needed at step $k \le n$ must switch the $0$ in row $k$ with the $1$ in row $n + \pi(k)$. These $n$ pairs of rows are disjoint. These row swaps also impact the latter half of the columns, with the opposite effect of switching a $1$ in the top block with a $0$ in the bottom block: the swap at step $k$ moves the entry in column $n + k$ from row $k$ to row $n + \pi(k)$. Hence, while the first $n$ GEPP steps iteratively move $P$ in the lower block and transform it into $\V I$ in the top block, working one column at a time from left to right, this has the inverse effect of iteratively transforming $\V I$ in the top block into $P$ in the lower block. This results in
\[
A^{(n+1)} = \V I_n \oplus P,
\]
so that the first $n$ GEPP steps multiply $A$ on the left by the row permutation
\[
 (\V I_n \oplus P)A^\top = (\V I_n \oplus P)(\V I \ominus P^\top)  = P \ominus P^\top = \begin{bmatrix}
    \V 0 & P^\top \\ P & \V 0
\end{bmatrix}.
\]

Now consider general $Q$. Since the first $n$ GEPP pivot movements are agnostic of the latter half of the columns of $A$, the GEPP pivot movements necessarily match the $Q = \V I$ case, so
\[
A^{(n+1)} = (P \ominus P^\top)(P \ominus Q) = \V I_n \oplus PQ.
\]

We now show that a pivot movement was necessarily needed for each of the first $n$ GEPP steps applied to $A$. For any $k \le n$, the swap at step $k$ exchanges the two distinct rows $k$ and $n + \pi(k)$. Equivalently, the $\pi_A$-orbit of $k$ contains $n + \pi(k) > k$, while a pivot movement is avoided only at a maximal orbital element, which cannot happen in the first $n$ GEPP steps. The remaining steps are exactly GEPP applied to $PQ$, which proves $\Pi(A) = n + \Pi(PQ)$.
\end{proof}

We can now generalize this to consider block matrices of equally sized subblock permutation matrices.

\begin{lemma}\label{l:int_gepp gen}
    Let $\tau \in S_M$, let $P_1,\ldots,P_M$ be permutation matrices of order $d$, and put
    \begin{equation}
    A = \left(P_\tau \otimes \V I_d \right) \cdot \bigoplus_{j=1}^M P_j,
    \end{equation}
    so that column block $j$ of $A$ contains $P_j$ in block row $\tau(j)$, and we call $P_j$ the \textit{label} of column block $j$. After the first $d$ GEPP steps, the first block is $\V I_d$. If $\tau(1) = 1$, these steps are GEPP applied to $P_1$, and the remaining untriangularized matrix is obtained by deleting the first block row and column. Otherwise, put $j = \tau^{-1}(1)$. The remaining block permutation is obtained by deleting $1$ from its cycle in $\tau$ (so that $j \mapsto \tau(1)$), and the label of column block $j$ becomes $P_1 P_j$, while every other label is unchanged. Moreover, if $\tau(1) \ne 1$, then each of the first $d$ GEPP steps requires a pivot movement.
\end{lemma}
\begin{proof}
    If $\tau(1) = 1$, then the top left $d\times d$ block of $A$ is $P_1$, and the first $d$ GEPP steps act exactly as needed to transform $P_1$ to $\V I$, without impacting any other block row or column.

    Now suppose $\tau(1) \ne 1$, and let $j = \tau^{-1}(1) \ne 1$. The first $d$ GEPP steps then only impact block rows $1$ and $\tau(1)$, and the only nonzero blocks in these rows lie in column blocks $1$ (containing $P_1$, in block row $\tau(1)$) and $j$ (containing $P_j$, in block row $1$). The $2d \times 2d$ submatrix formed by the intersection of these block rows and columns has the form $P_1 \ominus P_j$ from \Cref{l:int_gepp}, while every other column remains unaffected by the first $d$ GEPP pivot movements. By \Cref{l:int_gepp}, these steps replace $P_1 \ominus P_j$ by $\V I_d \oplus P_1 P_j$, with $P_1P_j$ now in block row $\tau(1)$ and column block $j$, and every one of these $d$ steps requires a pivot movement. So in the block permutation, the path $j \mapsto 1 \mapsto \tau(1)$ is replaced by $j \mapsto \tau(1)$.
\end{proof}

We apply \Cref{l:int_gepp gen} one column block at a time, and the main idea can already be seen for the block permutation alone. Writing an $M$-cycle on $[M]$ in the form \eqref{eq: gepp perm}, we have
\[
(M-1 \ \ i_{M-1})\cdots(2 \ \ i_2)(1 \ \ i_1), \qquad i_k > k,
\]
since $M$ is necessarily the only maximal element of its orbit. GEPP removes one transposition factor at each step, so after $k$ steps the remaining pivot permutation is $(M-1 \ \ i_{M-1})\cdots(k+1 \ \ i_{k+1})$, which is now an $(M-k)$-cycle on $[M] \setminus [k]$. So each step deletes the leading index from the cycle, and what remains is a cycle on the indices that have not yet been eliminated, which we call the \textit{surviving} indices. For a general $\tau \in S_M$, this happens within each cycle of $\tau$. The leading index is deleted from its cycle, with a pivot movement, unless it is the largest element of that cycle, when it is a fixed point of the remaining permutation and no pivot movement is needed. By \Cref{l:int_gepp gen}, the same holds for block matrices, now $d$ steps at a time, and a deleted index also passes its accumulated label on to its predecessor in the current, shortened cycle. We state this for a general block permutation, since we will use it again in \Cref{sec: leaf recursion} with the roles of the blocks reversed.

\begin{proposition}\label{prop: gepp general blocks}
    Let $\tau \in S_M$, let $\rho_1,\ldots,\rho_M \in S_d$, and let $\pi \in S_{Md}$ be given by
    \[
    \pi = \left(\tau \otimes \V 1_d\right) \cdot \bigoplus_{j=1}^M \rho_j.
    \]
    For each cycle $c$ of $\tau$, let $r_c$ be its length and $c^*$ its largest element, and put
    \begin{equation}\label{eq: product along cycle}
        \rho_c = \rho_{\tau^{r_c-1}(c^*)} \cdots \rho_{\tau(c^*)}\,\rho_{c^*}.
    \end{equation}
    Then, with the sums over the cycles $c$ of $\tau$,
    \begin{equation}\label{eq: cycles general blocks}
        \Pi(P_\pi) = \sum_{c} \left[(r_c - 1)\cdot d + \Pi(P_{\rho_c})\right], \qquad C(\pi) = \sum_{c} C(\rho_c).
    \end{equation}
    Moreover, if $\tau$ is an $M$-cycle, with $c$ its one cycle, then $A = P_\pi$ satisfies $A^{((M-1)d+1)} = \V I_{(M-1)d} \oplus P_{\rho_c}$.
\end{proposition}

\begin{proof}
    Let $A = P_\pi$ and $P_j = P_{\rho_j}$, so that $A$ has the form in \Cref{l:int_gepp gen}. We apply \Cref{l:int_gepp gen} $M$ times, to the column blocks $1,2,\ldots,M$ in order, and write $Q_\ell$ for the current label of a surviving column block $\ell$, starting from $Q_\ell = P_\ell$.

    We claim that after $k$ column blocks have been handled, the remaining block permutation is $\tau$ with $1,\ldots,k$ deleted from their cycles, and each surviving $\ell$ has the label
    \begin{equation}\label{eq: label along cycle}
        Q_\ell = P_{\tau^{r}(\ell)} \cdots P_{\tau^2(\ell)}P_{\tau(\ell)} P_\ell,
    \end{equation}
    where $\tau(\ell),\ldots,\tau^r(\ell) \le k$ are the eliminated indices that follow $\ell$ in its cycle of $\tau$, and $\tau^{r+1}(\ell) > k$ is the next surviving index. This holds for $k = 0$ with $r = 0$. For the inductive step, the remaining untriangularized matrix again has the form in \Cref{l:int_gepp gen}, now with leading index $a = k+1$ and labels $Q_\ell$.

    If $a$ is not the largest element of its cycle of $\tau$, then $a$ is not a fixed point of the remaining block permutation. Let $j$ be the surviving index that is sent to $a$. By \Cref{l:int_gepp gen}, each of the next $d$ GEPP steps needs a pivot movement, and these steps delete $a$ from its cycle and replace $Q_j$ by $Q_aQ_j$. By \eqref{eq: label along cycle}, the leftmost factor of $Q_j$ has index $\tau^{-1}(a)$ and the rightmost factor of $Q_a$ is $P_a$, so $Q_aQ_j$ again has the form \eqref{eq: label along cycle}, now running through $a$ and the eliminated indices that follow it.

    If $a = c^*$ is the largest element of its cycle $c$, then every other element of $c$ has been eliminated. So $a$ is a fixed point of the remaining block permutation, and $Q_a = P_{\rho_c}$ by \eqref{eq: label along cycle} with $r = r_c - 1$. By \Cref{l:int_gepp gen}, the next $d$ GEPP steps are GEPP applied to $P_{\rho_c}$, and no other label changes.

    So each cycle $c$ of $\tau$ accounts for $(r_c - 1)\cdot d$ pivot movements from its elements other than $c^*$, and for $\Pi(P_{\rho_c})$ more from $c^*$. This gives the first identity in \eqref{eq: cycles general blocks}, and the second follows from \eqref{eq: gepp equiv}, since
    \[
    C(\pi) = Md - \Pi(A) = \sum_c \left(d - \Pi(P_{\rho_c})\right) = \sum_c C(\rho_c).
    \]
    If $\tau$ is an $M$-cycle, then $c^* = M$, and after the first $(M-1)d$ GEPP steps only column block $M$ survives, with label $P_{\rho_c}$.
\end{proof}

We now return to butterfly permutations. For prime $p$, the block permutation $\zeta_p^t$ is either the identity or a single $p$-cycle, which gives the two cases of the cycle recursion.

\begin{corollary}\label{prop: number cycles butterfly}
    Let $p$ be prime, $n \ge 1$, and
    \begin{equation}\label{eq: butterfly perm kron}
    \pi_{n} = \left(\zeta_p^t \otimes \V1_{p^{n-1}}\right)
    \cdot \bigoplus_{j=1}^p \pi_{n-1}^{(j)} \in \B_n^{(p)}, \qquad \pi_{n-1}^{(j)} \in \B_{n-1}^{(p)}, \ j = 1,2,\ldots,p.
    \end{equation}
    Set $\sigma_t(j) = [-tj]_p$, where $[\ell]_p$ denotes the representative of $\ell$ modulo $p$ in $[p]$ (so $[p]_p = p$). Then
    \begin{equation}\label{eq: cycles butterfly recursive}
        C(\pi_n) = \begin{cases}
            \sum_{j=1}^p C(\pi_{n-1}^{(j)}), & t = 0,\\
            C\left(\pi_{n-1}^{(\sigma_t(1))}\pi_{n-1}^{(\sigma_t(2))}\cdots \pi_{n-1}^{(\sigma_t(p))}  \right), & t \ne 0.
        \end{cases}
    \end{equation}
    Moreover, let $A = P_{\pi_n}$, $P_j = P_{\pi_{n-1}^{(j)}}$ and $N = p^n$. If $t \ne 0$, then each of the first $\frac{p-1}p N$ GEPP steps on $A$ needs a pivot movement, and
    \begin{equation}\label{eq: k > 0}
        A^{\left(\frac{p-1}{p} N + 1\right)} = \V I_{\frac{p-1}{p} N} \oplus
        \prod_{j=1}^{p} P_{\sigma_t(j)}.
    \end{equation}
\end{corollary}

\begin{proof}
    We apply \Cref{prop: gepp general blocks} with $\tau = \zeta_p^t$, so that $\tau(j) = [j+t]_p$, and with $M = p$, $d = N/p$ and $\rho_j = \pi_{n-1}^{(j)}$. If $t = 0$, then $\tau$ is the identity, each $j$ is its own cycle, and \eqref{eq: cycles general blocks} is the sum over the $p$ blocks. If $t \ne 0$, then $\tau$ is a single $p$-cycle since $p$ is prime. Its largest element is $p$ and $\tau^i(p) = [it]_p$, so \eqref{eq: product along cycle} reads
    \[
    \rho_c = \rho_{[(p-1)t]_p}\cdots \rho_{[t]_p}\,\rho_{[pt]_p} = \prod_{j=1}^p \rho_{\sigma_t(j)},
    \]
    using $[(p-j)t]_p = [-tj]_p = \sigma_t(j)$. The last statement is the one for a single cycle in \Cref{prop: gepp general blocks}, where the first $\frac{p-1}pN$ GEPP steps are those for the indices other than $p$.
\end{proof}

In the matrix, for $t \ne 0$ we have $A = (P_1 \oplus \cdots \oplus P_{p-t}) \ominus (P_{p-t+1} \oplus \cdots \oplus P_p)$, and each set of $N/p$ GEPP steps moves the block in the leading block row down, where it picks up the label of the leading column block. This happens $t$ block rows at a time for the first $p-t$ sets of steps, after which the remaining $t \times t$ block matrix collapses from the left. The final label then reads off the cycle of $\zeta_p^t$ starting from $p$, from right to left.

\begin{example}
    For $p = 3$, $N = 3^n$ and $t = 1$, the block permutation is the 3-cycle $\tau = (1 \ 2 \ 3)$, and
    \begin{align*}
       A = A^{(1)} &= \begin{bmatrix}
        \V 0 & \V0 & P_3 \\ P_1 & \V0 & \V 0\\ \V0 & P_2 & \V 0
    \end{bmatrix}  = (P_1 \oplus P_2) \ominus P_3\\
    \longrightarrow A^{(N/3+1)} &= \V I_{N/3} \oplus \begin{bmatrix}
        \V 0 & P_1 P_3 \\ P_2 & \V 0
    \end{bmatrix}  = \V I_{N/3} \oplus (P_2 \ominus P_1P_3)\\
    \longrightarrow A^{(2N/3+1)} &= \V I_{2N/3} \oplus P_2P_1P_3.
    \end{align*}
    In the first set of steps, $P_3$ moves from block row $1$ down to block row $2$ and becomes $P_1P_3$, and in the second it moves down to block row $3$ and becomes $P_2P_1P_3$. Reading the indices of the final label from right to left follows the cycle $3 \mapsto 1 \mapsto 2$ of $\tau$, and it matches $\sigma_1(j) = [-j]_3$ for $j = 1,2,3$. For $t = 2$, the same steps on $A = P_1 \ominus (P_2 \oplus P_3)$ end with the label $P_1P_2P_3$.
\end{example}

\begin{remark}[Composite $m$]
\label{rmk: gepp composite}
    Taking $\tau = \zeta_m^t$ in \Cref{prop: gepp general blocks} gives the recursion for $\pi_n \in \B_n^{(m)}$ of the form \eqref{eq: butterfly perm kron}, with $m$ in place of $p$, for any $m \ge 2$. Let $g = \gcd(t,m)$, with $\gcd(0,m) = m$. Then $\tau(j) = [j+t]_m$ has $g$ cycles, each of length $L = m/g$, whose largest elements are $c = m-g+1,\ldots,m$, and so
    \begin{equation}\label{eq: cycles composite}
        C(\pi_n) = \sum_{c = m-g+1}^{m} C\left(\pi_{n-1}^{([c + (L-1)t]_m)} \cdots \pi_{n-1}^{([c+t]_m)}\, \pi_{n-1}^{(c)}\right).
    \end{equation}
    For $t = 0$ this is the sum over all $m$ blocks, and for $\gcd(t,m) = 1$ it is the single product in \eqref{eq: cycles butterfly recursive}.
\end{remark}

\begin{remark}[Following a point through the blocks]
\label{rmk: first return}
\Cref{prop: number cycles butterfly} can also be seen by following a point through the blocks. If the root shift is zero, each child block is invariant and cycle counts add. If the shift $t$ is nonzero, a point visits all $p$ blocks before returning to its initial block, successively visiting block indices $p, t, 2t, \ldots, (p-1)t$ modulo $p$. Since products act from right to left, the map that sends a point of the last block to the point where it next returns to that block is $\pi_{n-1}^{(\sigma_t(1))}\cdots\pi_{n-1}^{(\sigma_t(p))}$. Each cycle of this map corresponds to exactly one cycle of $\pi_n$, with its length multiplied by $p$. The GEPP computation above sees the same thing through the pivot movements on the permutation matrix $P_{\pi_n}$.
\end{remark}

\begin{remark}
\label{rmk: simple via gepp}
For simple butterfly permutations with level labels $x_1, \ldots, x_n$, every child is the same permutation $\rho = \pi(x_2,\ldots,x_n)$, so $\bigoplus_{j=1}^p \pi_{n-1}^{(j)} = \V 1 \otimes \rho$ and $\pi_n = \zeta_p^t \otimes \rho$. Using $\rho^p = \V 1$ in \Cref{prop: number cycles butterfly}, we have
\[
C(\pi_n) = \begin{cases}
    p\, C(\rho), & t = 0,\\
    p^{n-1}, & t \ne 0
\end{cases} \quad = p \cdot C(\rho) \delta_1 + \frac{N}p \cdot (1 - \delta_1),
\]
where $t = x_\varnothing = x_1$ is the root label and $\delta_j = \mathds 1(x_j = 0)$ for each $j$. Applied inductively down the levels, $C(\pi_n) = p^n \delta + \frac{N}p (1 - \delta)$ with $\delta = \prod_{j=1}^n \delta_j$, recovering \Cref{cor: simple prime}.
\end{remark}

\subsection{Products and recursive distributional equations}

We now return to general butterfly permutations. For the rest of the paper the arity is a prime $p$ unless stated otherwise, since the block permutation at each vertex is then the identity or a single cycle. The cycle recursion, the branching structure and the martingale limit all carry over to composite arity $m$, with the modifications in \Cref{rmk: gepp composite,rmk: composite orbit}. As seen in \Cref{prop: number cycles butterfly}, we need to understand the product of $p$ iid copies of previous level butterfly permutations. The next result shows a product of $k$ iid butterfly permutations is again a butterfly permutation with iid labels, now with law $\eta^{*k}$.

\begin{proposition}
\label{prop: convolution}
Let $\pi(\mathbf x_1)$, \ldots, $\pi(\mathbf x_k)$ be iid with law $\B_n^{(p)}(\eta)$, where each $\mathbf x_j = (\mathbf y_j^{(1)},\ldots,\mathbf y_j^{(p)},t_j)$ has iid $\eta$-distributed components. Define
\[
\pi(\tilde{\mathbf x}) = \prod_{j=1}^k \pi(\mathbf x_j), \qquad \tilde{\mathbf x} = (\tilde{\mathbf y}^{(1)},\ldots,\tilde{\mathbf y}^{(p)},\tilde t).
\]
Then $\pi(\tilde{\mathbf x}) \sim \B_n^{(p)}(\eta^{*k})$, where
\[
\tilde t = \sum_{j=1}^k t_j, \qquad \pi(\tilde{\mathbf y}^{(\ell)}) = \prod_{j=1}^k \pi\left( \mathbf y_j^{\left([\ell+\sum_{i=j+1}^k t_i]_p\right)}\right), \quad \forall \ell \in [p].
\]
In particular, $\tilde{\mathbf x}$ has iid $\eta^{*k}$-distributed components.
\end{proposition}

The proof is an induction on $n$ that follows the labels through the products level by level, and is given in \Cref{supp: total}.

\begin{example}
\label{ex: binary convolution}
    For binary labels, if $\pi_n,\pi_n' \sim \B_n^{(2)}(\eta)$ are independent, then $\pi_n \pi_n' \sim \B_n^{(2)}(\eta^{*2})$, where
    \[
    \eta^{*2}(0) = \eta(0)^2 + \eta(1)^2 = q^2 + (1-q)^2, \qquad q = \eta(0).
    \]
    In other words, if $\eta = \Bern(1-q)$, so that each label is $1$ (a $\ominus$) with probability $1-q$, then $\eta^{*2} = \Bern(2q(1-q))$, since the sum of two labels is $1$ exactly when they differ. Thus products of independent $\B_n^{(2)}(\eta)$ permutations again have iid label fields, with this new identity mass. This is only a statement about their laws, since multiplying butterfly permutations does not add their label vectors coordinatewise (only the root labels add directly).
\end{example}

The explicit coordinate formula in \Cref{prop: convolution} immediately implies that truncation commutes with multiplication.

\begin{corollary}
\label{cor: truncation commutes}
For $0 \le m \le n$, the depth-$m$ truncation map $\tau_m : \B_n^{(p)} \to \B_m^{(p)}$ is a group homomorphism:
\[
    \tau_m\left(\prod_{j=1}^k \pi(\mathbf{x}_j)\right) = \prod_{j=1}^k \tau_m(\pi(\mathbf{x}_j)).
\]
\end{corollary}

The proof is an induction on the depth using this formula, and is also given in \Cref{supp: total}. Neither \Cref{prop: convolution} nor \Cref{cor: truncation commutes} uses that $p$ is prime, and both hold for composite arity as well, with the same proofs.

We can now provide a full recursive distributional equation for the number of cycles of random butterfly permutations.

\begin{proposition}
\label{prop: random number cycles gen}
    Let $\pi_n \sim \B_n^{(p)}(\eta)$. Then
    \begin{equation}
    \label{eq: rde general}
        C(\pi_{n+1}) \stackrel{d}{=} \epsilon_n \cdot \sum_{j=1}^p C(\pi_{n}^{(j)}) + (1 - \epsilon_n) \cdot C(\tilde \pi_{n})
    \end{equation}
    for mutually independent $\pi_{n}^{(1)},\ldots,\pi_{n}^{(p)}, \tilde \pi_{n}$, $\epsilon_n$, where $\pi_{n}^{(j)} \sim \B_{n}^{(p)}(\eta)$ for each $j$, $\tilde \pi_{n} \sim \B_n^{(p)}(\eta^{* p})$, and $\epsilon_n \sim \Bern(\eta(0))$.
\end{proposition}

\begin{proof}
    Combine \Cref{prop: number cycles butterfly} and \Cref{prop: convolution}, with $\epsilon_n = \mathds 1(t = 0)$ for the root label $t$. The product branch is only used on the event $t \ne 0$, where the ordering $\sigma_t$ of the factors in \eqref{eq: cycles butterfly recursive} is a permutation of $[p]$. Conditional on each nonzero value of $t$, the product has law $\B_n^{(p)}(\eta^{*p})$ by \Cref{prop: convolution}, the same law for every $t \ne 0$, so on this event we can realize it as an independent copy $\tilde\pi_n$.
\end{proof}

\Cref{prop: random number cycles gen} enables us to completely characterize the number of cycles for random butterfly permutations built using $\eta$ when $\eta^{* p}$ can be exactly determined.

\begin{example}
    Suppose $\eta$ is a Dirac mass, with $k \in \mathbb F_p$ such that $\eta(k) = 1$. Then $\eta^{*p}(kp) = \eta^{*p}(0) = 1$, so that $\eta^{* p} = \delta_0$, the Dirac mass at $0$.

    If $k = 0$, then also $\eta = \delta_0$, so $\pi_n = \pi(\V 0) = \V 1$ and hence $C(\pi_n) = p^n$. If $k \ne 0$, then $\eta(0) = 0$ and so $C(\pi_n) = C(\tilde \pi_{n-1})$. Since $\tilde \pi_{n-1}\sim \B_{n-1}^{(p)}(\delta_0)$, we have $\tilde \pi_{n-1} = \V 1$ and hence $C(\pi_n) = p^{n-1}$.

    For example, for $p = 2$ and $\eta = \delta_1$, then $\pi_n = \pi(\V 1)$ is formed by the separable permutation with all internal nodes decorated with $\ominus$, so is the reverse permutation, $\pi_n = (1 \ N)(2 \ N-1) \cdots (N/2 \ N/2+1)$, with $C(\pi_n) = 2^{n-1}$.
\end{example}

A more interesting invariant measure on $\mathbb F_p$ under convolutions is the uniform measure, $\eta_{\textsc{unif}} = \Unif(\mathbb F_p)$. In this case,
\[
\B_n^{(p)}(\eta_{\textsc{unif}}) \stackrel{d}{=} \Unif(\B_n^{(p)}) \stackrel{d}{=} \Haar(\B_n^{(p)}).
\]
By the (left/right) invariance of the Haar measure, we have
\[
\prod_{j=1}^p \pi_{n}^{(j)} \stackrel{d}{=} \Unif(\B_n^{(p)})
\]
if the factors are independent and at least one is uniform on $\B_n^{(p)}$. This enables us to further simplify the recursive distributional equation in \Cref{prop: random number cycles gen}.

\begin{proposition}
\label{prop: uniform rde}
    Let $\pi_n \sim \Unif(\B_n^{(p)})$. Then $C(\pi_n)$ satisfies the recursive distributional equation
    \begin{equation}
    \label{eq: rde uniform cycle}
        C(\pi_{n+1}) \stackrel{d}{=} C(\pi_n^{(1)}) + \epsilon_n \cdot \sum_{j=2}^p C(\pi_{n}^{(j)}) = \sum_{j=1}^{\xi_n} C(\pi_n^{(j)}),
    \end{equation}
    where $\epsilon_n \sim \Bern(1/p)$ is independent of the iid uniform $\pi_n^{(j)}$, and $\xi_n = 1 + (p-1) \epsilon_n$. Moreover,
    \begin{equation}
    \label{eq: uniform cycle exp}
        \E[C(\pi_n)] = \lambda_p^n, \qquad \Var(C(\pi_n)) = \frac{(p-1)^2}{2p-1} \cdot (\lambda_p^{2n} - \lambda_p^n),\qquad \lambda_p = 2-\frac1p.
    \end{equation}
\end{proposition}
\begin{proof}
    The invariance of the uniform measure under convolution reduces \Cref{prop: random number cycles gen} to \eqref{eq: rde uniform cycle}, with $\tilde \pi_n \stackrel{d}{=} \pi_n^{(1)}$. The independent variable $\tilde \pi_n$ used in the product branch can be replaced in distribution by the first uniform child copy, since $(\tilde \pi_n, \pi_n^{(1)})$ are independent of the remaining factors and of $\epsilon_n$, so the mixture $\epsilon_n \cdot C(\pi_n^{(1)}) + (1-\epsilon_n) \cdot C(\tilde \pi_n)$ has the law of $C(\pi_n^{(1)})$ and is still independent of the remaining factors.

    Taking expectations in \eqref{eq: rde uniform cycle} gives
    \[
    \E[C(\pi_{n+1})] = \E[C(\pi_n)] + \frac{p-1}p  \cdot \E[C(\pi_n)] = \lambda_p \cdot \E[C(\pi_{n})].
    \]
    The result is then immediate from induction on $n$. For the variance computation, we use the law of total variance with \eqref{eq: rde uniform cycle} that yields
    \begin{align*}
        \Var(C(\pi_{n+1})) &= \E[\Var(C(\pi_{n+1}) \mid \xi_n)] + \Var(\E[C(\pi_{n+1})\mid \xi_n])\\
        &= \E[\xi_n \cdot \Var(C(\pi_n))] + \Var(\xi_n \cdot \lambda_p^n)\\&= \lambda_p \cdot \Var(C(\pi_n)) + \frac{(p-1)^3}{p^2} \cdot \lambda_p^{2n}.
    \end{align*}
    The variance formula then follows directly from induction using this recursion, since $\lambda_p^2 - \lambda_p = (2p-1)(p-1)/p^2$.
\end{proof}

\begin{remark}
\label{rmk: polynomial growth}
    We can now compare the number of cycles under iterated wreath products. If $\pi \sim \Unif(S_N)$, then both the mean and variance of $C(\pi)$ are of order $\log N$. For the single wreath products of \Cref{sec: cycles background} with fixed inner group, they still have logarithmic order in the permutation size.

    For iterated wreath products, we instead have polynomial growth. With $\pi_n \sim \Unif(\B_n^{(p)})$ of length $N = p^n$,
    \[
    \E[C(\pi_n)] = \lambda_p^n = N^{\alpha_p}, \qquad \Var(C(\pi_n)) = \frac{(p-1)^2}{2p-1} (\lambda_p^{2n} - \lambda_p^n) = \frac{(p-1)^2}{2p-1}N^{2\alpha_p} (1 + o(1)),
    \]
    where $\alpha_p = \log_p \lambda_p$ decreases to zero, with $\alpha_p = O(1/\log p)$. For example, $\alpha_2 = \log_2(3/2) \approx 0.585$, $\alpha_3 = \log_3(5/3) \approx 0.465$, and $\alpha_5 = \log_5(9/5) \approx 0.365$.

    The heights of the binary search trees of these permutations show the same jump. They have order $\log N$ for $\pi \sim \Unif(S_N)$ and for $\pi \sim \Unif(S_m \wr S_k)$ with $m$ fixed and $N = km$, while for $\pi_n \sim \Unif(\B_n^{(2)})$ the expected height lies between two positive powers of $N$ \cite{PZ2025heights}.
\end{remark}

\subsection{Revealing one level at a time}
\label{sec: leaf recursion}

The recursion \eqref{eq: rde uniform cycle} decomposes $\pi_{n+1}$ at the root, into its $p$ child blocks of size $p^n$. This is an identity in distribution, so it gives the mean and variance of $C(\pi_n)$ but not yet a martingale. For the generating tree coupling, we want to instead compare $\pi_{n+1}$ to $\pi_n$ itself, where both are built from the same labels and $\pi_{n+1}$ uses the additional labels at depth $n$. For this we decompose $\pi_{n+1}$ at the leaves, into $p^n$ blocks of size $p$. The block permutation is then $\pi_n$, and GEPP again gives the number of cycles.

Throughout, we list the vertices at depth $n$ in lexicographic order as $\V v_1,\ldots,\V v_{m^n}$, and we write $z_i = x_{\V v_i}$ for their labels. So $\pi_n$ is determined by the labels at depths less than $n$, and $\pi_{n+1}$ by these together with $z_1,\ldots,z_{m^n}$.

\begin{lemma}\label{lem: leaf recursion}
    Let $m \ge 2$ and $n \ge 0$. Then
    \begin{equation}\label{eq: leaf recursion}
        \pi_{n+1} = \left(\pi_n \otimes \V 1_m\right)\cdot\bigoplus_{i=1}^{m^n} \zeta_m^{z_i}.
    \end{equation}
    Equivalently, for $i \in [m^n]$ and $a \in [m]$,
    \begin{equation}\label{eq: leaf recursion coordinates}
        \pi_{n+1}\left(m(i-1) + a\right) = m\left(\pi_n(i) - 1\right) + [a + z_i]_m.
    \end{equation}
\end{lemma}

So $\pi_{n+1}$ sends the $i$th block of $m$ consecutive indices onto the $\pi_n(i)$th block, with a cyclic shift by the new label $z_i$. Note \eqref{eq: leaf recursion} has the same form as \eqref{eq: butterfly recursion}, now with $\pi_n$ in place of the root shift and with single shifts as the blocks.

\begin{proof}
    We induct on $n$. For $n = 0$, this is $\pi_1 = \zeta_m^{x_\varnothing}$. For $n \ge 1$, write $\pi_n^{(j)}$ and $\pi_{n-1}^{(j)}$ for the butterfly permutations of the subtree rooted at child $j$, and $t = x_\varnothing$. The depth-$n$ vertices below child $j$ are $\V v_i$ for $(j-1)m^{n-1} < i \le jm^{n-1}$, so the inductive hypothesis gives
    \[
    \bigoplus_{j=1}^m \pi_n^{(j)} = \bigoplus_{j=1}^m \left[\left(\pi_{n-1}^{(j)} \otimes \V 1_m\right) \cdot \bigoplus_{i = (j-1)m^{n-1}+1}^{jm^{n-1}} \zeta_m^{z_i}\right] = \left(\Big(\bigoplus_{j=1}^m \pi_{n-1}^{(j)}\Big) \otimes \V 1_m\right)\cdot \bigoplus_{i=1}^{m^n}\zeta_m^{z_i}.
    \]
    Since $\zeta_m^t \otimes \V 1_{m^n} = (\zeta_m^t \otimes \V 1_{m^{n-1}}) \otimes \V 1_m$, applying \eqref{eq: butterfly recursion} to $\pi_{n+1}$ and to $\pi_n$ along with the mixed-product property yields
    \begin{align*}
    \pi_{n+1} = \left(\zeta_m^t \otimes \V 1_{m^n}\right) \cdot \bigoplus_{j=1}^m \pi_n^{(j)} &= \left(\Big[\left(\zeta_m^t \otimes \V 1_{m^{n-1}}\right)\cdot\bigoplus_{j=1}^m \pi_{n-1}^{(j)}\Big] \otimes \V 1_m\right) \cdot \bigoplus_{i=1}^{m^n}\zeta_m^{z_i}\\
    &= \left(\pi_n \otimes \V 1_m\right)\cdot\bigoplus_{i=1}^{m^n} \zeta_m^{z_i}.
    \end{align*}
    The coordinate form \eqref{eq: leaf recursion coordinates} is \eqref{eq: leaf recursion} read one block at a time.
\end{proof}

We can now apply \Cref{prop: gepp general blocks} to \eqref{eq: leaf recursion}. For a cycle $c$ of $\pi_n$, viewed as a subset of $[m^n]$, we write $|c|$ for its length and
\[
S_c = \sum_{i \in c} z_i
\]
for the sum of the depth-$n$ labels along $c$. If the labels $z_i$ are iid with law $\eta$, then $S_c$ has law $\eta^{*|c|}$.

\begin{proposition}
\label{prop: orbit branching}
Let $p$ be prime and $n \ge 0$. Then
\begin{equation}\label{eq: cycles leaf recursion}
    C(\pi_{n+1}) = \sum_{c} C\big(\zeta_p^{S_c}\big) = \sum_c \big[1 + (p-1)\cdot\mathds 1(S_c = 0)\big],
\end{equation}
where the sum is over the cycles $c$ of $\pi_n$. More precisely, the $p\,|c|$ indices in the blocks $i \in c$ form $p$ cycles of $\pi_{n+1}$ of length $|c|$ if $S_c = 0$, and a single cycle of $\pi_{n+1}$ of length $p\,|c|$ if $S_c \ne 0$.

So if $\pi_n \sim \B_n^{(p)}(\eta)$ are coupled by the generating tree, then conditional on $\mathcal F_n$ each cycle of $\pi_n$ of length $\ell$ independently becomes
\[
\begin{cases}
p \text{ cycles of length } \ell, & \text{with probability } \eta^{*\ell}(0),\\
1 \text{ cycle of length } p\ell, & \text{with probability } 1 - \eta^{*\ell}(0),
\end{cases}
\]
in $\pi_{n+1}$. For uniform labels, $\eta^{*\ell}(0) = 1/p$ for every $\ell$, and so $(C(\pi_n))_{n \ge 0}$ is a BGW process adapted to $(\mathcal F_n)$ with offspring $\xi = 1 + (p-1)\Bern(1/p)$.
\end{proposition}

\begin{proof}
    By \Cref{lem: leaf recursion}, $\pi_{n+1}$ has the form in \Cref{prop: gepp general blocks} with $\tau = \pi_n$, $M = p^n$, $d = p$ and $\rho_i = \zeta_p^{z_i}$. The product \eqref{eq: product along cycle} along a cycle $c$ of $\pi_n$ is then $\rho_c = \zeta_p^{S_c}$, since the shifts commute. This is the identity if $S_c = 0$, with $p$ cycles, and a $p$-cycle otherwise, which gives \eqref{eq: cycles leaf recursion}.

    For the lengths, let $c$ be a cycle of $\pi_n$ of length $\ell$ and $i \in c$. Iterating \eqref{eq: leaf recursion coordinates}, the index $p(i-1) + a$ is sent by $\pi_{n+1}^j$ into the block $\pi_n^j(i) \ne i$ for $0 < j < \ell$, picking up the label of each block of $c$ once, and
    \[
    \pi_{n+1}^{\ell}\left(p(i-1) + a\right) = p(i-1) + [a + S_c]_p.
    \]
    If $S_c = 0$, every index in these blocks returns after $\ell$ steps, which gives $p$ cycles of length $\ell$. If $S_c \ne 0$, then an index first returns after $p\ell$ steps, which gives one cycle of length $p\ell$.

    Now let the labels be iid with law $\eta$. The cycles of $\pi_n$ are $\mathcal F_n$-measurable and partition $[p^n]$, and the labels $z_1,\ldots,z_{p^n}$ are independent of $\mathcal F_n$. So conditional on $\mathcal F_n$, the sums $S_c$ are independent, and $S_c$ is a sum of $|c|$ iid labels with law $\eta$, so $S_c$ has law $\eta^{*|c|}$. The uniform measure is invariant under convolution, which gives the last statement.
\end{proof}

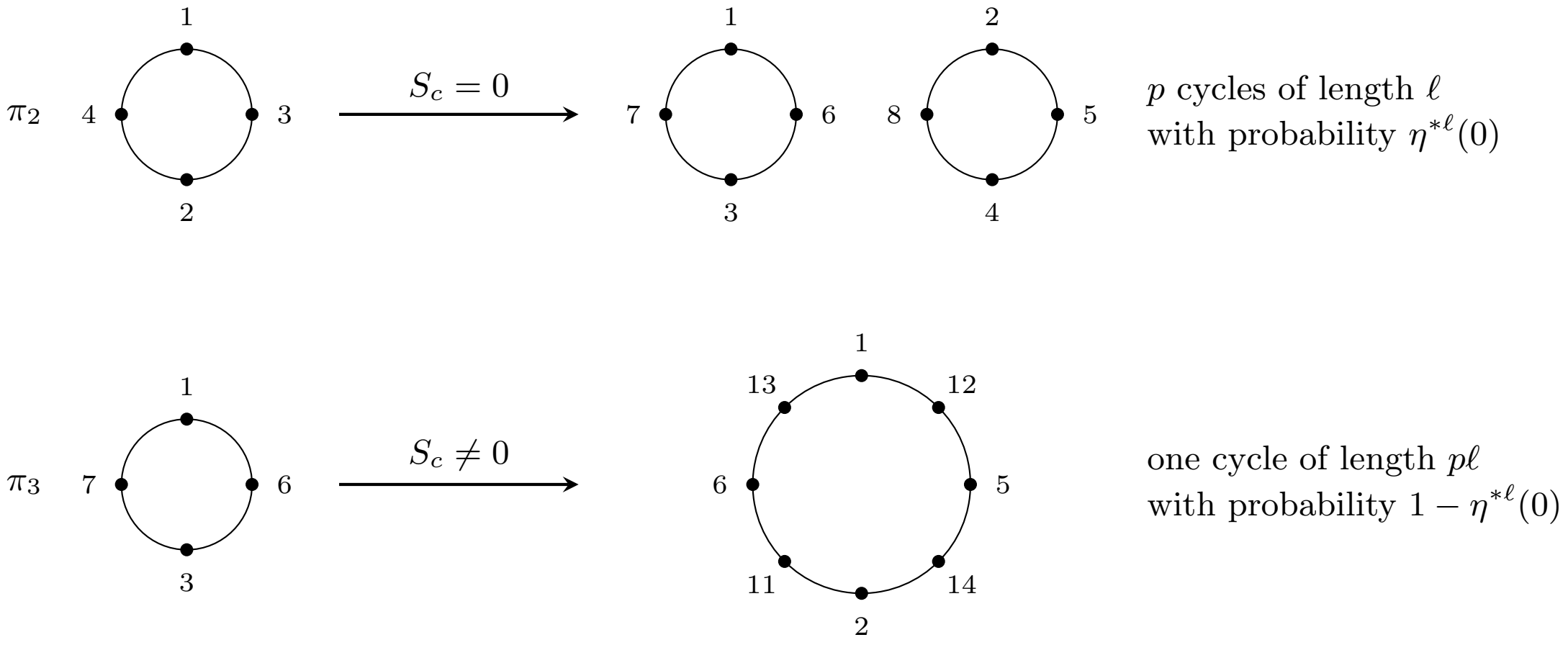
\begin{figure}[t]
\centering
\begin{tikzpicture}[dot/.style={circle, fill, inner sep=1.2pt}, lab/.style={font=\scriptsize}, >=stealth]
    % ---- split: pi_2 -> pi_3
    \begin{scope}[shift={(0,1.7)}]
        \draw (0,0) circle (0.6);
        \foreach \a/\t in {90/1,0/3,270/2,180/4} {\node[dot] at (\a:0.6) {}; \node[lab] at (\a:0.9) {\t};}
        \node[anchor=east] at (-1.2,0) {\small $\pi_2$};
        \draw[->, thick] (1.4,0) -- (3.6,0) node[midway, above] {\small $S_c = 0$};
        \draw (5.0,0) circle (0.6);
        \foreach \a/\t in {90/1,0/6,270/3,180/7} {\node[dot] at ([shift={(5.0,0)}]\a:0.6) {}; \node[lab] at ([shift={(5.0,0)}]\a:0.9) {\t};}
        \draw (7.4,0) circle (0.6);
        \foreach \a/\t in {90/2,0/5,270/4,180/8} {\node[dot] at ([shift={(7.4,0)}]\a:0.6) {}; \node[lab] at ([shift={(7.4,0)}]\a:0.9) {\t};}
        \node[anchor=west, align=left] at (8.7,0) {\small $p$ cycles of length $\ell$\\ \small with probability $\eta^{*\ell}(0)$};
    \end{scope}
    % ---- merge: pi_3 -> pi_4
    \begin{scope}[shift={(0,-1.7)}]
        \draw (0,0) circle (0.6);
        \foreach \a/\t in {90/1,0/6,270/3,180/7} {\node[dot] at (\a:0.6) {}; \node[lab] at (\a:0.9) {\t};}
        \node[anchor=east] at (-1.2,0) {\small $\pi_3$};
        \draw[->, thick] (1.4,0) -- (3.6,0) node[midway, above] {\small $S_c \ne 0$};
        \draw (6.2,0) circle (1.0);
        \foreach \a/\t in {90/1,45/12,0/5,315/14,270/2,225/11,180/6,135/13} {\node[dot] at ([shift={(6.2,0)}]\a:1.0) {}; \node[lab] at ([shift={(6.2,0)}]\a:1.3) {\t};}
        \node[anchor=west, align=left] at (8.7,0) {\small one cycle of length $p\ell$\\ \small with probability $1 - \eta^{*\ell}(0)$};
    \end{scope}
\end{tikzpicture}
\caption{The two outcomes in \Cref{prop: orbit branching} for $p = 2$ and a cycle $c$ of length $\ell = 4$, using the permutation of \Cref{fig:sep_binary_tree}. Each cycle is read clockwise from the top. Each index $i$ of the cycle is replaced by the two indices $2i-1$ and $2i$, and $S_c$ is the sum of the new labels along the cycle.}
\label{fig: orbit branching}
\end{figure}

\Cref{fig: orbit branching} shows both outcomes for the permutation of \Cref{fig:sep_binary_tree}. There $\pi_2 = (1\ 3\ 2\ 4)$ and the labels at depth $2$ are $(z_1,z_2,z_3,z_4) = (1,0,1,0)$, so $S_c = 0$ and the cycle splits into the two cycles of $\pi_3 = (1\ 6\ 3\ 7)(2\ 5\ 4\ 8)$. The labels at depth $3$ are $(1,0,1,0,0,1,0,1)$, so the cycle $(1\ 6\ 3\ 7)$ has $S_c = z_1 + z_6 + z_3 + z_7 = 1$ and becomes the single cycle $(1\ 12\ 5\ 14\ 2\ 11\ 6\ 13)$ of length $8$ of $\pi_4$ (as does the other cycle of $\pi_3$).

For nonuniform labels, the probability that a cycle splits depends on its length through $\eta^{*\ell}(0)$, so the total count need not be a BGW process. The number of fixed points is an exception, since a fixed point has $\ell = 1$ and becomes $p$ fixed points with probability $\eta(0)$ (\Cref{thm: fixed points bgw}). We return to the general case for biased binary labels in \Cref{sec: biased}, where the cycle lengths are tracked as types.

\begin{theorem}
\label{thm: cycles uniform}
Let $\mathcal{T} = [p]^*$ carry iid $\Unif(\mathbb F_p)$ labels, and let $\pi_n$ be the butterfly permutation generated by the labels at depths less than $n$. Put $\lambda_p = 2 - 1/p$ and
\begin{equation}
W_n(p) = C(\pi_n)/\lambda_p^n.
\end{equation}
Then $(W_n(p))_{n \ge 0}$ is a mean-one martingale with respect to the filtration $\mathcal{F}_n = \sigma(x_{\V v}: |\V v| < n)$. Moreover, there exists a nonnegative random variable $W(p)$, measurable with respect to $\mathcal F_\infty = \sigma\big(\bigcup_n \mathcal F_n\big)$, with $\E[W(p)] = 1$ such that
\begin{equation}
\label{eq: uniform as limit}
W_n(p) \xrightarrow[n \to \infty]{a.s.,\ L^2} W(p).
\end{equation}
\end{theorem}
\begin{proof}
    We want to show $W_n(p)$ is a mean-one martingale with respect to the labels already revealed. The cycles $c$ of $\pi_n$ are $\mathcal F_n$-measurable, while each $S_c$ is a sum of labels at depth $n$, so it is independent of $\mathcal F_n$ and uniform on $\mathbb F_p$. Taking the conditional expectation in \eqref{eq: cycles leaf recursion} then gives
    \[
    \E[C(\pi_{n+1}) \mid \mathcal F_n] = \sum_{c} \left[1 + (p-1) \cdot \P(S_c = 0)\right] = \sum_c \left(2 - \frac1p\right) = \lambda_p \cdot C(\pi_n).
    \]
    Thus $(W_n(p), \mathcal F_n)$ is a nonnegative martingale with $\E[W_n(p)] = \E[W_0(p)] = 1$. By \eqref{eq: uniform cycle exp},
    \[
    \sup_{n\ge 0}\E[W_n(p)^2] \le  1 + \frac{(p-1)^2}{2p-1} < \infty.
    \]
    The $L^2$ martingale convergence theorem gives \eqref{eq: uniform as limit}, and then
    \[
    \E[W(p)] = \lim_{n\to\infty} \E[W_n(p)]=1.
    \]
\end{proof}

A martingale that is bounded in $L^2$ converges in $L^2$, and so also in $L^r$ for $1 \le r \le 2$. We will see in \Cref{cor: moment convergence cycles} that every moment of $W_n(p)$ is bounded in $n$, so the convergence in \eqref{eq: uniform as limit} in fact holds in $L^r$ for every $r \ge 1$.

\begin{remark}
\label{rmk: composite orbit}
    For composite arity $m$, \Cref{lem: leaf recursion} and \Cref{prop: gepp general blocks} give in the same way
    \[
    C(\pi_{n+1}) = \sum_c C\big(\zeta_m^{S_c}\big) = \sum_c \gcd(m, S_c), \qquad S_c \in C_m,
    \]
    since $\zeta_m^s$ has $\gcd(m,s)$ cycles, with $\gcd(m,0) = m$. A cycle of length $\ell$ then becomes $\gcd(m,S_c)$ cycles, each of length $m\ell/\gcd(m,S_c)$. For uniform labels, the total count is a BGW process with offspring law $\gcd(m,U)$ for $U \sim \Unif(C_m)$, and
    \[
    \E[C(\pi_n)] = \lambda_m^n, \qquad \lambda_m = \E[\gcd(m,U)] = \frac1m \sum_{s=0}^{m-1} \gcd(m,s) = \sum_{e \mid m} \frac{\varphi(e)}{e},
    \]
    where $\varphi$ is Euler's totient function. For $m = p$ prime, $\gcd(p,0) = p$ and $\gcd(p,s) = 1$ for the other $p-1$ values of $s$, so that $\lambda_p = \frac1p(p + (p-1)) = 2 - 1/p$. The proof of \Cref{thm: cycles uniform} then gives that $C(\pi_n)/\lambda_m^n$ converges almost surely and in $L^2$ to a limit with mean one, where the $L^2$ bound now comes from the variance of a BGW process with bounded offspring. In the remainder of the paper we only consider the prime case for the total number of cycles, where the offspring law takes two values.
\end{remark}

\subsection{Fixed points for arbitrary labels}
\label{sec: fixed points}

The fixed points are the cycles of length $\ell = 1$ in \Cref{prop: orbit branching}, and for them the split probability $\eta^{*1}(0) = \eta(0)$ does not depend on anything else. So they form a BGW process by themselves, for every arity and every label law. For a fixed point $i$ of $\pi_n$, the product \eqref{eq: product along cycle} is the single shift $\zeta_m^{z_i}$, which has $m$ fixed points if $z_i = 0$ and none otherwise (as in \Cref{rmk: composite orbit}). Since the other cycles of $\pi_n$ produce no fixed points of $\pi_{n+1}$, this gives the following.

\begin{corollary}
    \label{thm: fixed points bgw}
    Let $m \ge 2$, and let $\pi_n \sim \B_n^{(m)}(\eta)$ be coupled by the generating tree, for any label law $\eta$ on $C_m$. Then $Z_n = C_1(\pi_n)$ is a BGW process adapted to $(\mathcal F_n)$ with offspring $\xi = m\Bern(\eta(0))$, and so $\E[\xi] = m\eta(0)$. Then by the extinction criterion and the Kesten--Stigum theorem \cite[Ch.~I]{Athreya_Ney},
    \begin{enumerate}[label=(\roman*)]
    \item if $\eta(0)\le 1/m$, then $Z_n \to 0$ almost surely;
    \item if $1/m < \eta(0) < 1$, then $Z_n/(m\eta(0))^n$ converges almost surely and in $L^2$ to a limit $W_1 = W_1(m,\eta(0))$ with $\E[W_1] = 1$, and $\P(W_1 = 0)$ is the extinction probability $\rho$, the root in $[0,1)$ of $\rho = 1 - \eta(0) + \eta(0)\rho^m$;
    \item if $\eta(0) = 1$, then $Z_n = m^n$.
    \end{enumerate}
\end{corollary}

At the root, the same statement reads
\begin{equation}
\label{eq: rde fixed coord}
    C_1(\pi_{n+1}) = \mathds 1(t = 0) \cdot \sum_{j=1}^m C_1\big(\pi_n^{(j)}\big),
\end{equation}
since the block permutation $\zeta_m^t$ has no fixed points when $t \ne 0$. The fixed-point process depends on the label law only through $\eta(0)$, as it does for simple labels, where $C_1(\pi_n) = N\cdot\mathds 1(\pi_n = \V 1)$ with $\P(\pi_n = \V 1) = \eta(0)^n$ by \Cref{thm: simple cycles}. In both cases $\E[C_1(\pi_n)] = (m\eta(0))^n$, but for simple labels the fixed points all survive or all vanish together, since each level shares a single label, and so the BGW process is replaced by $N\cdot\Bern(\eta(0)^n)$. For general labels, every label law with $\eta(0) = 1/m$ then has the same fixed-point process as the uniform model. In this critical case, $\E[C_1(\pi_n)] = 1$ and $\Var(C_1(\pi_n)) = (m-1)n$, and the classical results for critical BGW processes with finite offspring variance \cite[Ch.~I, Sec.~9]{Athreya_Ney}, namely Kolmogorov's estimate and Yaglom's exponential limit law, give the following.

\begin{corollary}
    \label{cor: fixed point asympt}
    If $\eta(0) = 1/m$, then
    \begin{equation}
    \label{eq: kolmogorov-yaglom}
        \mathbb P(C_1(\pi_n)>0) \sim \frac{2}{(m-1)n}, \qquad
        \left(\frac{C_1(\pi_n)}{n} \,\middle|\, C_1(\pi_n)>0\right) \Longrightarrow \mathrm{Exp}\left(\frac{2}{m-1}\right).
    \end{equation}
\end{corollary}

So the number of fixed points of a uniform butterfly permutation tends to zero in probability. Here $\mathrm{Exp}(\lambda)$ has rate $\lambda$, so the conditional limit has mean $(m-1)/2$. This is different from a single wreath product with a fixed transitive inner group, where the number of fixed points has a compound Poisson limit with mean one. For example, for a uniform element of $C_p \wr S_k$ it converges to $p \cdot \mathrm{Poisson}(1/p)$ as $k \to \infty$ \cite[Theorem~6]{Diaconis_Tung_2024}.

\begin{remark}[Comparison with the orbit tree]
\label{rmk: root induction martingale}
    Ab\'ert and Vir\'ag \cite{Abert_Virag_2005} describe a uniform element of an iterated wreath product through its orbit tree. For uniform labels, \Cref{prop: orbit branching} is their Proposition 2.5 for the number of cycles, which they state for iterated wreath products of any permutation group, so it also covers composite arity. The survival probability in \Cref{cor: fixed point asympt} is their Corollary 2.6, and the conditional limit then follows from Yaglom's theorem. The cycle lengths form the branching random walk of their Proposition 2.11 (see \Cref{rmk: brw comparison}). Their argument also extends to iid labels, since whether a cycle splits depends only on the labels at the next level along it, which are independent of the levels above. Here these come out of GEPP applied to the two block forms \eqref{eq: butterfly recursion} and \eqref{eq: leaf recursion} of a butterfly permutation, which also give the root recursion of \Cref{prop: number cycles butterfly}, the exact laws at finite $n$, and the link to pivot counts in \Cref{cor: gepp butterfly matrix}.
\end{remark}

As an application, we get the limiting behavior of the number of pivot movements GEPP needs on a uniform butterfly matrix. The butterfly matrices can be built on the same generating tree as the permutations, now with an angle at each vertex instead of a label. For angles $(\theta_{\V v})_{\V v \in [2]^*}$, let $B_0 = 1$ and
\[
B_{n} = (R_{\theta_\varnothing} \otimes \V I_{2^{n-1}})\big(B_{n-1}^{(1)} \oplus B_{n-1}^{(2)}\big), \qquad R_\theta = \begin{bmatrix} \cos\theta & \sin\theta\\ -\sin\theta & \cos\theta \end{bmatrix},
\]
where $B_{n-1}^{(j)}$ is built in the same way from the angles in the subtree rooted at child $j$. So $B_n$ uses the angles at depths less than $n$, and if the angles are iid $\Unif([0,2\pi))$ then $B_n \sim \B(N,\Sigma_S)$ is a uniform (scalar) butterfly matrix of order $N = 2^n$ \cite{kenji}.

\begin{corollary}
\label{cor: gepp butterfly matrix}
    Let $(\theta_{\V v})_{\V v \in [2]^*}$ be iid $\Unif([0,2\pi))$, and let $B_n \sim \B(N,\Sigma_S)$ be built from the angles at depths less than $n$ as above. Then
    \[
    \frac{N - \Pi(B_n)}{(3/2)^n} \xrightarrow[n \to \infty]{a.s.,\ L^2} W(2).
    \]
    In particular, $\E[\Pi(B_n)] = N - (3/2)^n$.
\end{corollary}

\begin{proof}
    Let $x_{\V v} = \mathds 1(|\tan\theta_{\V v}| > 1)$, which are iid $\Unif(\mathbb F_2)$. By \cite[Proposition 4 and Theorem 5]{kenji}, almost surely the GEPP permutation of $B_n$ satisfies the recursion
    \[
    \pi(B_n) = \big(\pi(B_{n-1}^{(1)}) \oplus \pi(B_{n-1}^{(2)})\big)\cdot\big(\zeta_2^{x_\varnothing} \otimes \V 1_{2^{n-1}}\big),
    \]
    which is \eqref{eq: butterfly recursion} with the two factors in the other order. Since $\zeta_2$ is its own inverse, taking inverses moves the root shift to the left and replaces both child permutations by their inverses. By induction from $B_0 = 1$, we have $\pi(B_n)^{-1} = \pi(\V x)$ for every $n$, where $\V x$ holds the labels at depths less than $n$. A permutation and its inverse have the same number of cycles, so $N - \Pi(B_n) = C(\pi(\V x))$ by \eqref{eq: gepp equiv}, and the result follows from \Cref{thm: cycles uniform}.
\end{proof}

For any other sequence of random matrices whose GEPP permutations are uniform on $\B_n^{(2)}$, the same limit holds in distribution. \Cref{cor: gepp butterfly matrix} also explains the pivot movement experiments for random butterfly matrices in \cite[Figure 4]{P24}, whose shape matches that of $W(2)$ after normalizing $N - \Pi(B_n)$ by $(3/2)^n$.

\subsection{Simple butterfly permutations}
\label{sec: simple}

For $\V x = (x_1,\ldots,x_n) \in C_m^n$, the simple butterfly permutation $\pi(\V x) = \bigotimes_{j=1}^n \zeta_m^{x_j}$ acts on $C_m^n$ by translation. To see this, for $\ell \in [N]$ write
\[
\V e_\ell = \bigotimes_{j=1}^n \V e_{\ell_j+1}, \qquad \ell - 1 = \sum_{j=1}^n \ell_j m^{n-j},
\]
using the $m$-ary representation of $\ell - 1$ (the first factor corresponds to the largest power of $m$). The mixed-product property then gives
\[
P_{\pi(\V x)}\V e_\ell = \bigotimes_{j=1}^n P_{\zeta_m^{x_j}} \V e_{\ell_j + 1} = \bigotimes_{j=1}^n \V e_{[\ell_j + x_j + 1]_m}.
\]
Hence the orbit of any $a \in C_m^n$ is $a + \langle \V x \rangle$, so every orbit has the same length
\begin{equation}
\label{eq: simple order}
d(\V x) = \operatorname{lcm}_{1 \le j \le n} \frac{m}{\gcd(m, x_j)},
\end{equation}
using the conventions $\gcd(m,0) = m$ and that the empty least common multiple is one. Hence,
\begin{equation}
\label{eq: simple classification}
C_d(\pi(\V x)) = \frac{m^n}{d}\,\mathds 1\{d = d(\V x)\}.
\end{equation}
This classifies the full cycle structure for every arity and every label vector. Since all cycles of $\pi(\V x)$ have the common length $d(\V x)$, which is also the order of $\pi(\V x)$, the cycle counts of a random simple butterfly permutation come down to the law of its order. We write $a \mid b$ when $a$ divides $b$. For $d \mid m$, let $H_d = (m/d)\mathbb Z/m\mathbb Z$ be the subgroup of $C_m$ of order $d$, so that $x \in C_m$ has order dividing $d$ exactly when $x \in H_d$.

\begin{theorem}
\label{thm: simple cycles}
    Let $m \ge 2$, let $\eta$ be a probability measure on $C_m$, and let $\pi_n \sim \B_{n,s}^{(m)}(\eta)$ with $N = m^n$. Let $D_n$ be the order of $\pi_n$. Then every cycle of $\pi_n$ has length $D_n$, so that
    \[
    C(\pi_n) = C_{D_n}(\pi_n) = \frac{N}{D_n},
    \]
    and for each $d \mid m$, the event $\{D_n \mid d\}$ that $D_n$ divides $d$ has
    \[
    \P(\{D_n \mid d\}) = \eta(H_d)^n.
    \]
    The law of $D_n$ follows from these by M\"obius inversion over the divisors of $m$. Moreover, let $d_\eta$ be the order of the subgroup generated by the support of $\eta$. Then
    \[
    \P(D_n \ne d_\eta) \le \sum_{e \mid d_\eta,\, e < d_\eta} \eta(H_e)^n \xrightarrow[n\to\infty]{} 0
    \]
    exponentially fast, and so $(d_\eta/N) \cdot C(\pi_n) \to 1$ in probability.
\end{theorem}

\begin{proof}
    By \eqref{eq: simple order}, $D_n = d(\V x)$ divides $d$ exactly when each label $x_j$ has order dividing $d$, that is, when each $x_j \in H_d$. Since the labels are iid, this happens with probability $\eta(H_d)^n$.

    For the last part, recall that a cyclic group has exactly one subgroup of each order dividing its own. So $H_{d_\eta}$ is the subgroup generated by the support of $\eta$, which gives $\eta(H_{d_\eta}) = 1$, and so $D_n$ always divides $d_\eta$. If $e$ is a proper divisor of $d_\eta$, then $H_e$ is a proper subgroup of $H_{d_\eta}$, so it misses part of the support of $\eta$ and $\eta(H_e) < 1$. Now if $D_n \ne d_\eta$, then $D_n$ must divide one of these proper divisors $e$. Summing $\P(\{D_n \mid e\}) = \eta(H_e)^n$ over them then bounds $\P(D_n \ne d_\eta)$, and each term decays exponentially since $\eta(H_e) < 1$.
\end{proof}

The only information needed on $\eta$ is its mass on each subgroup of $C_m$. For uniform labels, $\eta(H_d) = d/m$ and $d_\eta = m$, so $\P(\{D_n \mid d\}) = (d/m)^n$. In particular, a uniform simple butterfly permutation consists of $N/m$ cycles of length $m$, except on an event of exponentially small probability.

For prime arity $m = p$, the only subgroups are $H_1 = \{0\}$ and $H_p = C_p$, so $\pi_n$ is either the identity, with probability $\eta(0)^n$, or a product of $N/p$ disjoint $p$-cycles. This gives the following.

\begin{corollary}
\label{cor: simple prime}
    Let $\pi_n \sim \B_{n,s}^{(p)}(\eta)$ with $q := \eta(0) \in (0,1)$ and $N = p^n$ for $p$ prime, and let $\delta = \mathds 1(\pi_n = \V 1) \sim \Bern(q^n)$. Then
    \begin{align*}
        C(\pi_n) = \frac{N}p \cdot \left(1 + (p-1) \delta \right), \qquad C_1(\pi_n) = N \delta, \qquad C_p(\pi_n) = \frac{N}p (1-\delta),
    \end{align*}
    and $C_k(\pi_n) = 0$ for $k \not\in\{1,p\}$. Moreover,
    \begin{align*}
        \frac{p}{N} \cdot C(\pi_n) \xrightarrow[n \to \infty]{\mathbb P} 1, \qquad C_1(\pi_n) \xrightarrow[n \to \infty]{\mathbb P} 0, \qquad \frac{p}{N} \cdot C_p(\pi_n) \xrightarrow[n \to \infty]{\mathbb P} 1.
    \end{align*}
\end{corollary}

For a prime power $m = p^e$, the subgroups $H_1 \subset H_p \subset \cdots \subset H_{p^e}$ form a chain, so $D_n = p^{K_n}$ with $\P(K_n \le k) = \eta(H_{p^k})^n$ for integers $0 \le k \le e$, which is $p^{n(k-e)}$ for uniform labels. For general $m = \prod_i p_i^{e_i}$, the Chinese remainder theorem splits $C_m$ into its prime-power parts, and $D_n$ is the product of the orders of the corresponding parts of $\pi_n$. The same counts for prime $p$ can also be read off from the cycle recursion of \Cref{prop: number cycles butterfly} (see \Cref{rmk: simple via gepp}).

\begin{remark}
    The uniform binary case was already known. As part of \cite[Theorem 1]{P24}, the first author showed $\Pi(B) \stackrel{d}{=} \frac{N}2 \cdot \Bern\left(1 - \frac1N\right)$ for a uniform simple butterfly matrix $B \sim \B_s(N,\Sigma_S)$, and that GEPP on such $B$ yields a uniform element of $\B_{n,s}^{(2)}$ (see also \cite[Proposition SM2.1]{PT23}), by cataloging the simple butterfly permutations by their GEPP pivot locations. Since $C(\pi) = N - \Pi(P_\pi)$, this is \Cref{cor: simple prime} for $p = 2$ and $\eta(0) = 1/2$.
\end{remark}

\section{The limiting law for uniform cycle counts}
\label{sec: W(p)}

We now study the limit laws $W(p)$. Recall $\E[W(p)] = 1$ for every prime $p$. By \Cref{prop: orbit branching}, $(C(\pi_n))_{n \ge 0}$ is a supercritical BGW process with offspring $\xi = 1 + (p-1)\Bern(1/p)$, and $W(p)$ is its martingale limit. We proceed in two steps. In \Cref{sec: smoothing}, we work directly with the recursion \eqref{eq: rde uniform cycle}, which passes to the limit as a distributional fixed-point equation for $W(p)$, and gives its moments and moment generating function. In \Cref{sec: BGW identification}, we then bring in classical results on martingale limits of BGW processes, which give a density, a local limit theorem (LLT), and tail asymptotics (\Cref{prop: W(p) density} and \Cref{prop: tails}).

\subsection{The fixed-point equation and moments}
\label{sec: smoothing}

The martingale limit $W$ of a supercritical BGW process with offspring $\xi$ and mean $\mu$ satisfies $W \stackrel{d}{=} \mu^{-1}\sum_{j=1}^{\xi} W_j$ for iid copies $W_j$ of $W$ that are independent of $\xi$, found by splitting the process at the first generation. The map taking the law of the $W_j$ to the law of the right-hand side is called a \textit{smoothing transform} \cite{aldous_rde,Alsmeyer2012,Liu_1998}. For $W(p)$, this equation is the limit of \eqref{eq: rde uniform cycle}, and we first show it determines $W(p)$.
\begin{proposition}
    \label{prop: smoothing transform fixed point}
    Let $p$ be prime and $\lambda_p = 2 - \frac1p$. Define the smoothing transform $T$ by
    \[
    T(\mu) = \mathcal{L}\left(\frac{1}{\lambda_p}\sum_{j=1}^{\xi} X_j\right), \qquad \xi = \begin{cases} 1 & \text{with probability } 1-1/p,\\ p & \text{with probability } 1/p, \end{cases}
    \]
    where $X_1,\ldots,X_p \sim \mu$ are iid and independent of $\xi$.
    Then $W(p)$ is a fixed point of $T$, that is, $W(p) \stackrel{d}{=} \lambda_p^{-1}\sum_{j=1}^{\xi} W_j$ for iid copies $W_j$ of $W(p)$ that are independent of $\xi$, and it is the only fixed point of $T$ on $[0,\infty)$ with mean one.
\end{proposition}

\begin{proof}
    By \Cref{prop: orbit branching}, $C(\pi_n)$ is a BGW process with offspring $\xi$, and $W(p)$ is its martingale limit with mean one by \Cref{thm: cycles uniform}. Splitting the process at the first generation shows $W(p)$ is a fixed point of $T$. For uniqueness, let $X \ge 0$ be a fixed point with $\E[X] = 1$, and let $\varphi(t) = \E[e^{-tX}]$ for $t \ge 0$. Iterating the fixed-point equation $n$ times writes $X$ as $\lambda_p^{-n}$ times a sum of $L_n$ iid copies of $X$, where $(L_n)$ is the BGW process with offspring $\xi$, independent of the copies. So
\[
\varphi(t) = \E\left[\varphi(t/\lambda_p^n)^{L_n}\right] = \E\left[\exp\left(L_n \log\varphi(t/\lambda_p^n)\right)\right].
\]
Since $\E[X] = 1$, we have $\log\varphi(s) = -s + o(s)$ as $s \downarrow 0$, and $L_n/\lambda_p^n \to W(p)$ almost surely, so the integrand tends to $e^{-tW(p)}$. It is bounded by one, so dominated convergence gives $\varphi(t) = \E[e^{-tW(p)}]$ for all $t \ge 0$, and $X \stackrel{d}{=} W(p)$.
\end{proof}

Next, we want to show the moments of $W(p)$ are finite. The fixed-point equation then lets us compute them one at a time, since the $k$th moment of the right-hand side involves only lower moments besides a multiple of $m_k$ itself.

\begin{corollary}
\label{cor: moment convergence cycles}
Let $p$ be prime and write $m_k = \mathbb{E}[W(p)^k]$. Then $m_k$ is finite for all $k \ge 1$, with $m_0 = m_1 = 1$, and for $k \ge 2$,
\begin{equation}
\label{eq: final cycles moment recursion}
    m_k = \frac1p \cdot \frac1{\lambda_p^k - \lambda_p} \cdot
\sum_{
\substack{
i_1+\cdots+i_p=k\\
0 \le i_j<k \ \forall j
}}
\binom{k}{i_1,\ldots,i_p}
\prod_{j=1}^p
m_{i_j}.
\end{equation}
In particular,
\[
    \mathrm{Var}(W(p)) = \frac{(p-1)^2}{2p-1}.
\]
\end{corollary}

The proof bounds the moments of $W_n(p)$ uniformly in $n$ by the same expansion at finite level, and is given in \Cref{supp: W}.

Since $\sup_n \E[W_n(p)^k] < \infty$ for every $k$, the almost sure convergence $W_n(p) \to W(p)$ of \Cref{thm: cycles uniform} also holds in $L^r$ for every $r \ge 1$. The first few moments for $p = 2$ are listed in \Cref{app: moments}.

\begin{proposition}
\label{prop: cycles mgf entire}
    The moment generating function $M_p(z)=\mathbb{E}[e^{zW(p)}]$ is entire and satisfies the dilation functional equation
    \begin{equation}
    \label{eq: mgf functional equation}
        M_p(\lambda_p z) = \left(1-\frac{1}{p}\right)M_p(z) + \frac{1}{p}M_p(z)^p.
    \end{equation}
\end{proposition}

\begin{proof}
    By \Cref{prop: tails}(ii), $-\log \P(W(p) > x)$ grows like $x^{\tau_p/(\tau_p-1)}$ with $\tau_p/(\tau_p-1) > 1$, so $\E[e^{r W(p)}] < \infty$ for every $r > 0$, and $M_p$ is entire. The functional equation \eqref{eq: mgf functional equation} follows by taking expectations in the fixed-point equation of \Cref{prop: smoothing transform fixed point}.
\end{proof}

In particular, the law of $W(p)$ is determined by its moments, which are given by \eqref{eq: final cycles moment recursion}. Here we use the tail theorem of \cite{Jones2004} directly, which does not rely on \Cref{prop: cycles mgf entire}.

\begin{remark}[Centralizers of Sylow elements]
\label{rmk: palfy szalay}
    The law of $W(p)$ already appears, up to scaling, in the work of P\'alfy and Szalay \cite{PS89} on centralizers. For $\pi \in \B_n^{(p)}$, let
    \[
    \gamma(\pi) = \log_p \left|\{\rho \in \B_n^{(p)} : \rho\pi = \pi\rho\}\right|
    \]
    be the logarithm of the order of the centralizer of $\pi$ within $\B_n^{(p)}$, and let $\gamma_n = \gamma(\pi_n)$ for $\pi_n \sim \Unif(\B_n^{(p)})$. (As with cycle statistics, the law of $\gamma_n$ is the same for a uniform element of any $p$-Sylow subgroup of $S_{p^n}$.) In the notation of \Cref{prop: number cycles butterfly}, the recursion in the proof of \cite[Proposition 7]{PS89} reads
    \[
    \gamma(\pi_n) = \begin{cases}
        \sum_{j=1}^p \gamma\big(\pi_{n-1}^{(j)}\big) + \delta, & t = 0,\\[2pt]
        1 + \gamma\big(\pi_{n-1}^{(\sigma_t(1))}\pi_{n-1}^{(\sigma_t(2))}\cdots \pi_{n-1}^{(\sigma_t(p))}\big), & t \ne 0,
    \end{cases}
    \]
    where $\delta = 1$ if $\pi_{n-1}^{(1)},\ldots,\pi_{n-1}^{(p)}$ are all conjugate in $\B_{n-1}^{(p)}$, and $\delta = 0$ otherwise. This is the cycle recursion \eqref{eq: cycles butterfly recursive} with an additional term of at most one in each case. Taking expectations as in \Cref{prop: uniform rde}, and using $\lambda_p - 1 = 1 - 1/p$, we have
    \[
    \E[\gamma_n] = \E[C(\pi_n)] - 1 + \frac1p\sum_{k=0}^{n-1} \lambda_p^{n-1-k}\beta_k, \qquad \frac{\E[\gamma_n]}{\lambda_p^n} \longrightarrow L := 1 + \frac1p\sum_{k \ge 0}\frac{\beta_k}{\lambda_p^{k+1}},
    \]
    where $\beta_k$ is the probability that $p$ independent uniform elements of $\B_k^{(p)}$ are all conjugate (this is \cite[Proposition 10]{PS89}).

    P\'alfy and Szalay show $\gamma_n/\lambda_p^n$ converges in distribution to a continuous law $F$ on $[0,\infty)$ with mean $L$ \cite[Theorem 11]{PS89}, whose characteristic function $\varphi$ satisfies $\varphi(\lambda_p t) = \Phi(\varphi(t))$ \cite[(10.7)]{PS89}, with $\Phi(u) = (1-\frac1p)u + \frac1p u^p$ as in \eqref{eq: mgf functional equation}. The right-hand side is the characteristic function of $\lambda_p^{-1}\sum_{j=1}^{\xi} X_j$ at $\lambda_p t$, for iid $X_j \sim F$ independent of $\xi$, so $F$ is a fixed point of the smoothing transform of \Cref{prop: smoothing transform fixed point}, now with mean $L$. By the uniqueness in \Cref{prop: smoothing transform fixed point}, applied to $F$ scaled by $1/L$, $F$ is the law of $L \cdot W(p)$. The moment recursion, entire moment generating function, density, and tail exponents in this section describe $F$ as well.
\end{remark}

\subsection{BGW identification and local limits}
\label{sec: BGW identification}

We now use that $W(p)$ is the martingale limit of a BGW process. We first record this in the form we will cite, with the notation $(L_n)$ and $L(p)$ that matches the BGW literature.

\begin{corollary}
    \label{cor: BGW identification}
    Let $\xi$ be as in \Cref{prop: smoothing transform fixed point}, so that $\E[\xi] = \lambda_p > 1$ and $\E[\xi \log \xi] = \log p < \infty$, and let $(L_n)_{n \ge 0}$ be a BGW process with offspring $\xi$ and martingale limit $L(p) = \lim_{n\to\infty} L_n/\lambda_p^n$. If $\pi_n \sim \Unif(\B_n^{(p)})$ are coupled by the generating tree, then
    \[
    (C(\pi_n))_{n \ge 0} \stackrel{d}{=} (L_n)_{n \ge 0}, \qquad W(p) \stackrel{d}{=} L(p).
    \]
\end{corollary}

\begin{proof}
    By \Cref{prop: orbit branching}, $(C(\pi_n))_{n\ge0}$ is a BGW process with offspring $\xi$ started from $C(\pi_0) = 1$, and $W(p)$ is its martingale limit by \Cref{thm: cycles uniform}.
\end{proof}

We got the BGW structure in \Cref{prop: orbit branching} by applying GEPP at the leaves of the tree. The root recursion of \Cref{prop: number cycles butterfly} also gives it by itself, once we apply it to all levels at the same time.

\begin{corollary}
\label{cor: joint BGW}
Let $\mathcal T = [p]^*$ carry iid $\Unif(\mathbb F_p)$ labels, with root label $t = x_\varnothing$. For $j \in [p]$, let $\pi_n^{(j)}$ be the butterfly permutation generated by the labels at relative depths less than $n$ in the subtree rooted at child $j$. Then for every $n \ge 0$,
\begin{equation}\label{eq: root recursion all levels}
C(\pi_{n+1}) = \begin{cases}
    \sum_{j=1}^p C\big(\pi_n^{(j)}\big), & t = 0,\\[2pt]
    C(\rho_n), \qquad \rho_n = \pi_n^{(\sigma_t(1))}\pi_n^{(\sigma_t(2))}\cdots\pi_n^{(\sigma_t(p))}, & t \ne 0.
\end{cases}
\end{equation}
Set $\rho_n = \pi_n^{(1)}$ when $t = 0$. Then $(\rho_n)_{n \ge 0}$ is the sequence of butterfly permutations generated by a single labeling of $\mathcal T$ with iid $\Unif(\mathbb F_p)$ labels that is independent of $t$. So with $\xi = 1 + (p-1)\mathds 1(t = 0)$,
\[
\big(C(\pi_{n+1})\big)_{n \ge 0} \stackrel{d}{=} \Big(\sum_{i=1}^{\xi} C^{(i)}_n\Big)_{n \ge 0},
\]
where the processes $(C_n^{(i)})_{n\ge0}$ are iid copies of $(C(\pi_n))_{n \ge 0}$, independent of $\xi$.
\end{corollary}

\begin{proof}
The identity \eqref{eq: root recursion all levels} is \Cref{prop: number cycles butterfly} applied to $\pi_{n+1}$ for each $n$. If $t = 0$, the $p$ subtrees carry independent labels, so the processes $(C(\pi_n^{(j)}))_{n \ge 0}$ are $p$ independent copies of the original process, and they are independent of $t$. In particular, so is $(C(\rho_n))_{n\ge0}$ on this event.

Now let $t \ne 0$. By \Cref{prop: convolution}, each $\rho_n$ is a butterfly permutation, say with label vector $\tilde{\V x}_n$. By \Cref{cor: truncation commutes}, truncating $\rho_{n+1}$ to depth $n$ gives the product of the truncations of its factors, which is $\rho_n$. So $\tilde{\V x}_{n+1}$ extends $\tilde{\V x}_n$ by one more level of labels, and together they define a labeling $\tilde{\V x}$ of $\mathcal T$ whose labels at depths less than $n$ generate $\rho_n$. By \Cref{prop: convolution} again, for every $n$ the labels of $\tilde{\V x}$ at depths less than $n$ are iid uniform, and their law does not depend on the value of $t$. Hence $\tilde{\V x}$ has iid $\Unif(\mathbb F_p)$ labels and is independent of $t$, and $(C(\rho_n))_{n \ge 0}$ is a copy of the original process.

Combining both cases gives the last identity. This says the process splits at the first generation into $\xi$ independent copies of itself, which is the defining property of a BGW process with offspring $\xi$. Applying the same identity within each copy, induction on $n$ shows $(C(\pi_k))_{k \le n}$ and $(L_k)_{k \le n}$ have the same law for every $n$.
\end{proof}

\begin{remark}
\label{rmk: two routes BGW}
So GEPP gives the BGW structure of the number of cycles in two ways, at the leaves in \Cref{prop: orbit branching} and at the root in \Cref{cor: joint BGW}. The leaf form follows how each cycle changes when a level of labels is revealed, and it gives statements conditional on $\mathcal F_n$. The root form is the one behind the exact finite-$n$ statistics in this paper (means, variances, moment recursions, the $p$-butterfly Stirling numbers, and the fixed-length means of \Cref{sec: fixed lengths}). For nonuniform labels, the product $\rho_n$ has label law $\eta^{*p}$ in place of $\eta$ when $t \ne 0$, so in general it is not a copy of the original process, and the number of cycles need not be a single-type BGW process (\Cref{prop: biased multitype}). It can still be one. For $p = 3$ and $\eta = (\frac13, \frac23, 0)$, the two nontrivial Fourier coefficients of $\eta$ are $\pm i/\sqrt 3$, so $\eta^{*\ell}(0) = \frac13$ for every odd $\ell$. Since every cycle length is a power of $3$, each cycle splits with probability $\frac13$ by \Cref{prop: orbit branching}, exactly as for uniform labels, even though $\eta^{*3} = (\frac13, \frac29, \frac49) \ne \eta$.
\end{remark}

Classical results of Athreya, Dubuc, and Dubuc--Seneta on BGW martingale limits now give positivity, absolute continuity, and an LLT for $W(p)$.

\begin{proposition}
    \label{prop: W(p) density}
    The limit $W(p)$ satisfies the following:
    \begin{enumerate}[label=(\roman*)]
        \item $W(p) > 0$ almost surely.
        \item $W(p)$ is absolutely continuous on $(0,\infty)$ with a continuous positive density $f_p$.
        \item (LLT) Let $\pi_n \sim \Unif(\B_n^{(p)})$. For any $t>0$ and any sequence of positive integers $(y_n)$ satisfying $y_n \equiv 1 \pmod{p-1}$ and $y_n/\lambda_p^n \to t$, we have
        \begin{equation}\label{eq: cycles llt}
            f_p(t) = \frac1{p-1} \cdot \lim_{n\to\infty} \lambda_p^n\cdot \mathbb P(C(\pi_n)=y_n).
        \end{equation}
    \end{enumerate}
\end{proposition}

The proof checks the hypotheses of the classical results above for the BGW process of \Cref{cor: BGW identification}, and is given in \Cref{supp: W}.

The LLT in \Cref{prop: W(p) density} gives the asymptotics of the finite-level distributions of $C(\pi_n)$. Since the offspring distribution $\xi\in\{1,p\}$ has period $p-1$, so does $C(\pi_n)$, and this period shows up in the support of the exact law of $C(\pi_n)$ below, which only contains values $k \equiv 1 \pmod{p-1}$.

We now return to the combinatorial level and describe the exact law of $C(\pi_n)$. For $\pi_n \sim \Unif(\B_n^{(p)})$, define the counting weights
\[
s_p^{\B}(n,k) := \#\{\pi_n \in \B_n^{(p)} : C(\pi_n)=k\}, \qquad \mathbb{P}(C(\pi_n)=k) = \frac{s_p^{\B}(n,k)}{|\B_n^{(p)}|}.
\]
These play the role of the Stirling numbers of the first kind for the $p$-ary tree recursion, so we call them the \textit{$p$-butterfly Stirling numbers}. From \Cref{prop: number cycles butterfly} (each product value arises from exactly $|\B_n^{(p)}|^{p-1} = p^{p^n-1}$ tuples of factors), the weights $s_p^{\B}(n,k)$ satisfy the recursion
\[
s_p^{\B}(n+1,k) = (p-1)p^{p^n-1}\, s_p^{\B}(n,k) + \sum_{\substack{i_1+\cdots+i_p=k\\ i_j \equiv 1 \,(\mathrm{mod}\, p-1)}} \prod_{\ell=1}^p s_p^{\B}(n,i_\ell)
\]
for $k \equiv 1 \pmod{p-1}$ and $1 \le k \le p^{n+1}$, with weights outside their support interpreted as zero. In particular,
\[
s_p^{\B}(n,k) > 0 \qquad \mbox{iff} \qquad k = j(p-1) + 1, \qquad j = 0,1,\ldots,\frac{p^n-1}{p-1}.
\]
At the boundary points of the support, one obtains explicit values:
\[
s_p^{\B}(n,p^n)=1, \qquad s_p^{\B}(n,1) = (p-1)^np^{(p^n-1)/(p-1) - n}.
\]

\begin{figure}[t]
    \centering
    \subcaptionbox{$W(2)$, using $n = 20$\label{fig:cycle limit pdf}}{\figorbox{0.48\textwidth}{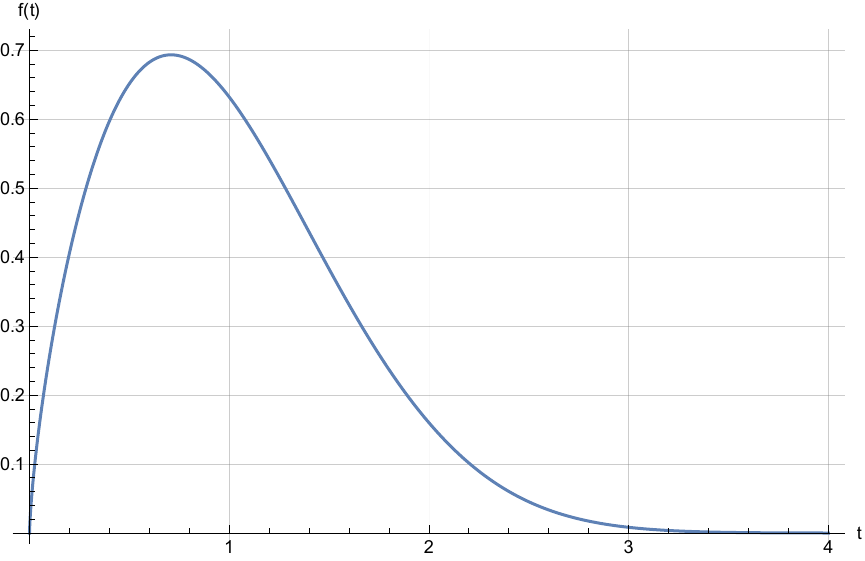}}
    \hfill
    \subcaptionbox{$W(3)$, using $n = 9$\label{fig:cycle limit pdf-3}}{\figorbox{0.48\textwidth}{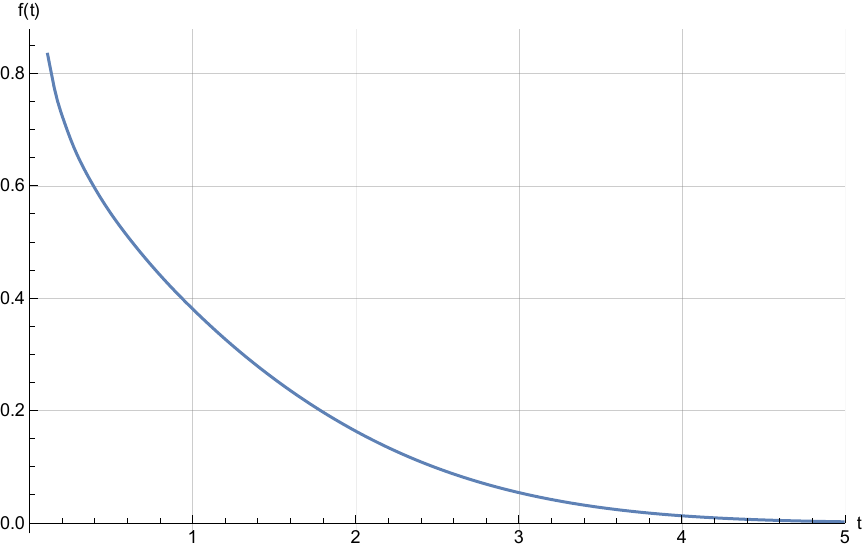}}
    \caption{Plots of the approximate density function of $W(p)$ for $p = 2,3$, using the LLT approximation \eqref{eq: cycles llt} and the exact probability mass function values of $C(\pi_n)$ for $\pi_n \sim \Unif(\B_n^{(p)})$.}
    \label{fig:cycle limit pdfs}
\end{figure}

For $p=2$, the support restriction $y_n \equiv 1 \pmod{p-1}$ is vacuous, so $f_2(t) = \lim_n \lambda_2^n \cdot \mathbb{P}(C(\pi_n)=y_n)$ for any $(y_n)$ with $y_n/\lambda_2^n \to t>0$. This gives a numerical scheme for $f_p$ from the exact laws of $C(\pi_n)$, which is how we produced \Cref{fig:cycle limit pdfs}. We give the details, along with small values of $s_p^{\B}(n,k)$, in \Cref{app: numerics}.

\begin{remark}
\label{rmk: record counts}
In the binary uniform model, let $R_n^+$ and $R_n^-$ denote the numbers of left-to-right maxima and minima of $\pi_n$. For a direct sum, maxima add and minima come only from the first block. For a skew sum, minima add and maxima come only from the first block. With a uniform root label (so a $\ominus$ with probability $1/2$) and iid child permutations, both statistics satisfy \eqref{eq: rde uniform cycle} for $p = 2$, starting from one. Thus $R_n^+ \stackrel{d}{=} R_n^- \stackrel{d}{=} C(\pi_n)$, and their normalizations by $(3/2)^n$ converge in distribution to $W(2)$. These record counts equal the vertex counts on the right and left extreme root paths of the binary search tree (edge counts differ by one), which is the boundary-statistic connection in \cite{PZ2025heights}.
\end{remark}

\subsection{Tail asymptotics}

The LLT (\Cref{prop: W(p) density}) describes $f_p(t)$ only at interior points $t > 0$, so it says nothing about the behavior near $0$. The two panels of \Cref{fig:cycle limit pdfs} already suggest different behavior near zero for $p = 2$ and $p = 3$. The next proposition makes this precise, and also gives the decay of the right tail, using results of Jones~\cite{Jones2004} and Fleischmann--Wachtel \cite{FW07} together with \Cref{cor: BGW identification}.

\begin{proposition}[Tail asymptotics of $W(p)$]
\label{prop: tails}
    Define the Schr\"{o}der and Harris exponents
    \[
        \sigma_p := \frac{\log(p/(p-1))}{\log \lambda_p}, \qquad \tau_p := \frac{\log p}{\log \lambda_p}, \qquad \lambda_p = 2-\frac1p,
    \]
    so that $1 < \sigma_2 = \tau_2$ and $0 < \sigma_p < 1 < \tau_p$ for $p \ge 3$.

    \medskip\noindent
    \textup{(i) Left tail.} There exists $F_p^*:(0,\infty)\to(0,\infty)$, continuous and multiplicatively periodic with period $\lambda_p$, such that
    \[
        \mathbb{P}(W(p) \le x) = x^{\sigma_p} F_p^*(x) + o(x^{\sigma_p}) \qquad\text{as } x \to 0^+.
    \]
    Moreover, there is a continuous positive multiplicatively periodic function $V_p$ such that
    \[
        f_p(t) = t^{\sigma_p - 1}\left(V_p(t) + o(1)\right) \qquad \text{as } t \to 0^+.
    \]
    Hence,
    \[
        \lim_{t\to 0^+} f_p(t) = \begin{cases} 0 & p = 2, \\ +\infty & p \ge 3. \end{cases}
    \]

    \medskip\noindent
    \textup{(ii) Right tail.} There exists $H_p^*:(0,\infty)\to(0,\infty)$, continuous and multiplicatively periodic with period $p/\lambda_p$, such that
    \[
        -\log\mathbb{P}(W(p) > x) = x^{\tau_p/(\tau_p-1)}\,H_p^*(x) + o\left(x^{\tau_p/(\tau_p-1)}\right) \qquad\text{as } x \to +\infty.
    \]
\end{proposition}

The proof checks that the BGW process of \Cref{cor: BGW identification} falls in the Schr\"oder case of \cite{Jones2004,FW07}, and is given in \Cref{supp: W}.

The two exponents for small primes are listed in \Cref{tab:exponents}. For $p = 2$, $f_2$ vanishes at the origin, while for $p \ge 3$ it is singular there, which is the difference near zero between the two panels of \Cref{fig:cycle limit pdfs}. The singularity gets stronger as $p$ grows, since $\sigma_p - 1 \downarrow -1$. The right tail always decays faster than exponentially, and for $p = 2$ faster than a Gaussian tail, since $\tau_2/(\tau_2 - 1) \approx 2.41 > 2$, while $\tau_p/(\tau_p-1) < 2$ for $p \ge 3$ and decreases to one as $p \to \infty$.

\section{Cycle lengths}
\label{sec: fixed lengths}

This section follows the cycle lengths of a uniform butterfly permutation, from the number of cycles of each length to the longest, shortest and typical cycles.

\subsection{Cycles of each length}
\label{sec: each length}

Every cycle of $\pi_n \in \B_n^{(p)}$ has length $p^k$ for some $0 \le k \le n$, so we study the counts $C_{p^k}(\pi_n)$, with uniform labels and prime arity throughout this section. Working at the root with the block form \eqref{eq: butterfly recursion} again gives exact recursions for these counts and their means. We compare with the branching random walk of Ab\'ert and Vir\'ag \cite{Abert_Virag_2005} in \Cref{rmk: brw comparison}.

The case $k = 0$ is the number of fixed points, which we treated for every label law in \Cref{sec: fixed points}, so we take $k \ge 1$. It suffices to model the number of fixed points of $p^k$-th powers of $\pi_n$ since
\begin{equation}
\label{eq: fixed cycle length formula}
p^k \cdot C_{p^k}(\pi_n) = C_1(\pi_n^{p^k}) - C_1(\pi_n^{p^{k-1}}).
\end{equation}
So our first goal is to give a recursive closed form for $p^k$ powers of $\pi_n \in \B_n^{(p)}$.

Write $\pi_{n+1} = (\zeta_p^t \otimes \V 1) \cdot \bigoplus_{j=1}^p g_j$, with $g_j \in \B_n^{(p)}$. If $t = 0$, then powers act separately in each block. If $t \ne 0$, put
\[
h = g_{\sigma_t(1)}\, g_{\sigma_t(2)} \cdots g_{\sigma_t(p)}, \qquad \sigma_t(j) = [-tj]_p,
\]
which is the ordered product from \Cref{prop: number cycles butterfly}. Since $\pi_{n+1}$ sends block $\ell$ onto block $[\ell + t]_p$ by $g_\ell$, the power $\pi_{n+1}^p$ maps every block to itself, and it acts on block $\ell$ by the product $g_{[\ell + (p-1)t]_p} \cdots g_{[\ell+t]_p}\, g_\ell$ of the $g_j$ along the cycle of $\zeta_p^t$ that starts at $\ell$. For $\ell = p$ this product is $h$, and for the other blocks it is a cyclic rearrangement of the factors of $h$, which is conjugate to $h$. Therefore there exist $u_1,\ldots,u_p \in \B_n^{(p)}$ such that
\begin{equation}
\label{eq: p-power}
\pi_{n+1}^p = \begin{cases}
    \displaystyle \bigoplus_{\ell=1}^p g_\ell^p, & t = 0,\\
    \displaystyle\bigoplus_{\ell=1}^p u_\ell^{-1}\, h\, u_\ell, & t \ne 0,
\end{cases}
\end{equation}
and so for $k \ge 1$
\begin{equation}
\label{eq: k power cycle recursion}
\pi_{n+1}^{p^k} = \begin{cases}
    \displaystyle\bigoplus_{\ell=1}^p g_\ell^{p^k}, & t = 0,\\
    \displaystyle\bigoplus_{\ell=1}^p u_\ell^{-1}\, h^{p^{k-1}}\, u_\ell, & t \ne 0.
\end{cases}
\end{equation}
Below, when $\pi_{n+1} = \pi(\V x)$ with $\V x = (\V x_1,\ldots,\V x_p,t)$ and $g_\ell = \pi(\V x_\ell)$, we write $\pi(\tilde{\V x})$ for this product $h$ and $\varsigma_\ell$ for a corresponding conjugator $u_\ell$. This enables a recursive distributional equation for the number of $p^k$-cycles of uniform butterfly permutations.

\begin{proposition}
\label{prop: cycles fixed rde}
    If $\pi_{n+1} \sim \Unif(\B_{n+1}^{(p)})$, then $C_{p^k}(\pi_{n+1})$ for $k\ge 1$ satisfies the recursive distributional equation
    \begin{equation}
        C_{p^k}(\pi_{n+1}) \stackrel{d}{=} \begin{cases}
            \sum_{\ell = 1}^p C_{p^k}(\pi_n^{(\ell)}), & \text{w. prob. } \frac1p,\\
            C_{p^{k-1}}(\tilde\pi_n), & \text{w. prob. } 1-\frac1p,
        \end{cases}
    \end{equation}
    for $\pi_n^{(1)},\ldots,\pi_n^{(p)},\tilde\pi_n$ all iid $\Unif(\B_n^{(p)})$.
\end{proposition}

\begin{proof}
    Let $k \ge 1$. For $\pi_{n+1} \sim \Unif(\B_{n+1}^{(p)})$, write $\pi_{n+1} = \pi(\V x)$ for $\V x = (\V x_1,\ldots,\V x_p,t)$ with iid $\Unif(\mathbb F_p)$ coordinates. Then applying $C_1$ to \eqref{eq: k power cycle recursion} gives
    \begin{equation}
    \label{eq: fixed points power recursion}
    C_1(\pi_{n+1}^{p^k}) = \begin{cases}
        \displaystyle\sum_{\ell=1}^p C_1(\pi(\V x_\ell)^{p^k}), & t = 0,\\
        \displaystyle\sum_{\ell=1}^p C_1(\varsigma_\ell^{-1}\pi(\tilde{\V x})^{p^{k-1}}\varsigma_\ell) = p \cdot C_1(\pi(\tilde{\V x})^{p^{k-1}}), & t \ne 0.
    \end{cases}
    \end{equation}
    This yields for $k \ge 1$,
    \begin{equation}
    \label{eq: fixed cycle length recursion}
    C_{p^k}(\pi_{n+1}) = \begin{cases}
        \displaystyle\sum_{\ell=1}^p C_{p^k}(\pi(\V x_\ell)), & t = 0,\\
         C_{p^{k-1}}(\pi(\tilde{\V x})), & t \ne 0.
    \end{cases}
    \end{equation}
    For $k \ge 2$, this follows directly from plugging \eqref{eq: fixed cycle length formula} into \eqref{eq: fixed points power recursion} and then dividing by $p^k$.

    For $k = 1$, we first use the identity $C_1(\pi_n^p) = C_1(\pi_n) + p \cdot C_p(\pi_n)$, so we have
    \[
    C_1(\pi_{n+1}) + p \cdot C_p(\pi_{n+1}) = \begin{cases}
        \sum_{\ell = 1}^p [C_1(\pi(\V x_\ell)) + p \cdot C_p(\pi(\V x_\ell))], & t = 0,\\
        p \cdot C_1(\pi(\tilde{\V x})), & t \ne 0.
    \end{cases}
    \]
    Subtracting the fixed point equation,
    \[
    C_1(\pi_{n+1}) = \begin{cases}
        \sum_{\ell=1}^p C_1(\pi(\V x_\ell)), & t = 0,\\
        0, & t \ne 0,
    \end{cases}
    \]
    from each side and then dividing by $p$ matches the form \eqref{eq: fixed cycle length recursion}. The result follows from \eqref{eq: fixed cycle length recursion} using that $\pi(\V x_1),\ldots,\pi(\V x_p)$ are iid $\Unif(\B_n^{(p)})$ and independent of $t \sim \Unif(\mathbb F_p)$, while $\pi(\tilde{\V x}) \sim \Unif(\B_n^{(p)})$ conditional on each $t \ne 0$ (by \Cref{prop: convolution} and the invariance of Haar measure).
\end{proof}

\begin{remark}
The recursion \eqref{eq: fixed cycle length recursion} is the root version of \Cref{prop: orbit branching}, now keeping track of lengths. The fixed points form a BGW process by themselves, but the count $C_{p^k}$ for $k\ge1$ also receives contributions from the neighboring length $p^{k-1}$. The counts for different $k$ are then not independent BGW processes, and have to be treated together.
\end{remark}

We next find the means, which grow like $n^k$ for every fixed $k \ge 1$, while the fixed-point mean remains one. Writing
\[
\nu_{k,n} = \nu_{k,n}(p) = \E[C_{p^k}(\pi_n)],
\]
we get a recursion by taking expectations in \eqref{eq: fixed cycle length recursion} for $\pi_n \sim \Unif(\B_n^{(p)})$. We have $\nu_{0,n} = 1$ for all $n \ge 0$ (i.e., the number of fixed points has mean one) and $\nu_{k,0} = 0$ for all $k \ge 1$ (since $\B_0^{(p)} = \{\V 1\}$, there are no $p^k$-cycles for $k\ge 1$), while for $n \ge 0$ and $k \ge 1$,
\begin{equation}
\label{eq: mean fixed power}
    \nu_{k,n+1} = \frac1p \cdot p \cdot \nu_{k,n} + \left(1 - \frac1p\right)  \nu_{k-1,n} = \nu_{k,n} + \left(1 - \frac1p\right) \cdot\nu_{k-1,n}.
\end{equation}
Iterating \eqref{eq: mean fixed power} yields
\[
\nu_{1,n}=n\cdot \left(1 - \frac1p\right), \qquad
\nu_{2,n}=\frac12n(n-1)\cdot \left(1 - \frac1p\right)^2,
\]
suggesting the following closed form.
\begin{proposition}
\label{prop: mean fixed cycles}
Fix $k,n \ge 0$. Let $\pi_n \sim \Unif(\B_n^{(p)})$. Then
\begin{equation}
\label{eq: k power cycle mean}
 \E[C_{p^k}(\pi_n)] = \binom{n}{k}\left(1 - \frac1p\right)^k.
\end{equation}
\end{proposition}

\begin{proof}
Write $\nu_{k,n} := \E[C_{p^k}(\pi_n)]$. Then $\nu_{0,n}=1$ for all $n \ge 0$ and $\nu_{k,0}=0$ for all $k \ge 1$. Define the rescaled quantities
\[
\bar\nu_{k,n} := \frac{\nu_{k,n}}{\left(1-\frac1p\right)^k}.
\]
Then $\bar\nu_{0,n}=1$ for all $n \ge 0$, $\bar\nu_{k,0}=0$ for all $k \ge 1$, and the recursion \eqref{eq: mean fixed power} becomes
\begin{equation}
\label{eq: pascal recursion}
\bar\nu_{k,n+1} = \bar\nu_{k,n} + \bar\nu_{k-1,n}.
\end{equation}
This is exactly Pascal's recursion with the standard boundary conditions, hence $\bar\nu_{k,n} = \binom{n}{k}$ for all $k, n \ge 0$. Undoing the rescaling yields \eqref{eq: k power cycle mean}.
\end{proof}

\begin{remark}
\label{rmk: brw comparison}
By \Cref{prop: orbit branching}, the exponents $k$ of the cycle lengths $p^k$ are the positions of the particles of a branching random walk on $\{0,1,2,\ldots\}$, as in \cite[Proposition 2.11]{Abert_Virag_2005}. A cycle of length $p^k$ is a particle at position $k$, which is replaced by $p$ particles at position $k$ with probability $1/p$, and by one particle at position $k+1$ otherwise. So $C_{p^k}(\pi_n)$ is the number of particles at position $k$ at time $n$. A particle has on average $p \cdot \frac1p = 1$ child at its own position and $1 - \frac1p$ children one step to the right, so the expected number of particles at position $k$ at time $n$ is the coefficient of $z^k$ in $\left(1 + (1 - \frac1p) z\right)^n$, which is \eqref{eq: k power cycle mean} (see also the proof of \cite[Theorem 2.12]{Abert_Virag_2005}).
\end{remark}

\begin{remark}
\label{rmk: cycle binomial measures}
    Since every cycle length of $\pi_n \in \B_n^{(p)}$ is a power of $p$, we have the deterministic identities
    \[
    \sum_{k=0}^n p^k C_{p^k}(\pi_n)=p^n, \qquad \sum_{k=0}^n C_{p^k}(\pi_n)=C(\pi_n).
    \]
    Taking expectations for $\pi_n \sim \Unif(\B_n^{(p)})$ gives
    \[
    \sum_{k=0}^n p^k \nu_{k,n} = \sum_{k=0}^n \binom{n}k (p-1)^k=p^n, \qquad \sum_{k=0}^n \nu_{k,n} = \sum_{k=0}^n \binom{n}k (1 - 1/p)^k=\mathbb E[C(\pi_n)] = \lambda_p^n.
    \]
    After dividing the base-$p$ logarithms of the cycle lengths by $n$, these identities define natural probability measures on $[0,1]$:
    \begin{equation}
    \mu_n^{(\mathrm{pt})} = \sum_{k=0}^n p^{k-n}\nu_{k,n}\cdot\delta_{k/n}, \qquad \mu_n^{(\mathrm{cyc})} = \sum_{k=0}^n \frac{\nu_{k,n}}{\lambda_p^n}\cdot \delta_{k/n}.
    \end{equation}
    By construction, for $n \ge 1$ each is the law of an explicit scaled binomial random variable,
    \[
    \mu_n^{(\mathrm{pt})} = \mathcal L\left(\frac1n\Binom(n,1-1/p)\right), \qquad \mu_n^{(\mathrm{cyc})} = \mathcal L\left(\frac1n \Binom\left(n,\frac{p-1}{2p-1}\right)\right).
    \]
    The first weights cycles by their lengths (equivalently, it is the law of the scaled log-length of the cycle containing a uniformly chosen point), while the second weights each cycle equally, in expectation.
\end{remark}

\subsection{The longest cycle}

Since every cycle length of $\pi_n \in \B_n^{(p)}$ is a power of $p$, the order of $\pi_n$ is its longest cycle length. Write $\mathrm{ord}(\pi_n) = p^{K_p(\pi_n)}$, so that $K_p(\pi_n) = \max \{k \ge 0: C_{p^k}(\pi_n) \ge 1\}$. Following the question of Tur\'an, P\'alfy and Szalay \cite{PS83} conjectured the limiting exponent of this order, which Ab\'ert and Vir\'ag then proved.

\begin{theorem}[{\cite[Theorem 1 and Proposition 2.8]{Abert_Virag_2005}}]
    \label{thm: order element}
    Let $\pi_n \sim \Unif(\B_n^{(p)})$. Then $K_p(\pi_n)/n \to z_p$ in probability, where $z_p \in (0,1)$ is the unique solution of $z(1-z)^{1/z - 1} = 1 - 1/p$. Moreover, $\Var(K_p(\pi_n))$ stays bounded.
\end{theorem}

Since \Cref{thm: order element} concerns each $n$ separately, its convergence is in probability. The bounded variance strengthens it to almost sure convergence.

\begin{corollary}
\label{cor: longest cycle as}
Let $\pi_n \sim \Unif(\B_n^{(p)})$ be defined on a common probability space (e.g., coupled by the same generating tree). Then $K_p(\pi_n)/n \to z_p$ almost surely.
\end{corollary}

\begin{proof}
Since $0 \le K_p(\pi_n)/n \le 1$, convergence in probability gives $\E[K_p(\pi_n)]/n \to z_p$. With $\Var(K_p(\pi_n)) \le C$, Chebyshev's inequality gives $\sum_n \P(|K_p(\pi_n) - \E K_p(\pi_n)| > \varepsilon n) \le C\varepsilon^{-2}\sum_n n^{-2} < \infty$, and the Borel--Cantelli lemma gives the claim.
\end{proof}

Under the generating-tree coupling, this also follows from the law of large numbers for the rightmost particle of a branching random walk \cite{Biggins77}, applied to the walk formed by the cycle exponents (\Cref{rmk: brw comparison}).

By \Cref{thm: order element}, $C_{p^k}(\pi_n) \to 0$ in probability whenever $k \ge (z_p + \varepsilon)n$ for some $\varepsilon > 0$. The first-moment heuristic for $z_p$ in \cite[equation (8)]{Abert_Virag_2005} is a direct computation with the exact means of \Cref{prop: mean fixed cycles}. By Stirling's formula, for $k_n = \lfloor zn \rfloor$ with $z \in (0,1)$,
\begin{equation}\label{eq: first moment exponent}
\begin{split}
\frac1n\log \E[C_{p^{k_n}}(\pi_n)] &= \frac1n \log\left[\binom{n}{k_n} \left(1 - \frac1p\right)^{k_n}\right]\\
&\longrightarrow \Xi_p(z) := -z\log z-(1-z)\log(1-z)+z\log\left(1-\frac1p\right).
\end{split}
\end{equation}
The function $\Xi_p$ is strictly concave, positive near $0$, and negative near $1$, and its unique zero is $z_p$. So the expected number of cycles of length $p^{\lfloor zn\rfloor}$ grows exponentially for $z < z_p$ and decays exponentially for $z > z_p$. For $z > z_p$, these means also decrease geometrically in $k \ge zn$. Summing them and using Markov's inequality gives the upper bound in \Cref{thm: order element} directly. The constant $z_p$ is strictly increasing in $p$, with $z_p = 1 - \frac{1+o(1)}{p\log p}$ as $p \to \infty$ (see \Cref{prop: first moment threshold}, which also lists $z_p$ for small primes).

\subsection{The shortest cycle}

At the other end, we can ask whether there is a matching lower threshold, below which there are no cycles. Let
\[
K_{\min}(\pi_n) = \min\{k \ge 0 : C_{p^k}(\pi_n) \ge 1\},
\]
so that the shortest cycle of $\pi_n$ has length $p^{K_{\min}(\pi_n)}$. By \eqref{eq: first moment exponent}, $\Xi_p(z) > 0$ for every $z \in (0,z_p)$, so the expected number of cycles of length $p^{\lfloor zn \rfloor}$ grows exponentially for every such $z$, and the first moment gives no lower threshold on the linear scale. In fact there is none, and the shortest cycle is much shorter.

Giving a cycle of length $p^k$ the position $k$, the cycles form a branching random walk, where by \Cref{prop: orbit branching} a cycle either becomes $p$ cycles at the same position (with probability $1/p$) or one cycle one step to the right. Starting from any one cycle, the descendants that keep its length form a critical BGW process, and $K_{\min}(\pi_n)$ is the minimal position of the walk. Bramson \cite{Bramson78} showed that this minimal position grows like $\log\log n/\log 2$ when the displacements are independent of the number of children, and Dekking and Host \cite{DekkingHost1991} extended this to displacements that depend on it, as ours do.

\begin{proposition}
\label{prop: shortest cycle}
Let $\pi_n \sim \Unif(\B_n^{(p)})$ be coupled by the generating tree. Then there are a random variable $V$ with a continuous distribution on $(0,\infty)$ and random variables $R_n \to 0$ almost surely such that, almost surely for all large $n$,
\[
K_{\min}(\pi_n) = \left\lfloor \frac{\log\log n - \log V}{\log 2} + R_n\right\rfloor.
\]
In particular, $K_{\min}(\pi_n)\cdot \log 2/\log\log n \to 1$ almost surely, and so the shortest cycle of $\pi_n$ has length $(\log n)^{\log_2 p + o(1)}$.
\end{proposition}

So the shortest cycle has length polylogarithmic in $\log N$, while the longest has length $N^{z_p + o(1)}$. The proof checks the hypotheses of \cite[Theorem 8]{DekkingHost1991}, and is given in \Cref{supp: shortest}. In particular, cycles of each fixed length disappear, even though the mean number of cycles of length $p^k$ grows for each fixed $k \ge 1$.

\begin{corollary}
\label{cor: fixed lengths vanish}
Let $\pi_n \sim \Unif(\B_n^{(p)})$ and fix $k \ge 0$. Then $C_{p^k}(\pi_n) \to 0$ in probability, while $\E[C_{p^k}(\pi_n)] = \binom nk (1-\frac1p)^k$. If the $\pi_n$ are coupled by the generating tree, then $C_{p^k}(\pi_n) \to 0$ almost surely.
\end{corollary}

\begin{proof}
    The mean is \Cref{prop: mean fixed cycles}. Under the coupling, $K_{\min}(\pi_n) \to \infty$ almost surely by \Cref{prop: shortest cycle}, so $K_{\min}(\pi_n) > k$ and $C_{p^k}(\pi_n) = 0$ for all large $n$. Since each $\pi_n$ has the same law with or without the coupling, the convergence in probability follows.
\end{proof}

The convergence in probability also follows from \cite[Theorem 1.2]{Evans2002}.

\subsection{The empirical cycle profile}
\label{sec: large cycles}

The cycle lengths of $\pi_n$ thus range from $(\log n)^{\log_2 p + o(1)}$ up to $p^{(z_p + o(1))n}$, and cycles of each fixed length disappear. We now ask where most of the cycles are. If we pick one of the $C(\pi_n)$ cycles uniformly at random, then its length is $p^{(v_p + o(1))n}$ with high probability, where
\[
v_p = \frac{p-1}{2p-1} < z_p.
\]
The typical cycle then has length $N^{v_p + o(1)}$, which is much shorter than the longest. For example, $v_2 = 1/3$ and $z_2 \approx 0.773$.

The value of $v_p$ can be read off from the means. By \Cref{rmk: cycle binomial measures}, $\E[C_{p^k}(\pi_n)]/\E[C(\pi_n)]$ is the probability that a $\Binom(n,v_p)$ random variable equals $k$. The theorem below shows the random proportions $C_{p^k}(\pi_n)/C(\pi_n)$ are close to these probabilities, with an additive error that vanishes uniformly in $k$. For the branching random walk of \Cref{rmk: brw comparison}, this is a law of large numbers for the empirical distribution of its positions, and results of this kind are classical \cite{AsmussenKaplan76a,Biggins90}. In particular, the Edgeworth expansions of Gr\"ubel and Kabluchko \cite{GrubelKabluchko} for lattice branching random walks give an almost sure version of \Cref{thm: profile cycles} and \Cref{prop: profile local}. We give a short proof that uses only the mean formula, a second moment recursion, and the positivity of $W(p)$.

\begin{theorem}
    \label{thm: profile cycles}
    Let $p$ be prime, $\pi_n \sim \Unif(\B_n^{(p)})$, and $v = v_p = (p-1)/(2p-1)$. Define the empirical measure
    \[
    \mu_n := \sum_{k=0}^n \frac{C_{p^k}(\pi_n)}{C(\pi_n)}\,\delta_{k/n}.
    \]
    Then $\mu_n \Rightarrow \delta_v$ weakly in probability. Moreover,
    \begin{equation}
    \label{eq: profile sup}
    \sup_{0 \le k \le n} \left| \frac{C_{p^k}(\pi_n)}{C(\pi_n)} - \binom{n}{k}v^k(1-v)^{n-k} \right| \xrightarrow[n\to\infty]{\mathbb P} 0.
    \end{equation}
\end{theorem}

The proof is a second moment argument using the exact means of \Cref{prop: mean fixed cycles}, and is given in \Cref{supp: large}.

The uniform error in \eqref{eq: profile sup} is weaker than a local limit theorem, since both terms inside the supremum tend to zero. The binomial probabilities near $v_p n$ are of order $n^{-1/2}$, so \eqref{eq: profile sup} does not resolve the profile on the $\sqrt n$ scale. There is a simple reason to expect the binomial shape to hold there in the relative sense. Conditional on the first $s$ levels, each cycle of $\pi_s$ of length $p^j$ has descendants in $\pi_n$ that are an independent copy of the cycles of $\pi_{n-s}$ with every exponent shifted by $j$ (\Cref{rmk: brw comparison}). Each copy has a binomial mean profile by \Cref{prop: mean fixed cycles}, and for $s$ of order $\log n$ the shifts $j \le s$ are not seen on the $\sqrt n$ scale. So the conditional mean of $C_{p^k}(\pi_n)$ is $C(\pi_s)\lambda_p^{n-s}$ times the binomial probability, up to a factor $1 + o(1)$ uniformly over $|k - v_p n| \le A\sqrt n$ for each fixed $A$. The second moment recursion from \Cref{thm: profile cycles}, kept for each $k$ separately, shows the fluctuations around this conditional mean are of smaller order. This gives a local limit theorem for the exponent. If we pick one of the $C(\pi_n)$ cycles uniformly at random and write its length as $p^K$, then on the $\sqrt n$ scale around $v_p n$, the law of $K$ given $\pi_n$ is $\Binom(n, v_p)$ up to a factor $1 + o(1)$, and so $K$ is approximately normal with mean $v_p n$ and variance $n v_p(1-v_p) = np(p-1)/(2p-1)^2$.

\begin{proposition}
\label{prop: profile local}
    Let $p$ be prime, $\pi_n \sim \Unif(\B_n^{(p)})$, and $v = v_p$. Then for each fixed $A > 0$,
    \[
    \sup_{|k - vn| \le A\sqrt n} \left| \frac{C_{p^k}(\pi_n)/C(\pi_n)}{\binom{n}{k}v^k(1-v)^{n-k}} - 1\right| \xrightarrow[n\to\infty]{\P} 0.
    \]
\end{proposition}

The proof is given in \Cref{supp: large}.

So on the $\sqrt n$ scale around $vn$, the cycle profile is binomial, and hence Gaussian, in the relative sense. Since $C(\pi_n)/\lambda_p^n \to W(p) > 0$ almost surely under the generating-tree coupling (\Cref{thm: cycles uniform} and \Cref{prop: W(p) density}), the counts themselves then satisfy \eqref{eq: intro bulk}. In the bulk, a binomial shape times the single random variable $W(p)$ then replaces the Poisson--Dirichlet limit of uniform permutations. Results of this kind for supercritical branching random walks go back to Asmussen and Kaplan \cite{AsmussenKaplan76a,AsmussenKaplan76b} and Biggins \cite{Biggins90,Biggins92}, and the proof follows the usual route of conditioning on an early generation. We include it since our walk is lattice, its displacements depend on the number of siblings, and in our case the second moments are explicit.

\begin{remark}[T-functions]
\label{rmk: t-functions}
The binary butterfly group also shows up in cryptography. Klimov and Shamir \cite{KlimovShamir2002} introduced \textit{T-functions} as building blocks for stream ciphers. These are maps on $n$-bit words where each output bit depends only on the same input bit and the less significant ones, and the invertible ones are exactly those where output bit $k$ is input bit $k$ plus a function of the lower bits \cite{AnashinKhrennikov2009}. Write $j - 1 = \sum_{k=0}^{n-1} d_k 2^{n-1-k}$, so that $d_0$ is the digit for the root. By \eqref{eq: butterfly recursion}, $\pi(\V x)$ adds to $d_k$ the label at the depth-$k$ vertex reached by following $d_0,\ldots,d_{k-1}$ from the root. So after reversing the order of the digits, the butterfly permutations are the invertible T-functions, and $\B_n^{(2)}$ is conjugate to the group they form (a Sylow $2$-subgroup of $S_{2^n}$, of order $2^{2^n-1}$). Again since cycle statistics are invariant under conjugation, our results for uniform binary labels describe a uniformly random invertible T-function. A stream cipher encrypts a message by combining it with pseudorandom bits, produced by repeatedly updating a hidden state, and a single-cycle T-function used for the update runs through all $2^n$ states before repeating. A uniform invertible T-function is a single cycle with probability exactly $2^{-n}$, since by \Cref{prop: orbit branching} the single cycle of $\pi_k$ stays a single cycle of $\pi_{k+1}$ with probability $1/2$. Started from a uniformly chosen state, its period is the length of the cycle containing that state, which is $2^{(1/2 + o(1))n}$ with high probability by \Cref{rmk: cycle binomial measures}, far below the full period $2^n$.
\end{remark}

\section{Biased binary butterfly permutations}
\label{sec: biased}

We now return to the total number of cycles, and move away from the uniform measure. We consider the binary case $p = 2$ with iid labels of law $\eta$. Equivalently, $\pi_n$ is the separable permutation on the complete binary tree of depth $n$ whose internal nodes are independently $\oplus$ with probability $\eta(0)$ and $\ominus$ otherwise (see \Cref{fig:sep_binary_tree}), a fixed-tree analogue of the separable permutations with biased signs in \Cref{sec: separable}. Throughout this section, $q = \eta(0)$ denotes the probability of the identity label, so that $\eta(1) = 1-q$ and $\eta$ is the law of a $\Bern(1-q)$ label, and we write
\[
m_n(q) = \E[C(\pi_n)], \qquad \pi_n \sim \B_n^{(2)}(\eta).
\]
The endpoint models are deterministic, with $\pi_n$ the identity permutation if $q = 1$ and the reverse permutation if $q = 0$, and $q = 1/2$ is the uniform model of \Cref{sec: total cycles,sec: W(p)}. Here $q$ is a single parameter that moves between the identity and the reverse permutation through the uniform measure, and we want to know how the growth and the limit law of $C(\pi_n)$ change along the way.

The answer has three regimes, which \Cref{prop: orbit branching} already suggests. Let
\[
g(q) = q^2 + (1-q)^2
\]
be the probability that the sum of two independent labels is zero, and let $q_k$ be the $k$th iterate of $q$ under $g$, so that $q_0 = q$, $q_1 = g(q)$, and
\[
q_k = \eta^{*2^k}(0) = \frac12 + \frac12(2q-1)^{2^k}
\]
is the probability that a sum of $2^k$ independent labels is zero. By \Cref{prop: orbit branching}, a cycle of length $2^k$ becomes two cycles of length $2^k$ with probability $q_k$, and otherwise becomes one cycle of length $2^{k+1}$. In particular, the fixed points multiply at rate $2q$, and the 2-cycles at rate $2q_1 = 2g(q) = 1 + (2q-1)^2$. Since $q_k \to 1/2$ doubly exponentially fast, long cycles do not see the bias, and their number grows at the uniform rate $3/2$. We show the mean grows at the largest of these three rates,
\[
R(q) = \max\left(\frac32,\ 2q,\ 2g(q)\right),
\]
with no polynomial corrections away from the two values of $q$ where the largest rate is attained twice (\Cref{prop: biased exponent,prop: biased mean order}). Which rate wins also decides the limit law (\Cref{thm: biased limit}). When the long cycles win, $C(\pi_n)/m_n(q)$ has a positive limit, as in the uniform case. When the fixed points or the 2-cycles win, the leading growth is driven by that cycle length and its descendants, the driving type dies out with positive probability, and the limit has an atom at zero.

\subsection{Biased labels as a Mallows measure}

Recall a binary butterfly permutation $\pi(\V x) \in \B_n^{(2)}$ is determined by its labels $x_{\V v} \in \{0,1\}$ at the $2^n - 1$ vertices $\V v$ at depths less than $n$, with $0$ for $\oplus$ and $1$ for $\ominus$. For such a vertex $\V v$, let $\V e_{\V v}$ be the label vector with label $1$ at $\V v$ and label $0$ at every other vertex, and let
\[
s_{\V v} = \pi(\V e_{\V v}) \in \B_n^{(2)}.
\]
So $s_{\V v}$ is the butterfly permutation with a single $\ominus$, at $\V v$, and it swaps the two blocks of leaves below the two children of $\V v$. Each $s_{\V v}$ is an involution, since swapping the same two blocks twice returns every leaf to its place. For $\pi \in \B_n^{(2)}$, let $\ell(\pi)$ denote the smallest number $r$ such that $\pi = s_{\V v_1}s_{\V v_2}\cdots s_{\V v_r}$ for some vertices $\V v_1,\ldots,\V v_r$, which is the word length of $\pi$ with respect to these permutations. The next proposition shows this is always finite (so the $s_{\V v}$ generate $\B_n^{(2)}$), and equal to the number of $\ominus$ labels in the tree of $\pi$, which is the number of ones in the generating string $\V x$.

\begin{proposition}
\label{prop: mallows}
For every label vector $\V x$, we have $\ell(\pi(\V x)) = \sum_{\V v} x_{\V v}$. In particular, if $\pi_n \sim \B_n^{(2)}(\eta)$ with $q = \eta(0) \in (0,1)$, then
\[
\P(\pi_n = \pi) = q^{2^n - 1}\cdot\theta^{\ell(\pi)}, \qquad \theta = \frac{1-q}{q}, \qquad \pi \in \B_n^{(2)}.
\]
That is, $\B_n^{(2)}(\eta)$ is the Mallows measure on $\B_n^{(2)}$ with parameter $\theta$ for the word metric of the generators $\{s_{\V v}\}$.
\end{proposition}

\begin{proof}
    Distinct label vectors give distinct permutations, since $|\B_n^{(2)}| = 2^{2^n-1}$, so the number of ones in $\V x$ is a function of $\pi(\V x)$. By \Cref{prop: convolution} (with $k = 2$), the root label of $\pi(\V x)\pi(\V x')$ is the sum of the two root labels, and its root subtrees pair those of $\pi(\V x)$, swapped if the root label of $\V x'$ is $1$, with those of $\pi(\V x')$. Applying this recursively with $\V x' = \V e_{\V v}$, the labels of $\V x$ are kept at every vertex not in the subtree of $\V v$, the label at $\V v$ becomes $1 - x_{\V v}$, and the two subtrees of $\V v$ trade places with their labels unchanged. So $\pi(\V x)s_{\V v}$ has exactly one more or one fewer label equal to $1$ than $\pi(\V x)$. Building any word $s_{\V v_1}\cdots s_{\V v_r}$ from the identity one generator at a time then gives at most $r$ ones, and so $\ell(\pi(\V x)) \ge \sum_{\V v} x_{\V v}$.

    For the upper bound, choose $\V v_1$ with $x_{\V v_1} = 1$, so $\pi(\V x)s_{\V v_1}$ has one fewer label equal to $1$. Then choose $\V v_2$ where the label of $\pi(\V x)s_{\V v_1}$ is $1$, and so on, reading each vertex off the current labels since earlier steps may move labels between subtrees. With $r = \sum_{\V v} x_{\V v}$, this gives $\pi(\V x)s_{\V v_1}\cdots s_{\V v_r}$ is the identity, and so $\pi(\V x) = s_{\V v_r}\cdots s_{\V v_1}$ since each $s_{\V v}$ is an involution. This gives equality. The formula for $\P(\pi_n = \pi)$ then follows since the $2^n - 1$ labels are iid with $\P(x_{\V v} = 1) = 1-q$.
\end{proof}

As $q$ decreases from $1$ to $0$, these measures move from the identity ($\theta = 0$) through the uniform measure ($\theta = 1$) to the reverse permutation, which has every label equal to one. This is the same path taken by the Mallows measure $\P(\sigma) \propto \theta^{\operatorname{inv}(\sigma)}$ on $S_N$ for Kendall's tau \cite{mallows1957non,diaconis1988group}. The two are not the same model though, even after restricting the latter to $\B_n^{(2)}$.

\begin{remark}
\label{rmk: kendall tau}
    A label $1$ at a vertex of depth $d$ forms a skew sum of two blocks of size $2^{n-d-1}$, which creates $4^{n-1-d}$ inversions and leaves the others unchanged, so that
    \[
    \operatorname{inv}(\pi(\V x)) = \sum_{\V v} x_{\V v}\cdot 4^{n-1-|\V v|}.
    \]
    So the Kendall-tau Mallows measure restricted to $\B_n^{(2)}$ also has independent labels, but with biases $\P(x_{\V v} = 1) = \theta^{w}/(1 + \theta^{w})$ for $w = 4^{n-1-|\V v|}$ that depend on the depth. For fixed $\theta < 1$, the labels away from the last few levels are then $0$ except with doubly exponentially small probability, and the measure is close to a random rearrangement of small blocks near the diagonal. The iid model of this section instead has the same bias at every vertex.
\end{remark}

\begin{figure}[t]
    \centering
    \subcaptionbox{$q = 0.05$\label{fig:biased permuton low}}{\figorbox{0.28\textwidth}{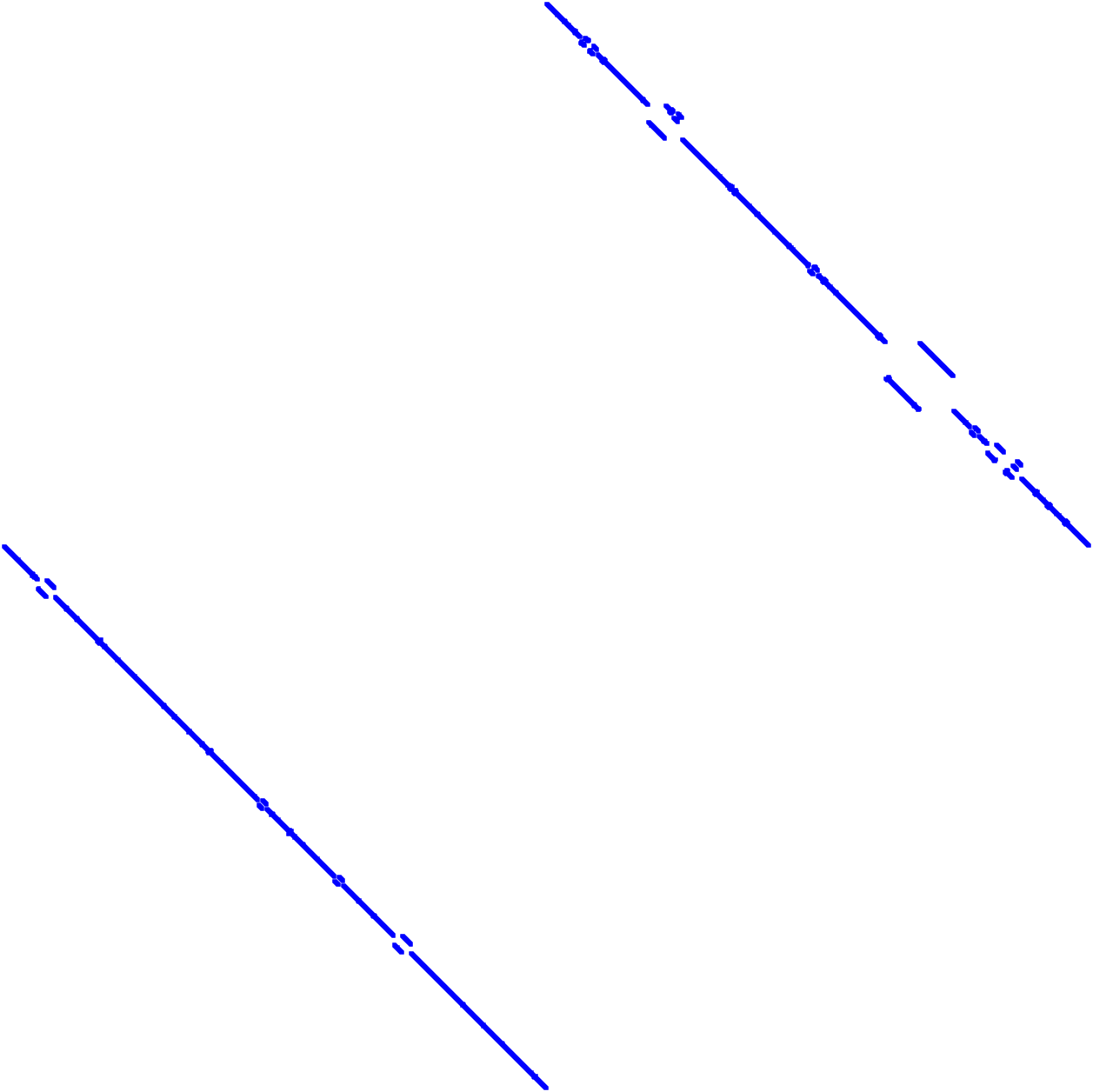}}
    \hspace{.1pc}
    \subcaptionbox{$q = 0.3$\label{fig:biased permuton mid}}{\figorbox{0.28\textwidth}{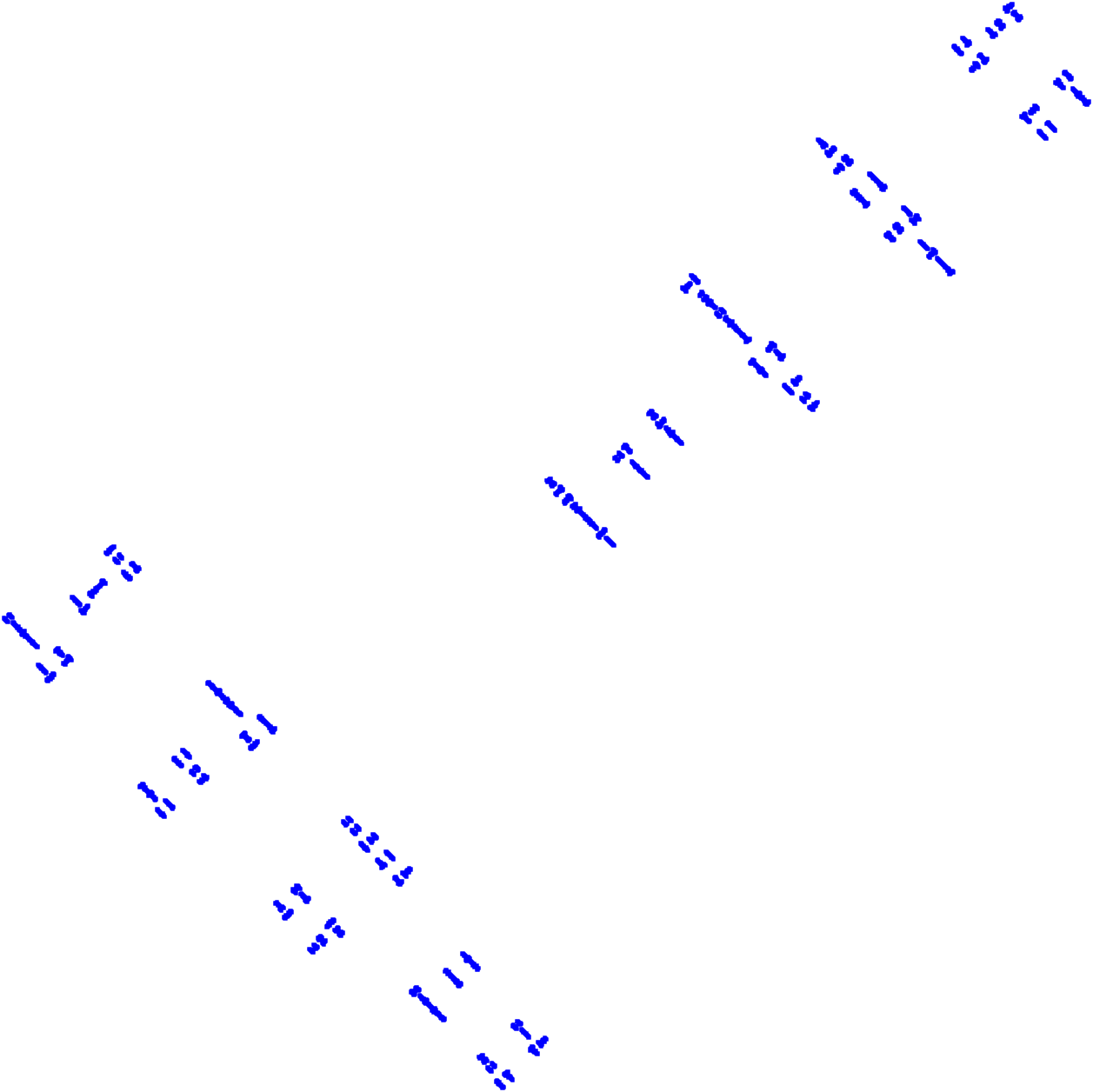}}
    \hspace{.1pc}
    \subcaptionbox{$q = 0.95$\label{fig:biased permuton high}}{\figorbox{0.28\textwidth}{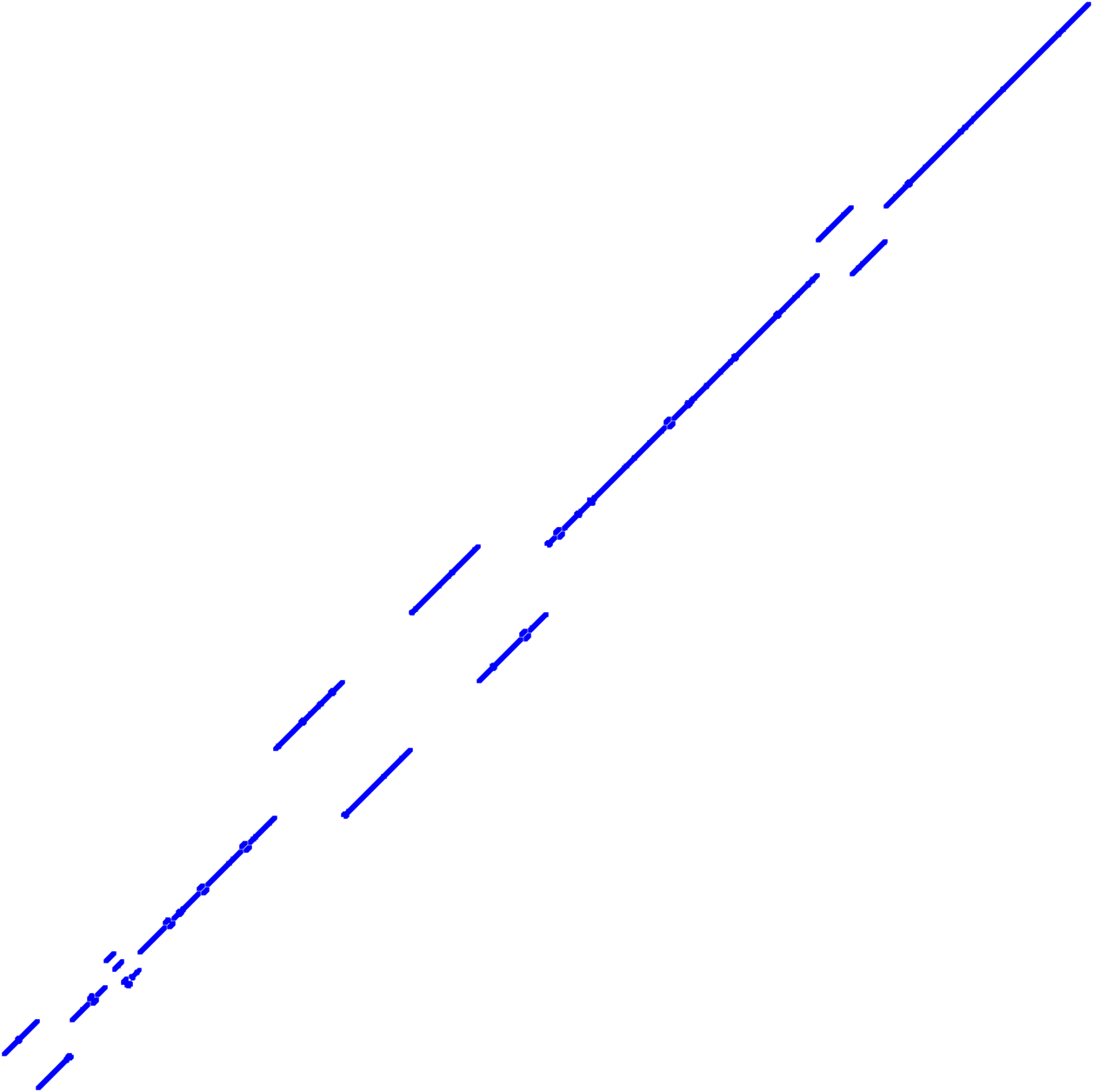}}
    \caption{Diagrams $\{(j,\pi(j))/N\}$ for biased binary butterfly permutations $\pi \sim \B_n^{(2)}(\eta)$ of size $N = 2^{14}$, where $q = \eta(0)$ is the probability of the identity label. The three values of $q$ lie in the three regimes $q < q_-$, $q_- < q < 3/4$, and $q > 3/4$ of \Cref{thm: biased limit}, with $q_- \approx 0.146$.}
    \label{fig:biased permutons}
\end{figure}

\Cref{fig:biased permutons} shows diagrams of biased binary butterfly permutations for three values of $q$. For $q$ near $1$, most labels are $\oplus$ and the diagram is made of pieces of the diagonal, rearranged by the few $\ominus$ labels. For $q$ near $0$, most labels are $\ominus$ and the diagram is made of pieces of the antidiagonal, now rearranged by the few $\oplus$ labels. The labels near the root matter the most for the picture. For instance, if the root label is $\oplus$ and every other label is $\ominus$, then the diagram is two antidiagonal segments placed along the diagonal, which is far from the reverse permutation. In between, the diagram has the same fractal structure as the uniform case in \Cref{fig:ns bin permuton}.

\subsection{Cycle lengths as types}

Since the split probability $q_k$ depends on the length of the cycle, we keep track of the lengths of the cycles and not just their number.

Every cycle of $\pi_n \in \B_n^{(2)}$ has length $2^k$ for some $0 \le k \le n$, and we say such a cycle has \textit{type} $k$. The fixed points are then the cycles of type $0$ and the 2-cycles those of type $1$. Write
\[
Z_n(k) = C_{2^k}(\pi_n), \qquad C(\pi_n) = \sum_{k \ge 0} Z_n(k).
\]
Specializing \Cref{prop: orbit branching} to $p = 2$ and $\ell = 2^k$, where $\eta^{*2^k}(0) = q_k$, gives the following.

\begin{proposition}
\label{prop: biased multitype}
Let $\pi_n \sim \B_n^{(2)}(\eta)$ be coupled by the generating tree. Conditional on $\mathcal F_n$, each cycle of $\pi_n$ of type $k$ independently becomes two cycles of type $k$ with probability $q_k$, and one cycle of type $k+1$ with probability $1 - q_k$, in $\pi_{n+1}$. In particular,
\begin{equation}
\label{eq: biased type mean step}
\E[Z_{n+1}(k) \mid \mathcal F_n] = 2q_k \cdot Z_n(k) + (1-q_{k-1})\cdot Z_n(k-1), \qquad k \ge 0,
\end{equation}
where the second term is omitted for $k = 0$. Moreover, the cycles of $\pi_{n+t}$ that descend from a given cycle of $\pi_n$ of type $k$ evolve in $t$ as the cycles of a butterfly permutation with identity mass $q_k$, with all types shifted by $k$.
\end{proposition}

So $(Z_n)_{n \ge 0}$ is a multitype BGW process with one type for each $k \ge 0$ (see \cite[Ch.~V]{Athreya_Ney} for finitely many types), started from one individual of type $0$. The last statement of \Cref{prop: biased multitype} holds since the offspring law of a type-$j$ individual depends only on $q_j$, and $q_{k+j}$ is the $j$th iterate of $q_k$ under $g$. In particular, the expected number of descendants after $t$ steps of one cycle of type $k$ is $m_t(q_k)$. The same polynomials $m_t$ then describe every type, evaluated along the orbit of $q$, and the recursion \eqref{eq: biased mean recursion} for the mean below is \eqref{eq: biased type mean step} summed over the descendants of the first step.

For uniform labels we could also keep track of the cycle lengths, as in \Cref{rmk: brw comparison}, but there every cycle splits with the same probability $1/p$, and so the number of cycles is a BGW process without them. For biased labels the split probability $q_k$ depends on the length, so we need the types.

\subsection{The mean and its growth exponent}

The mean satisfies an exact recursion. For $n \ge 1$, we have $m_n(1) = 2^n$ (as $\pi_n$ is the identity permutation), $m_n(0) = 2^{n-1}$ (as $\pi_n$ is the reverse permutation), and $m_n(1/2) = (3/2)^n$ (as established for the uniform case). For general $q$, recall from \Cref{ex: binary convolution} that the product of two independent butterfly permutations with identity mass $q$ has identity mass $g(q)$. Then \Cref{prop: random number cycles gen} gives the exact recursion
\begin{equation}
\label{eq: biased mean recursion}
m_{n+1}(q) = 2q \cdot m_n(q) + (1-q)\cdot m_n(g(q)), \qquad m_0(q) = 1.
\end{equation}
A direct induction argument yields that $m_n(q)$ is a polynomial in $q$ of degree $2^n - 1$, since $g$ has degree two. The first three cases are
\[
m_1(q) = 1 + q, \qquad m_2(q) = 2 - 2q + 6q^2 - 2q^3,
\]
\[
m_3(q) = 4 - 8q + 12q^2 + 20q^3 - 68q^4 + 96q^5 - 64q^6 + 16q^7,
\]
which agree with the three values above.
So $m_n(q)$ is determined by the values of $m_{n-1}$ along the orbit $q_0, q_1, q_2, \ldots$ of $q$ under $g$. Note $g$ has fixed points at $1/2$ and $1$, and $1/2$ is a superattracting fixed point since $g'(1/2) = 0$. Moreover, since $2g(q) - 1 = (2q-1)^2$, we have the closed form
\begin{equation}
\label{eq: qk error scaling}
q_j = \frac12 + \frac12 (2q-1)^{2^j}, \qquad j \ge 0.
\end{equation}
In particular, for $0 < q < 1$ the iterates $q_j$ for $j \ge 1$ lie in $[1/2,1)$ and decrease to $1/2$ doubly exponentially fast.

We first determine the growth exponent in $m_n(q) \approx N^{\alpha(q)} = 2^{n \alpha(q)}$, for $N = 2^n$. From the cases above, we have $\alpha(0) = \alpha(1) = 1$ and $\alpha(1/2) = \log_2(3/2) \approx 0.585$. To see which rates can appear, recall from \Cref{prop: biased multitype} that a cycle of type $k$ splits into two cycles of type $k$ with probability $q_k$, and otherwise becomes one cycle of type $k+1$. The cycles that stay at type $k$ then grow at rate $2q_k$, and the cycles that keep getting longer see $q_k \to 1/2$ and grow like the uniform model, at rate $3/2$. Since $q_1 \ge q_2 \ge \cdots$ decrease to $1/2$ by \eqref{eq: qk error scaling}, the rates $2q_k$ for $k \ge 2$ are at most $2q_1$, and only $2q$ and $2q_1$ need to be compared with $3/2$ to find the largest rate. Here $2q > 3/2$ exactly when $q > 3/4$, and $2q_1 > 3/2$ exactly when $q_1 > 3/4$, which for $q < 1/2$ means $q < q_-$. Hence the fixed points set the rate for $q > 3/4$, the 2-cycles for $q < q_-$, and the long cycles in between.

\begin{proposition}
\label{prop: biased exponent}
For $0 < q < 1$, the limit $\alpha(q) = \lim_{n\to\infty} n^{-1} \log_2 m_n(q)$ exists and satisfies
\begin{equation}
\label{eq: alpha biased}
\alpha(q) = \log_2 \max\left(\frac32,\ 2q,\ 2g(q)\right) = \log_2 \max\left(\frac32,\ 2q,\ 1 + (2q-1)^2\right).
\end{equation}
In particular, if $q_- = (1 - 1/\sqrt 2)/2 \approx 0.146$, then
\[
\alpha(q) = \begin{cases}
\log_2\left(1 + (2q-1)^2\right), & 0 < q < q_-,\\
\log_2(3/2), & q_- \le q \le 3/4,\\
\log_2(2q), & 3/4 < q < 1.
\end{cases}
\]
\end{proposition}

\begin{figure}[t]
\centering
\begin{tikzpicture}
\begin{axis}[
    width=0.7\linewidth, height=0.42\linewidth,
    xmin=-0.02, xmax=1.02, ymin=0.55, ymax=1.02,
    xlabel={$q = \eta(0)$}, ylabel={$\alpha(q)$},
    xtick={0,0.1464466,0.5,0.75,1},
    xticklabels={$0$,$q_-$,$\frac12$,$\frac34$,$1$},
    ytick={0.5849625,0.7,0.8,0.9,1},
    yticklabels={$\log_2\frac32$,$0.7$,$0.8$,$0.9$,$1$},
    axis lines=left,
    every axis plot/.append style={thick},
]
\addplot[domain=0:1, samples=601, black] {ln(max(1.5, 2*x, 1+(2*x-1)^2))/ln(2)};
\addplot[dashed, gray, domain=0:1] {0.5849625};
\draw[dashed, gray] (axis cs:0.1464466,0.55) -- (axis cs:0.1464466,0.5849625);
\draw[dashed, gray] (axis cs:0.75,0.55) -- (axis cs:0.75,0.5849625);
\node[anchor=south] at (axis cs:0.5,0.5849625) {\small uniform};
\fill (axis cs:0.5,0.5849625) circle (1.5pt);
\fill (axis cs:0,1) circle (1.5pt);
\fill (axis cs:1,1) circle (1.5pt);
\end{axis}
\end{tikzpicture}
\caption{The exponent $\alpha(q)$ of \Cref{prop: biased exponent} for the mean number of cycles of biased binary butterfly permutations. The transition points are $q_- = (1-1/\sqrt2)/2$ and $3/4$, and $q = 1/2$ is the uniform model.}
\label{fig: alpha q plot}
\end{figure}
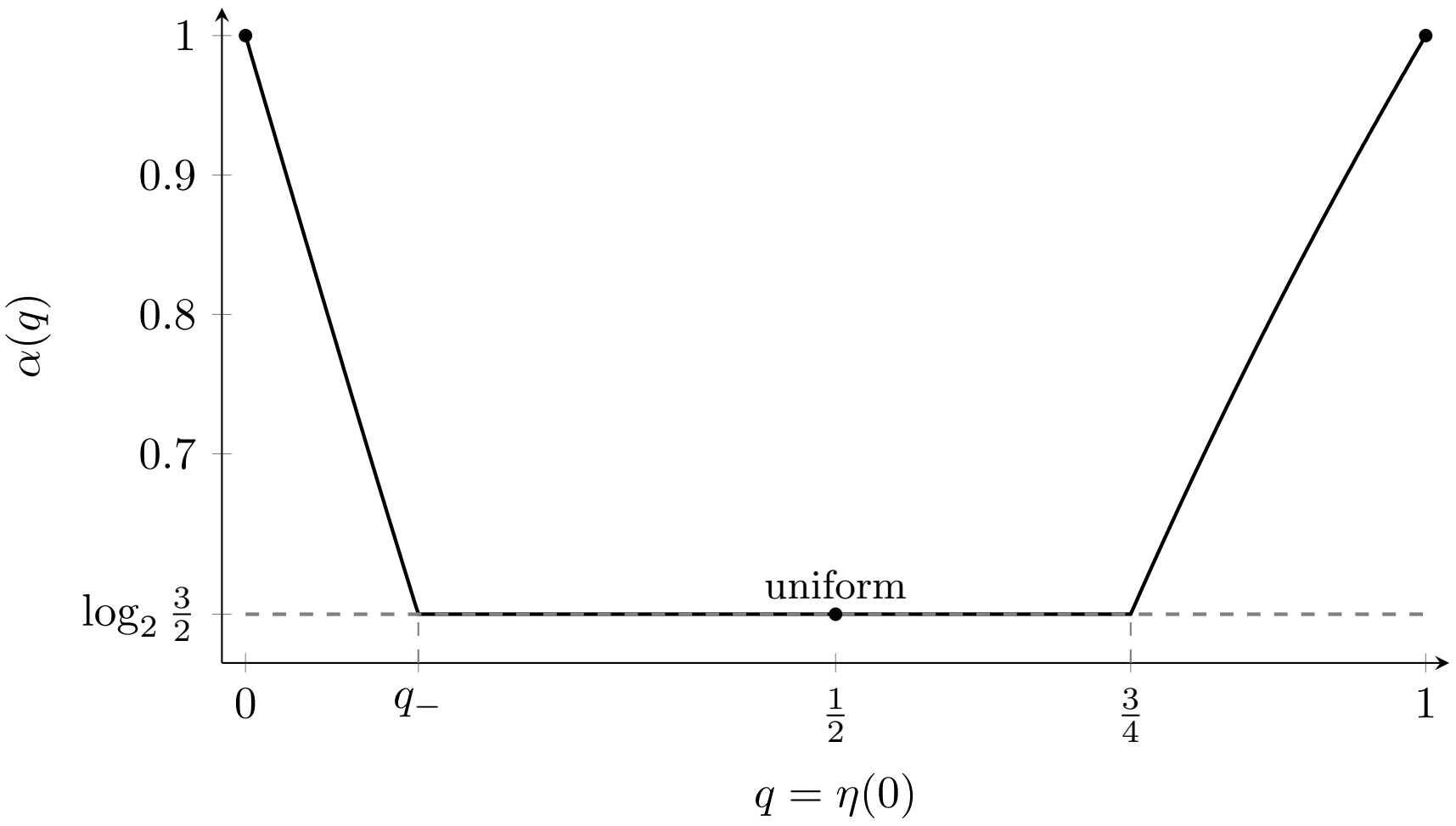

\Cref{fig: alpha q plot} shows a plot of $\alpha(q)$ for $q \in [0,1]$. The exponent is not symmetric about $q = 1/2$. For $q$ near $0$, the sum of two nonidentity labels is the identity label, so $q_1$ is near $1$ and the 2-cycles play the role that the fixed points play for $q$ near $1$. The uniform exponent holds on the whole interval $[q_-, 3/4]$ between the two. At the endpoints, $\alpha(q) \to 1$, which matches the exponent $1$ of the reverse and identity permutations, so $\alpha$ is continuous on $[0,1]$. We will see the constant $c(q)$ in front of $R(q)^n$ does not behave this way (\Cref{rmk: cq endpoints}).

The lower bound comes from following the fixed points, the 2-cycles and the cycles of length at least two separately in \eqref{eq: biased mean recursion}, and the upper bound from the fact that only finitely many of the $q_k$ are above $1/2 + \varepsilon$. The proof is given in \Cref{supp: biased exponent}.

The arguments below also use that $r \mapsto m_t(r)$ is nondecreasing on $[1/2,1]$, where all of the $q_k$ with $k \ge 1$ lie. This is \Cref{lem: biased monotone}, which we prove by induction on $t$ in \Cref{supp: biased exponent}.

\subsection{The exact order of the mean}

We can now determine $m_n(q)$ up to a factor $1 + o(1)$.

\begin{proposition}
\label{prop: biased mean order}
Let $q \in (0,1)$ and $q_- = (1 - 1/\sqrt 2)/2$.
\begin{enumerate}[label=(\roman*)]
\item If $q_- < q < 3/4$, then
\[
\frac{m_n(q)}{(3/2)^n} \longrightarrow c(q) := \prod_{j \ge 0} \frac{1-q_j}{3/2 - 2q_j} \in (0,\infty).
\]
\item If $3/4 < q < 1$, then
\[
\frac{m_n(q)}{(2q)^n} \longrightarrow c(q) := 1 + \frac{1-q}{2q}\sum_{\ell \ge 0} \frac{m_\ell(q_1)}{(2q)^\ell} \in (1,\infty).
\]
\item If $0 < q < q_-$, then $q_1 > 3/4$ and
\[
\frac{m_n(q)}{(2q_1)^n} \longrightarrow c(q) := \frac{(1-q)\cdot c(q_1)}{2(q_1 - q)} \in (0,\infty),
\]
with $c(q_1)$ from (ii).
\item At the two transition points, we have $g(q_-) = 3/4$ and $g(3/4) = 5/8$, and
\[
\frac{m_n(3/4)}{n(3/2)^n} \longrightarrow \frac{c(5/8)}{6}, \qquad \frac{m_n(q_-)}{n(3/2)^n} \longrightarrow \frac{(1-q_-)\cdot c(5/8)}{6\,(3/2 - 2q_-)},
\]
with $c(5/8)$ from (i).
\end{enumerate}
In particular, $m_n(q) = \Theta(R(q)^n)$ for $R(q) = \max(3/2, 2q, 2q_1)$ when $q \notin \{q_-, 3/4\}$, and $m_n(q) = \Theta(n (3/2)^n)$ at these two points.
\end{proposition}

\begin{figure}[t]
    \centering
    \figorbox{0.6\textwidth}{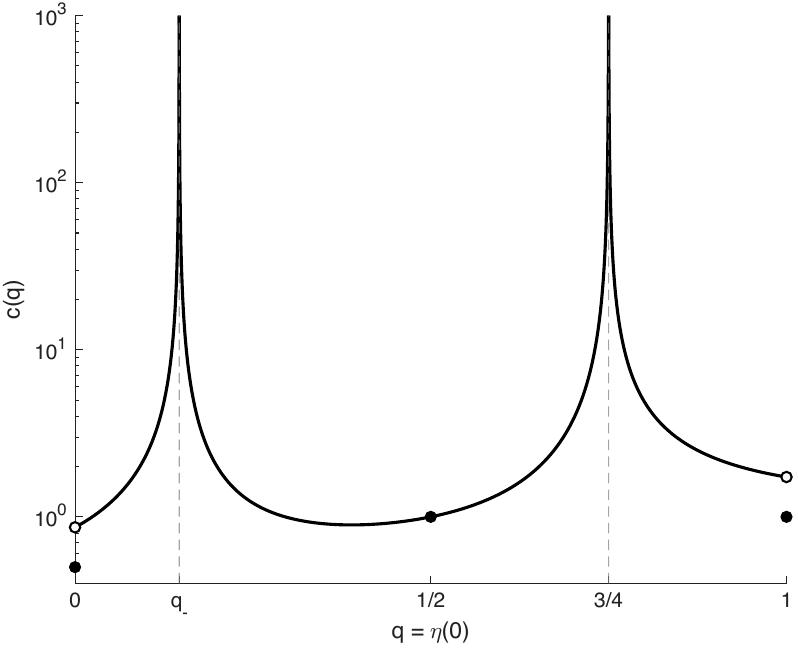}
    \caption{The constant $c(q)$ of \Cref{prop: biased mean order} on a logarithmic scale, with $\E[C(\pi_n)] \sim c(q) \cdot R(q)^n$ for $q \notin \{q_-, 3/4\}$. It equals one at $q = 1/2$ and diverges at the two transition points. The filled points at $q = 0$ and $q = 1$ are the exact values $m_n(0)/2^n = 1/2$ and $m_n(1)/2^n = 1$ for the reverse and identity permutations, and the open circles are the limits of $c(q)$ at the endpoints, which differ from these (\Cref{rmk: cq endpoints}).}
    \label{fig: biased cq}
\end{figure}

At $q = 1/2$, every factor in (i) equals one and $c(1/2) = 1$, which matches $m_n(1/2) = (3/2)^n$. \Cref{fig: biased cq} shows a plot of $c(q)$. It diverges at each transition point, from both sides. For example, as $q \uparrow 3/4$ the factor $(1-q)/(3/2 - 2q)$ in (i) is of order $1/(3/4 - q)$, and as $q \downarrow 3/4$ the series in (ii) is of order $\sum_\ell (3/(4q))^\ell \approx 1/(q - 3/4)$. At $q = 3/4$ itself, this geometric series becomes the sum of $n$ terms of the same size, which gives the factor of $n$.

Part (i) is the main case, and the other parts follow from it by unrolling \eqref{eq: biased mean recursion} at the first type. For (i), expand \eqref{eq: biased mean recursion} into a sum over type sequences $0 = j_0 \le j_1 \le \cdots \le j_n$ with steps in $\{0,1\}$, where a step at type $j$ contributes a factor $2q_j$ if it stays at $j$ and $1 - q_j$ if it moves to $j+1$. Dividing the two factors at type $j$ by their sum $1 + q_j$ gives the transition probabilities of a Markov chain on the types that can only stay or move up by one. Then $m_n(q)$ is the expectation, over this chain, of the product of the leftover factors $1 + q_j$. This chain is the spine of the many-to-one formula for the process (see \cite{Bansaye2019}), and here we can compute the expectation over it exactly. Once the chain leaves a type it never returns, and the total numbers of steps it spends at each type are independent geometric random variables. In the limit, the expectation then splits into a product over the types.

\begin{proof}
    \textit{(i)} For $j \ge 0$, put
    \[
    \alpha_j = \frac{2q_j}{1+q_j}, \qquad \beta_j = \frac{1-q_j}{1+q_j}, \qquad \rho_j = \frac{1+q_j}{3/2},
    \]
    so that $\alpha_j + \beta_j = 1$. Here $\alpha_j$ and $\beta_j$ are the two factors at type $j$ divided by their sum $1 + q_j$, as described above, and $\rho_j$ is the leftover factor $1 + q_j$ measured against the rate $3/2$. Let $(J_t)_{t \ge 0}$ be the Markov chain on $\{0,1,2,\ldots\}$ started at $J_0 = 0$ that stays at $j$ with probability $\alpha_j$ and moves to $j+1$ with probability $\beta_j$. Since \eqref{eq: biased mean recursion} reads
    \[
    m_t(q_j) = \frac32 \cdot \rho_j \cdot \big[\alpha_j \cdot m_{t-1}(q_j) + \beta_j \cdot m_{t-1}(q_{j+1})\big],
    \]
    conditioning on the first step of the chain and inducting on $n$ gives
    \[
    m_n(q) = (3/2)^n \cdot \E\Big[\prod_{t=0}^{n-1}\rho_{J_t}\Big].
    \]
    Let $G_j \ge 1$ be the number of times $t$ with $J_t = j$. Since the chain never returns to a type, these are independent and geometric, with $\P(G_j = r) = \beta_j\alpha_j^{r-1}$. Grouping the factors by type, $\prod_{t=0}^{n-1}\rho_{J_t} = \prod_{j \ge 0}\rho_j^{G_j^{(n)}}$, where $G_j^{(n)} \le G_j$ counts only the times $t < n$, and $G_j^{(n)} \uparrow G_j$ as $n \to \infty$. So the product converges to $\prod_{j \ge 0}\rho_j^{G_j}$, provided this is finite. For $j \ge 1$, we have $1/2 \le q_j \le q_1 < 3/4$ (the last since $q_- < q < 3/4$), so that $\rho_j \ge 1$ and $\E[G_j] = 1/\beta_j = (1+q_j)/(1-q_j) \in [3, 7)$. Also $\rho_j = 1 + \frac23(q_j - 1/2)$, so $\log\rho_j \le \frac23(q_j - 1/2)$ by $\log(1+x) \le x$, which decays doubly exponentially in $j$ by \eqref{eq: qk error scaling}. Hence
    \[
    \E\Big[\sum_{j \ge 1} G_j \log\rho_j\Big] \le 7\sum_{j \ge 1}\log\rho_j < \infty,
    \]
    so $\sum_{j \ge 1} G_j\log\rho_j$ and the product $\prod_{j \ge 0}\rho_j^{G_j}$ are finite almost surely. Since $\rho_j \ge 1$ for $j \ge 1$ and $G_j^{(n)} \le G_j$, the products $\prod_{t=0}^{n-1}\rho_{J_t}$ are all dominated by
    \[
    D = \max(1,\rho_0)^{G_0}\cdot\prod_{j \ge 1}\rho_j^{G_j}.
    \]
    For a geometric $G$ as above, $\E[\rho^G] = \beta\rho/(1 - \alpha\rho)$ when $\alpha\rho < 1$. Here $\alpha_j\rho_j = 2q_j/(3/2)$. We have $q_0 < 3/4$, and since $q > q_-$ also $q_j \le q_1 < 3/4$ for $j \ge 1$. So $\alpha_j\rho_j < 1$ for every $j$, and
    \[
    \E[\rho_j^{G_j}] = \frac{1-q_j}{3/2 - 2q_j} = 1 + \frac{q_j - 1/2}{3/2 - 2q_j}.
    \]
    These factors are $1 + O(q_j - 1/2)$ for $j \ge 1$, so their product converges and $\E[D] < \infty$. Dominated convergence and the independence of the $G_j$ then give (i).

    \textit{(ii)} Iterating \eqref{eq: biased mean recursion} in $n$ at fixed $q$ gives the exact identity
    \begin{equation}
    \label{eq: biased unrolled}
    m_n(q) = (2q)^n + (1-q)\sum_{\ell=0}^{n-1}(2q)^{n-1-\ell}\cdot m_\ell(q_1).
    \end{equation}
    For $q > 3/4$, we have $q_2 < q_1 < q$, so that $R(q_1) = \max(3/2, 2q_1, 2q_2) < 2q$. By \Cref{prop: biased exponent}, $m_\ell(q_1) = R(q_1)^{\ell + o(\ell)}$, so the series in (ii) converges. Dividing \eqref{eq: biased unrolled} by $(2q)^n$ gives (ii).

    \textit{(iii)} For $q < q_-$, we have $q_1 > 3/4$ and $2q < 1$. Dividing \eqref{eq: biased unrolled} by $(2q_1)^n$ gives
    \[
    \frac{m_n(q)}{(2q_1)^n} = \Big(\frac{q}{q_1}\Big)^n + \frac{1-q}{2q_1}\sum_{u=0}^{n-1}\Big(\frac{q}{q_1}\Big)^{u}\cdot\frac{m_{n-1-u}(q_1)}{(2q_1)^{n-1-u}}.
    \]
    By (ii) applied at $q_1$, the last ratio is bounded and tends to $c(q_1)$ for each fixed $u$. Dominated convergence then gives the limit $\frac{1-q}{2q_1}\cdot c(q_1)\cdot\frac{q_1}{q_1 - q}$.

    \textit{(iv)} At $q = 3/4$, we have $q_1 = 5/8$, which is in the range of (i), so $m_\ell(5/8)/(3/2)^\ell \to c(5/8)$. Dividing \eqref{eq: biased unrolled} by $n(3/2)^n$ gives
    \[
    \frac{m_n(3/4)}{n(3/2)^n} = \frac1n + \frac16 \cdot \frac1n\sum_{\ell=0}^{n-1} \frac{m_\ell(5/8)}{(3/2)^{\ell}} \longrightarrow \frac{c(5/8)}6
    \]
    as a Ces\`aro mean. At $q = q_-$, we have $q_1 = 3/4$. The same computation as in (iii), now using $m_\ell(3/4) \sim \frac{c(5/8)}{6}\cdot\ell\cdot(3/2)^\ell$ along with $\sum_{u \ge 0}(2q_-/(3/2))^u = (3/2)/(3/2 - 2q_-)$, gives the second limit.
\end{proof}

\begin{remark}[The endpoints]
\label{rmk: cq endpoints}
The constant $c(q)$ does not tend to its values at the endpoints (\Cref{fig: biased cq}). At $q = 1$, $\pi_n$ is the identity and $m_n(1)/2^n = 1$, and at $q = 0$, $\pi_n$ is the reverse permutation and $m_n(0)/2^n = 1/2$. To find the limits, let $q > 3/4$ and write $a_j = 2q_j$ and $b_j = 1 - q_j$. For $j \ge 1$, the series $F_j = \sum_{n \ge 0} m_n(q_j)/a_0^n$ converges since $R(q_j) < a_0$, and \eqref{eq: biased mean recursion} gives $F_j = (a_0 + b_jF_{j+1})/(a_0 - a_j)$. Since $c(q) = 1 + \frac{b_0}{a_0}F_1$ by (ii), unrolling gives
\[
c(q) = 1 + \sum_{k \ge 1} S_k(q), \qquad S_k(q) = \frac{\prod_{j=0}^{k-1} b_j}{\prod_{j=1}^{k}(a_0 - a_j)},
\]
where the remainder after $k$ terms is $S_k(q)\, b_kF_{k+1}/a_0 \le S_k(q) F_1$, since $F_{k+1} \le F_1$ by \Cref{lem: biased monotone}. With $x = 2q - 1$, we have $2q_j - 1 = x^{2^j}$, so the ratio of consecutive terms is
\[
\frac{S_{k+1}(q)}{S_k(q)} = \frac{b_k}{a_0 - a_{k+1}} = \frac{1 - x^{2^k}}{2x\big(1 - x^{2^{k+1}-1}\big)} \le \frac1{2x},
\]
and $S_1(q) = 1/(2x)$. So $S_k(q) \le (5/8)^k$ for $q \ge 0.9$. As $q \uparrow 1$, each term converges to $4^{-k}/(1/2;1/2)_k$, where $(a;b)_k = \prod_{j=0}^{k-1}(1 - ab^j)$ is the Pochhammer symbol and $(a;b)_\infty = \lim_{k \to \infty}(a;b)_k$, and dominated convergence and Euler's identity give
\[
\lim_{q \uparrow 1} c(q) = \sum_{k \ge 0} \frac{(1/4)^k}{(1/2;1/2)_k} = \frac{1}{(1/4;1/2)_\infty} = \frac{1}{2\,(1/2;1/2)_\infty} \approx 1.731.
\]
By (iii), $c(q) \to$ half of this limit, approximately $0.866$, as $q \downarrow 0$.
\end{remark}

\subsection{The limit law}
\label{sec: biased limit law}

We next consider the limit of $C(\pi_n)/m_n(q)$. In the uniform case, $C(\pi_n)/\lambda_p^n$ was a martingale since every cycle has the same expected number $\lambda_p$ of cycles after one more step. Here the expected number depends on the type by \eqref{eq: biased type mean step}, so we weight the types by a right eigenvector of the mean matrix, as is standard for multitype processes \cite[Ch.~V]{Athreya_Ney}. We write \eqref{eq: biased type mean step} as $\E[Z_{n+1} \mid \mathcal F_n] = Z_n \V A$, with $Z_n = (Z_n(k))_{k \ge 0}$ a row vector and
\[
\V A = \begin{bmatrix}
2q_0 & 1-q_0 & & & \\
 & 2q_1 & 1-q_1 & & \\
 & & 2q_2 & 1-q_2 & \\
 & & & \ddots & \ddots
\end{bmatrix}
\]
the mean matrix, whose row $k$ holds the expected numbers of cycles of each type that replace one cycle of type $k$. If a column vector $h = (h_k)_{k \ge 0}$ with nonnegative entries satisfies $\V A h = R h$, then
\[
\E\Big[\sum_k h_k Z_{n+1}(k) \,\Big|\, \mathcal F_n\Big] = Z_n \V A h = R \sum_k h_k Z_n(k),
\]
so the weighted count $\sum_k h_k Z_n(k)$, divided by $R^n$, is a martingale, the biased analogue of $W_n(p)$. For finitely many types, the Kesten--Stigum theorem identifies $h$ and the limit of this martingale when some power of the mean matrix has all entries positive \cite[Ch.~V, Sec.~6]{Athreya_Ney}. Its countable-type extensions, going back to Harris and Moy \cite{Harris1963,Moy1967} and developed in \cite{Kesten1989,Athreya2000,Sagitov2013,AndreDuchamps2025}, mostly ask for an irreducible mean matrix, often positive recurrent in the sense of Vere-Jones \cite{VereJones1967}. Neither holds here. $\V A$ is upper triangular, since a cycle never gets shorter, so no type can be reached from a longer one, and we instead solve $\V A h = R h$ explicitly. The framework of \cite{BansayeBerahCloez2025} asks for an eigentriplet with a left eigenmeasure and a positive right eigenvector, which does not apply here either. In the outer regimes, the right eigenvector $h$ found below vanishes above the dominant type, and in the middle regime $\V A$ has no nonzero left eigenvector for $R = 3/2$. The equation $\gamma \V A = R\gamma$ reads $2q_0\gamma_0 = R\gamma_0$ and $2q_k \gamma_k + (1-q_{k-1})\gamma_{k-1} = R\gamma_k$ for $k \ge 1$, so $\gamma_0 = 0$ since $R \ne 2q_0$, and then each $\gamma_k = 0$ in turn since $R \ne 2q_k$. This is because typical cycles keep getting longer, so their types drift off to infinity. For the same reason, no truncation to finitely many types captures the growth. Discarding all types above $K$ leaves an upper triangular block with spectral radius $\max_{j \le K} 2q_j \le \max(2q, 2q_1) < 3/2$. Since the type also moves up by at most one, the process is lower Hessenberg in the sense of \cite{BraunsteinsHautphenne2019}, but they assume an irreducible mean matrix, and ours is not. On the other hand, the general theorem of Biggins and Kyprianou \cite[Theorem 1.1(i)]{BigginsKyprianou2004} needs neither irreducibility nor a left eigenmeasure, and with the bounded vector $h$ found below and bounded offspring, it gives the $L^1$ convergence of the martingale. Here a direct second moment bound is just as short, since each cycle has at most two offspring. These results do not give the explicit vector $h$, the comparison of the martingale with the actual count $C(\pi_n)$, the positivity of the limit in the middle regime, or the factor $n$ at the transitions, and we prove these below.

Now fix $q \in (0,1) \setminus \{q_-, 3/4\}$ and write $R = R(q)$. Since $\V A$ is upper bidiagonal, row $k$ of $\V A h = R h$ involves only $h_k$ and $h_{k+1}$, and reads $2q_k \cdot h_k + (1-q_k) \cdot h_{k+1} = R \cdot h_k$. So after fixing $h_0 = 1$, each row gives the next entry of $h$, which yields
\begin{equation}
\label{eq: biased harmonic}
h_0 = 1, \qquad h_{k+1} = h_k\cdot\frac{R - 2q_k}{1 - q_k}.
\end{equation}
The form of $h$ depends on the regime. A factor in \eqref{eq: biased harmonic} vanishes exactly when $R$ is one of the diagonal entries $2q_k$ of $\V A$, and then every later entry of $h$ is zero.
\begin{itemize}
\item If $q_- < q < 3/4$, then $R = 3/2$ is larger than every $2q_k$, and every factor $(3/2 - 2q_k)/(1-q_k)$ is positive. For $k \ge 1$ these factors are at most one and equal $1 - O(q_k - 1/2)$. So $h_k$ decreases for $k \ge 1$ to a limit $h_\infty > 0$, and $c(q) = 1/h_\infty$ by \Cref{prop: biased mean order}.
\item If $3/4 < q < 1$, then $R = 2q_0$ is the first diagonal entry of $\V A$, and $h = (1, 0, 0, \ldots)$.
\item If $0 < q < q_-$, then $R = 2q_1$ is the second diagonal entry of $\V A$, and $h = \big(1, \frac{2(q_1 - q)}{1-q}, 0, 0, \ldots\big)$.
\end{itemize}
So $h$ puts weight on all types when the long cycles carry the mean, only on the fixed points when $q > 3/4$, and only on the fixed points and 2-cycles when $q < q_-$. In each case the weight $h_k$ measures how much one cycle of type $k$ contributes to the number of cycles in the long run, relative to one fixed point, in the sense that
\begin{equation}
\label{eq: biased type means}
\frac{m_t(q_k)}{R^t} \longrightarrow c(q)\cdot h_k \qquad \text{as } t \to \infty, \text{ for each fixed } k.
\end{equation}
In the middle regime, the rate $3/2$ comes from the long cycles themselves, which every type eventually reaches, so every type has positive weight. A very long cycle sees labels that are nearly uniform, so it has on average about $(3/2)^t$ descendants after $t$ steps, while a fixed point has about $c(q)(3/2)^t$, which gives the limiting weight $h_\infty = 1/c(q)$. In the outer regimes, $h_k = 0$ means the expected number of descendants of a cycle of type $k$ grows at a rate strictly less than $R$, and so they do not contribute on the scale $R^t$. This happens for every type past the one whose rate is $R$, starting from $k_0 = 1$ for $q > 3/4$ and $k_0 = 2$ for $q < q_-$. A cycle only has descendants of its own type or longer, and the expected number of descendants of a cycle of type $k_0$ grows at rate $\max(3/2, 2q_{k_0}) < R$.

To verify \eqref{eq: biased type means}, we check it against \Cref{prop: biased mean order}. In the middle regime, each $q_k$ with $k \ge 1$ again lies in $(q_-, 3/4)$, and $c(q_k) = \prod_{j \ge k}(1-q_j)/(3/2 - 2q_j) = h_k/h_\infty$. In the outer regimes, the types with $h_k > 0$ are covered by (ii) and (iii) of \Cref{prop: biased mean order}. For the remaining types, $m_t(q_k) \le m_t(q_{k_0})$ by \Cref{lem: biased monotone}, where $k_0$ is the first type with $h_{k_0} = 0$, and $m_t(q_{k_0})$ grows at a rate strictly below $R$ by \Cref{prop: biased exponent}.

At the two transition points, $R = 3/2$ equals one of the first two diagonal entries of $\V A$, and the recursion \eqref{eq: biased harmonic} only gives a vector that does not see the factor of $n$ in the mean. This factor is the analogue of what happens for decomposable processes with finitely many types when two classes have the same growth rate \cite{KestenStigum1967}, except that here one of the two is the tail of long cycles. We treat these two points separately in the proof.

For $q < q_-$ and for $q = q_-$, the limit is carried by the 2-cycles that are created from fixed points, and we set up the notation for these now. Here $2q < 1$, so the fixed points form a subcritical BGW process with offspring $2\Bern(q)$ by \Cref{thm: fixed points bgw}, and they die out. A fixed point never disappears. It becomes either two fixed points (with probability $q$) or one 2-cycle, so every line of fixed points ends in a 2-cycle, and only finitely many 2-cycles are created in this way. Let $\nu \ge 1$ be the total number of them, over all levels, and list them in the order they appear (following the order of the parent fixed points when several appear at once), so that the $i$th of them is a 2-cycle of $\pi_{\tau_i}$ for levels $1 \le \tau_1 \le \cdots \le \tau_\nu$. By \Cref{prop: biased multitype}, each of these 2-cycles then starts its own family of cycles, and the 2-cycles in that family form a BGW process with offspring $2\Bern(q_1)$. Different families use disjoint sets of labels, which are also separate from the labels used by the fixed points. Hence, conditional on the numbers of fixed points at every level, the families are independent, and this holds for every $q \in (0,1)$. The number $\nu$ is the number of leaves of a BGW tree with offspring $2\Bern(q)$. So its generating function $\phi(s) = \E[s^\nu]$, for $0 \le s \le 1$, satisfies $\phi = q\phi^2 + (1-q)s$ by conditioning on the first step, and taking the root with $\phi(0) = 0$ gives
\[
\phi(s) = \frac{1 - \sqrt{1 - 4q(1-q)s}}{2q}, \qquad 0 \le s \le 1.
\]
In (iii) and (v) below, $\phi$ evaluated at the extinction probability of one family gives the probability that every family dies out.

\begin{theorem}
\label{thm: biased limit}
Let $\pi_n \sim \B_n^{(2)}(\eta)$ be coupled by the generating tree, with $q = \eta(0) \in (0,1)$. Then there is a nondegenerate random variable $M_\infty = M_\infty(q) \ge 0$ with $\E[M_\infty] = 1$ such that
\[
\frac{C(\pi_n)}{m_n(q)} \xrightarrow[n\to\infty]{L^1} M_\infty.
\]
Moreover, the limit and its mass at zero depend on $q$ as follows.
\begin{enumerate}[label=(\roman*)]
\item \textit{Long cycles.} If $q_- < q < 3/4$, then $M_\infty$ is the almost sure limit of the martingale
\[
M_n = \Big(\frac23\Big)^{n}\sum_{k \ge 0} h_k \cdot C_{2^k}(\pi_n),
\]
and $M_\infty > 0$ almost surely.
\item \textit{Fixed points.} If $3/4 < q < 1$, then $M_\infty = \lim_n C_1(\pi_n)/(2q)^n$ is the fixed-point limit $W_1(2,q)$ of \Cref{thm: fixed points bgw}, and $\P(M_\infty = 0) = (1-q)/q$.
\item \textit{2-cycles.} If $0 < q < q_-$, then $M_\infty = h_1 \cdot \lim_n C_2(\pi_n)/(2q_1)^n$, with $h_1 = 2(q_1-q)/(1-q)$, and
\[
M_\infty = h_1\sum_{i=1}^{\nu} (2q_1)^{-\tau_i}\, W^{(i)},
\]
where the $W^{(i)}$ are iid copies of $W_1(2,q_1)$ that are independent of $(\nu,\tau_1,\ldots,\tau_\nu)$. In particular, $\P(M_\infty = 0) = \phi\big((1-q_1)/q_1\big) \in (0,1)$.
\item \textit{Transition at $3/4$.} If $q = 3/4$, then $M_\infty = \lim_n C_1(\pi_n)/(3/2)^n$ is the fixed-point limit $W_1(2,3/4)$, and $\P(M_\infty = 0) = 1/3$.
\item \textit{Transition at $q_-$.} If $q = q_-$, then $q_1 = 3/4$, and $M_\infty$ has the same form as in (iii),
\[
M_\infty = h_1\sum_{i=1}^{\nu} \left(\frac23\right)^{\tau_i} W^{(i)}, \qquad h_1 = \frac{2(q_1 - q_-)}{1-q_-} = \frac{3/2 - 2q_-}{1-q_-},
\]
where the $W^{(i)}$ are iid copies of $W_1(2,3/4)$ that are independent of $(\nu,\tau_1,\ldots,\tau_\nu)$, and $\P(M_\infty = 0) = \phi(1/3) = \big(1 - \sqrt{5/6}\big)/\big(1 - 1/\sqrt2\big) \approx 0.297$.
\end{enumerate}
\end{theorem}

So the mean is the correct normalization for every $q \in (0,1)$. At the transition points, the limit has the same form as on the outer side, with (iv) matching (ii) and (v) matching (iii), and the factor of $n$ only enters through the normalization $m_n(q)$. In the middle regime, the limit is positive, and with \Cref{prop: biased mean order} we have $C(\pi_n)/(3/2)^n \to c(q)\cdot M_\infty$ as in the uniform case, now with a limit law that depends on $q$ (\Cref{rmk: biased limit law}). For $q \ge 3/4$ the mean is carried by the descendants of the fixed points, and for $q \le q_-$ by the descendants of the 2-cycles. On the event that the fixed points die out for $q \ge 3/4$, or that all of the families of 2-cycles die out for $q \le q_-$, which has positive probability, $C(\pi_n) = o(m_n(q))$ in probability. As a function of $q$, the mass at zero of $M_\infty$ vanishes on the open middle regime and jumps at both transition points, where its value is the limit from the outer regime (since $(1-q)/q \to 1/3$ as $q \downarrow 3/4$, and $(1-q_1)/q_1 \to 1/3$ as $q \uparrow q_-$).

The proof uses first and second moment bounds that are uniform over the types. Let $X_t(r)$ denote the number of cycles of $\pi_t \sim \B_t^{(2)}(\eta')$ when $\eta'(0) = r$, so that $\E[X_t(r)] = m_t(r)$, and by \Cref{prop: biased multitype} the number of descendants after $t$ steps of a cycle of type $k$ has the law of $X_t(q_k)$.

\begin{lemma}
\label{lem: biased moments}
Let $q \in (0,1) \setminus \{q_-, 3/4\}$ and $R = R(q)$. Then
\[
B := \sup_{t \ge 0,\, k \ge 0}\frac{m_t(q_k)}{R^t} < \infty, \qquad A := \sup_{t \ge 0,\, k \ge 0}\frac{\E[X_t(q_k)^2]}{R^{2t}} < \infty.
\]
\end{lemma}

The proof bounds the first two moments through the root recursion, using \Cref{lem: biased monotone}, and is given in \Cref{supp: biased}.

The second moment bound uses the first moment bound and $R^2 > 2$, which holds for every $q$ since $R \ge 3/2$. As in \Cref{thm: cycles uniform}, this keeps the martingale bounded in $L^2$. We exclude the transitions since there $m_t(q)/R^t$ grows like $t$ (\Cref{prop: biased mean order}), so the first moment bound fails.

The proof of \Cref{thm: biased limit} has three parts. Away from the transitions, the weighted count is a martingale bounded in $L^2$ (\Cref{lem: biased martingale}), and the actual count follows it (\Cref{lem: count comparison}). The mass at zero then depends on the regime. At the transitions, the extra factor $n$ comes from two populations that both grow at rate $3/2$. At $q = 3/4$, the fixed points grow at rate $2q = 3/2$, and each 2-cycle they create starts a family with parameter $q_1 = 5/8$, in the middle regime. At $q = q_-$, the fixed points die out since $2q_- < 1$, but the 2-cycles they leave behind have parameter $q_1 = 3/4$ and play the same role, with their 4-cycles starting families with parameter $q_2 = 5/8$. In both cases, the expected number of new families at level $s$ is of order $(3/2)^s$, and each family then has expected size of order $(3/2)^{n-s}$ at level $n$. Summing over the $n$ levels gives the factor $n$ (\Cref{lem: feeding}).

\begin{lemma}
\label{lem: biased martingale}
Let $q \in (0,1) \setminus \{q_-, 3/4\}$, let $R = R(q)$ and $h$ be as in \eqref{eq: biased harmonic}, and let
\[
M_n = R^{-n}\sum_{k \ge 0} h_k \cdot Z_n(k),
\]
which agrees with the definition in \Cref{thm: biased limit}(i) when $R = 3/2$. Then $(M_n)$ is a martingale that is bounded in $L^2$, and it converges almost surely and in $L^2$ to a nondegenerate limit $M_\infty$ with $\E[M_\infty] = 1$.
\end{lemma}

\begin{proof}
    By \eqref{eq: biased type mean step} and the relation $2q_k \cdot h_k + (1-q_k)\cdot h_{k+1} = R\cdot h_k$,
    \[
    \E[M_{n+1} \mid \mathcal F_n] = R^{-n-1}\sum_{k \ge 0} Z_n(k)\cdot\big[2q_k \cdot h_k + (1-q_k)\cdot h_{k+1}\big] = M_n.
    \]
    The weights are bounded, with $\bar h := \sup_k h_k = \max(1,h_1)$. In the middle regime, the factors in \eqref{eq: biased harmonic} for $k \ge 1$ are at most one, since $3/2 - 2q_k \le 1 - q_k$ when $q_k \ge 1/2$, and in the outer regimes $h_k = 0$ for $k \ge 2$. By \Cref{prop: biased multitype}, conditional on $\mathcal F_n$ each cycle of $\pi_n$ is independently replaced by two cycles of its type or one cycle of the next type, so its contribution to $M_{n+1}$ is at most $2\bar h R^{-n-1}$. So the increment $M_{n+1} - M_n$ is a sum of $C(\pi_n)$ independent centered terms, one for each cycle of $\pi_n$, each bounded by $2\bar h R^{-n-1}$, and
    \[
    \E[(M_{n+1} - M_n)^2 \mid \mathcal F_n] \le 4\bar h^2 R^{-2n-2}\cdot C(\pi_n).
    \]
    Taking expectations and using $m_n(q) \le BR^n$ from \Cref{lem: biased moments}, the increments have summable second moments. Since martingale increments are orthogonal, $(M_n)$ is bounded in $L^2$, and it converges almost surely and in $L^2$ to a limit $M_\infty$ with $\E[M_\infty] = M_0 = 1$. Moreover, the orthogonality gives
    \[
    \Var(M_\infty) = \Var(M_1) + \E[(M_\infty - M_1)^2] \ge \Var(M_1) > 0,
    \]
    since $M_1$ takes the two values $2/R$ and $h_1/R$, and these differ. Here $h_1 = (R - 2q)/(1-q)$ by \eqref{eq: biased harmonic}, so $h_1 = 2$ would force $R = 2$, while $R = \max(3/2, 2q, 2q_1) < 2$ for $q \in (0,1)$. This shows $M_\infty$ is nondegenerate, as desired.
\end{proof}

The martingale gives the limit, and the next lemma shows the unweighted count has the same limit. General martingale results do not give this comparison (\Cref{sec: biased limit law}), so we prove it here.

\begin{lemma}
\label{lem: count comparison}
Let $q \in (0,1) \setminus \{q_-, 3/4\}$, and let $M_\infty$ be as in \Cref{lem: biased martingale}. Then $C(\pi_n)/m_n(q) \to M_\infty$ in $L^1$.
\end{lemma}

\begin{proof}
    Write $Y_n = C(\pi_n)/m_n(q)$. The martingale $M_n$ weights the cycles by type and $Y_n$ does not. But by \eqref{eq: biased type means}, a cycle of type $k$ has on average $(c(q) h_k + o(1)) R^t$ descendants $t$ steps later, so in the long run each cycle is counted in $Y_n$ in proportion to its weight, and the two should agree. We compare them through their conditional expectations given $\mathcal F_s$. Fix $s$ and let $n > s$. By \Cref{prop: biased multitype}, conditional on $\mathcal F_s$ the cycles of $\pi_s$ have independent sets of descendants in $\pi_n$, and a cycle of type $k$ has a number of descendants with the law of $X_{n-s}(q_k)$. Only types $k \le s$ are present in $\pi_s$. Hence
    \begin{gather*}
    \E[Y_n \mid \mathcal F_s] = \sum_{k \le s} Z_s(k)\cdot\frac{m_{n-s}(q_k)}{m_n(q)},\\
    \E\big[(Y_n - \E[Y_n\mid\mathcal F_s])^2\big] \le \sum_{k \le s}\E[Z_s(k)]\cdot\frac{\E[X_{n-s}(q_k)^2]}{m_n(q)^2}.
    \end{gather*}
    By \eqref{eq: biased type means} and $m_n(q) \sim c(q)R^n$, each ratio $m_{n-s}(q_k)/m_n(q)$ tends to $h_k R^{-s}$ as $n \to \infty$. Since the sum over $k \le s$ is finite, $\E[Y_n\mid\mathcal F_s] \to M_s$ almost surely and in $L^1$. By \Cref{lem: biased moments}, the second bound is at most $A R^{2(n-s)}\cdot m_s(q)/m_n(q)^2 \le K R^{-s}$ for large $n$, with $K$ not depending on $s$. It follows
    \[
    \limsup_{n\to\infty}\E|Y_n - M_\infty| \le \sqrt{K R^{-s}} + \E|M_s - M_\infty|,
    \]
    and letting $s \to \infty$ gives $Y_n \to M_\infty$ in $L^1$.
\end{proof}

At $q = 3/4$, the fixed points grow at rate $3/2$, and at each step some of them become 2-cycles, whose descendants grow as in the middle regime. The next lemma sums these contributions, following the argument of Kesten and Stigum \cite{KestenStigum1967} for decomposable processes whose classes share the largest growth rate, with the middle regime in place of their finite-type limit theorem for the receiving class.

\begin{lemma}
\label{lem: feeding}
Let $r \in (q_-, 3/4)$, so that $m_t(r)/(3/2)^t \to c(r)$ by \Cref{prop: biased mean order}. Let $(G_s)_{s \ge 0}$ be nonnegative integer random variables, measurable with respect to a $\sigma$-field $\mathcal G$, such that $G_s/(3/2)^s \to G$ in $L^2$ and $\sum_{s \ge 0}\E[G_s](3/2)^{-2s} < \infty$. Conditional on $\mathcal G$, let the processes $(X^{(s,i)}_t)_{t \ge 0}$ for $s \ge 0$ and $i \le G_s$ be independent copies of $(X_t(r))_{t \ge 0}$. Then
\[
\frac{1}{n(3/2)^n}\sum_{s=0}^{n-1}\sum_{i=1}^{G_s} X^{(s,i)}_{n-1-s} \xrightarrow[n\to\infty]{L^2} \frac23\, c(r)\, G.
\]
\end{lemma}

\begin{proof}
Write $S_n$ for the double sum, $b_t = m_t(r)/(3/2)^t$, and $a_s = G_s/(3/2)^s$. Taking the conditional mean of each term,
\[
\frac{\E[S_n \mid \mathcal G]}{n(3/2)^n} = \frac23\cdot\frac1n\sum_{s=0}^{n-1} a_s \cdot b_{n-1-s}.
\]
Since $a_s \to G$ in $L^2$ and $b_t \to c(r)$ is bounded, this Ces\`aro mean converges to $\frac23 c(r) G$ in $L^2$. Given $\mathcal G$ the terms of $S_n$ are independent, so $\Var(S_n \mid \mathcal G)$ is the sum of their variances, each at most $A_r(3/2)^{2(n-1-s)}$, where $A_r$ is the second moment constant of \Cref{lem: biased moments} at identity mass $r$. So
\[
\frac{\E[\Var(S_n \mid \mathcal G)]}{n^2(3/2)^{2n}} \le \frac{A_r}{n^2}\sum_{s=0}^{n-1}\frac{\E[G_s]}{(3/2)^{2(s+1)}} = O\left(\frac1{n^2}\right),
\]
and $S_n/(n(3/2)^n)$ has the same $L^2$ limit as its conditional mean.
\end{proof}

\begin{proof}[Proof of \Cref{thm: biased limit}]
    For $q \notin \{q_-, 3/4\}$, \Cref{lem: biased martingale,lem: count comparison} give the convergence in $L^1$ to a nondegenerate limit $M_\infty$ with mean one, which is the martingale limit in (i), (ii) and (iii).

    It remains to find the mass at zero of $M_\infty$, which depends on the regime.

    \textit{(i)} We compare with the uniform model. For each cycle, take an independent uniform $U$ on $[0,1]$, where a cycle of type $k$ splits when $U < q_k$. Let $\xi' = 2$ when $U < 1/2$ and $\xi' = 1$ otherwise. For $k \ge 1$ we have $q_k \ge 1/2$, so a cycle of type $k$ is replaced by at least $\xi'$ cycles. Every cycle is replaced by at least one cycle. Starting from the fixed point of $\pi_0$ and always following the first of the cycles that replace the current one, we reach a cycle of type $k \ge 1$ at an almost surely finite time $\tau$, since a fixed point becomes a 2-cycle with probability $1-q > 0$ at each step. The number of descendants of that cycle after $t$ further steps is at least $L_t$, for a BGW process $(L_t)$ with offspring $\xi'$, which is the uniform cycle process for $p = 2$. Then $L_t/(3/2)^t$ converges to a copy $W'$ of $W(2)$, which is positive almost surely by \Cref{prop: W(p) density}. So
    \[
    \liminf_{n \to \infty} \frac{C(\pi_n)}{(3/2)^n} \ge (3/2)^{-\tau}\cdot W' > 0
    \]
    almost surely. Since $C(\pi_n)/(3/2)^n \to c(q) \cdot M_\infty$ in probability, this also holds almost surely along a subsequence. Hence $M_\infty > 0$ almost surely.

    \textit{(ii)} Here $h = (1,0,0,\ldots)$, so $M_n = Z_n(0)/(2q)^n = C_1(\pi_n)/(2q)^n$. By \Cref{thm: fixed points bgw} with $m = 2$, its limit is zero exactly when the fixed points die out. This has probability $\rho = (1-q)/q$, the root in $[0,1)$ of $\rho = 1 - q + q\rho^2$.

    \textit{(iii)} Here $h = (1, h_1, 0, 0, \ldots)$ and $R = 2q_1$, so $M_n = \big(Z_n(0) + h_1 Z_n(1)\big)/(2q_1)^n$. Since $2q < 1$, the fixed points die out, and so $M_\infty = h_1\cdot\lim_n Z_n(1)/(2q_1)^n$. For large $n$, every 2-cycle of $\pi_n$ lies in one of the $\nu$ families started by the 2-cycles created from fixed points. Writing $Z^{(i)}_t$ for the number of 2-cycles in the $i$th family $t$ steps after it starts, we have $Z^{(i)}_t/(2q_1)^t \to W^{(i)}$ almost surely by \Cref{thm: fixed points bgw}, applied to the family as a butterfly permutation with identity mass $q_1$ (\Cref{prop: biased multitype}). As there are only finitely many families,
    \[
    \frac{Z_n(1)}{(2q_1)^n} = \sum_{i=1}^{\nu} (2q_1)^{-\tau_i}\cdot\frac{Z^{(i)}_{n-\tau_i}}{(2q_1)^{n-\tau_i}} \longrightarrow \sum_{i=1}^{\nu} (2q_1)^{-\tau_i}\, W^{(i)}
    \]
    almost surely, which gives the form of $M_\infty$. Each $W^{(i)}$ is zero exactly when its family of 2-cycles dies out, with probability $(1-q_1)/q_1$, so
    \[
    \P(M_\infty = 0) = \E\big[((1-q_1)/q_1)^\nu\big] = \phi\big((1-q_1)/q_1\big),
    \]
    which lies in $(0,1)$ since $1 \le \nu < \infty$.

    \textit{(iv)} Let $q = 3/4$, so that $q_1 = 5/8$, and write $c' = c(5/8)$ and $W = W_1(2,3/4)$. Recall $Z_n(0) = C_1(\pi_n)$ is a BGW process with offspring $2\Bern(3/4)$, and $Z_n(0)/(3/2)^n \to W$ almost surely and in $L^2$ by \Cref{thm: fixed points bgw}. Let $E_s$ be the number of fixed points of $\pi_s$ that become a 2-cycle of $\pi_{s+1}$. Since $Z_{s+1}(0) = 2(Z_s(0) - E_s)$, we have
    \[
    \frac{E_s}{(3/2)^s} = \frac{Z_s(0)}{(3/2)^s} - \frac34\cdot\frac{Z_{s+1}(0)}{(3/2)^{s+1}} \longrightarrow \frac W4
    \]
    almost surely and in $L^2$, and $\E[E_s] = \frac14(3/2)^s$. Let $\mathcal G$ be the $\sigma$-field generated by the fixed-point process $(Z_s(0))_{s \ge 0}$. As noted before \Cref{thm: biased limit}, conditional on $\mathcal G$ each of the $E_s$ new 2-cycles has an independent number of descendants in $\pi_n$ with the law of $X_{n-1-s}(q_1)$, so that
    \[
    C(\pi_n) = Z_n(0) + \sum_{s=0}^{n-1}\sum_{i=1}^{E_s} X^{(s,i)}_{n-1-s}(q_1).
    \]
    Here $Z_n(0)/(n(3/2)^n) \to 0$ in $L^2$, and \Cref{lem: feeding} with $r = 5/8$ and $G_s = E_s$ gives
    \[
    \frac{C(\pi_n)}{n(3/2)^n} \xrightarrow[n\to\infty]{L^2} \frac23\cdot c'\cdot\frac W4 = \frac{c'}6\cdot W.
    \]
    So (iv) follows from $m_n(3/4) \sim \frac{c'}6 \cdot n(3/2)^n$ in \Cref{prop: biased mean order}. The limit is zero exactly when the fixed points die out, which has probability $(1-q)/q = 1/3$.

    \textit{(v)} Let $q = q_-$, so that $q_1 = 3/4$ and $2q < 1$. As in (iii), the fixed points die out, with $\E[Z_n(0)] = (2q)^n$, and the cycles of $\pi_n$ come from the $\nu$ families started by the 2-cycles created from fixed points. Now each family is at the transition point $3/4$, so we use (iv) for each family in place of \Cref{thm: fixed points bgw}. Conditional on the fixed-point process, the $i$th family has an independent number of cycles in $\pi_n$ with the law of $X_{n-\tau_i}(3/4)$, and
    \[
    C(\pi_n) = Z_n(0) + \sum_{i \,:\, \tau_i \le n} X^{(i)}_{n - \tau_i}(3/4).
    \]
    The families with $\tau_i = n$ have just been created and each contributes a single cycle. There are at most $Z_{n-1}(0)$ of them, and $\E[Z_{n-1}(0)] = (2q)^{n-1} \to 0$, so they do not contribute to the limit, and we only consider the families with $\tau_i < n$. By (iv), $D^{(i)}_t = X^{(i)}_t(3/4)/(t(3/2)^t)$ for $t \ge 1$ converges in $L^2$ to $\frac{c'}6 \cdot W^{(i)}$ as $t \to \infty$, and so it is bounded in $L^2$. It follows for each fixed $i$ with $\tau_i < n$ that
    \[
    \frac{X^{(i)}_{n-\tau_i}(3/4)}{n(3/2)^n} = \left(\frac23\right)^{\tau_i}\cdot\frac{n - \tau_i}{n}\cdot D^{(i)}_{n-\tau_i} \longrightarrow \left(\frac23\right)^{\tau_i}\cdot\frac{c'}6\cdot W^{(i)}
    \]
    in $L^1$ given the fixed-point process, with an error that is bounded by a constant multiple of $(2/3)^{\tau_i}$. Since $(1-q)(2q)^s$ is the expected number of 2-cycles created at level $s+1$, we have
    \[
    \E\Big[\sum_{i=1}^\nu \left(\frac23\right)^{\tau_i}\Big] = \sum_{s \ge 0} (1-q)\cdot(2q)^s\cdot\left(\frac23\right)^{s+1} = \frac{1-q}{3/2 - 2q} < \infty,
    \]
    so dominated convergence gives $C(\pi_n)/(n(3/2)^n) \to \frac{c'}6\sum_{i \le \nu}(2/3)^{\tau_i}W^{(i)}$ in $L^1$. Now (v) follows from the second limit in \Cref{prop: biased mean order}(iv), and the limit has mean one since $\E[W^{(i)}] = 1$. Last, the limit is zero exactly when every $W^{(i)}$ is zero, which has probability $\E[3^{-\nu}] = \phi(1/3)$. Using $4q_-(1-q_-) = 1/2$ and $2q_- = 1 - 1/\sqrt2$ in the formula for $\phi$ then gives $\phi(1/3) = \big(1 - \sqrt{5/6}\big)/\big(1 - 1/\sqrt2\big)$.
\end{proof}

\begin{figure}[t]
    \centering
    \figorbox{0.6\textwidth}{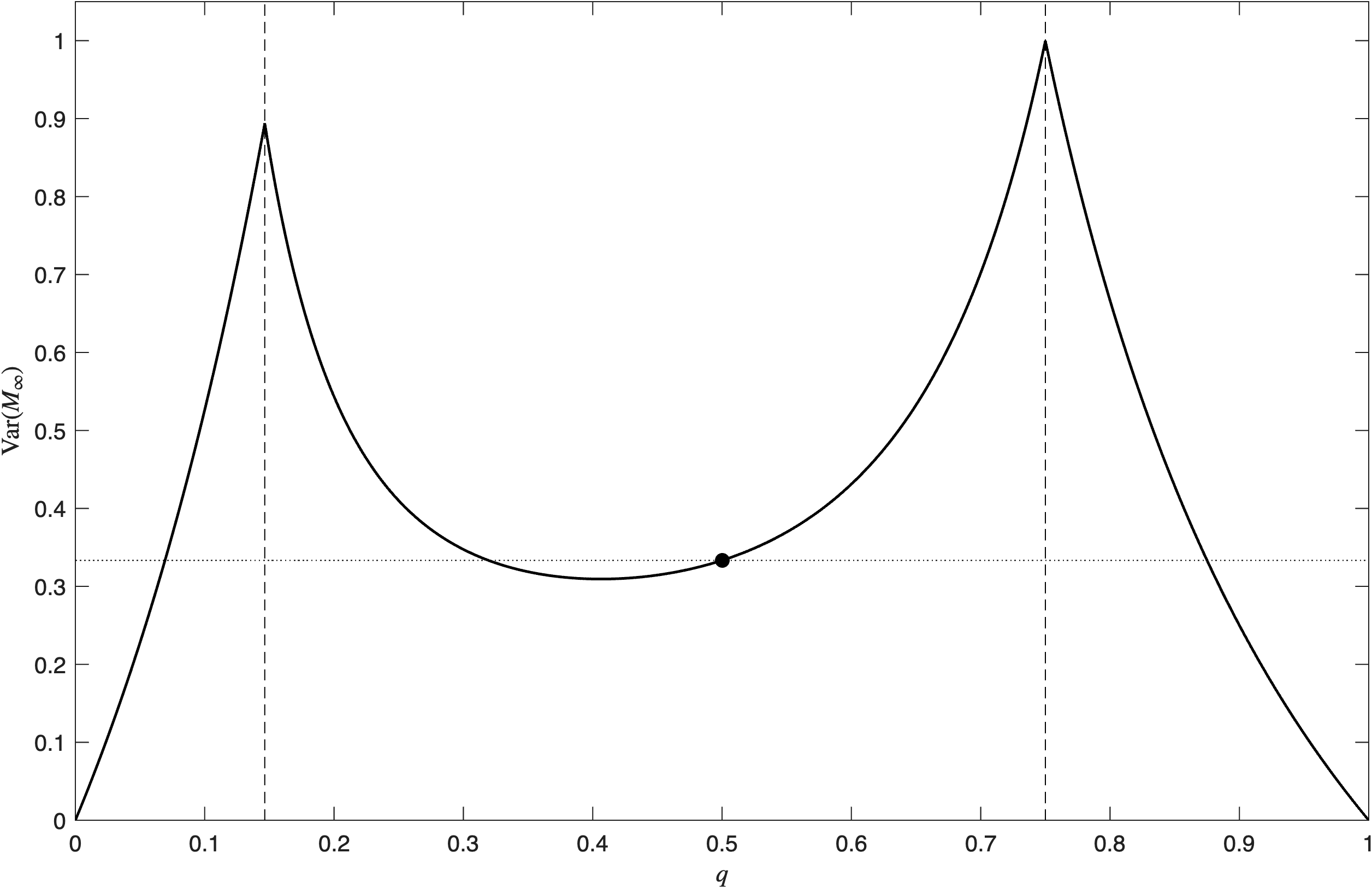}
    \caption{$\Var(M_\infty)$ as a function of $q$, from \Cref{cor: biased variance} (see \Cref{supp: biased numerics}). Dashed lines mark the transitions $q_-$ and $3/4$, and the dotted line is $\Var(W(2)) = 1/3$, attained at $q = 1/2$.}
    \label{fig: biased variance}
\end{figure}

The martingale also gives the variance of the limit, which we use below to compare the laws $M_\infty(q)$ for different $q$.

\begin{corollary}
\label{cor: biased variance}
Let $q \in (0,1) \setminus \{q_-, 3/4\}$, and let $R = R(q)$ and $h$ be as in \eqref{eq: biased harmonic}. Then
\[
\Var(M_\infty) = \sum_{n \ge 0} R^{-2n-2}\sum_{k \ge 0}\E[Z_n(k)]\cdot q_k(1-q_k)(2h_k - h_{k+1})^2.
\]
In particular, $\Var(M_\infty) = 1/3 = \Var(W(2))$ at $q = 1/2$, and $\Var(M_\infty) = 2(1-q)/(2q-1)$ for $3/4 < q < 1$.
\end{corollary}

\begin{proof}
By \Cref{lem: biased martingale}, the martingale $(M_n)$ is bounded in $L^2$, so its increments are orthogonal and $\Var(M_\infty) = \sum_{n \ge 0} \E[(M_{n+1} - M_n)^2]$. Conditional on $\mathcal F_n$, the increment $M_{n+1} - M_n$ is a sum of independent centered terms, one for each cycle of $\pi_n$. A cycle of type $k$ is replaced by cycles of total weight $2h_k$ with probability $q_k$ and $h_{k+1}$ otherwise, so its term has conditional variance $R^{-2n-2}q_k(1-q_k)(2h_k - h_{k+1})^2$. Taking expectations gives the formula. At $q = 1/2$, every $h_k = 1$, $R = 3/2$ and $\sum_k \E[Z_n(k)] = (3/2)^n$, so the sum is $\frac14\sum_{n \ge 0}(3/2)^{-n-2} = 1/3$. For $q > 3/4$, only $k = 0$ contributes, with $h = (1, 0, 0, \ldots)$, $R = 2q$ and $\E[Z_n(0)] = (2q)^n$, and the sum is $4q(1-q)\sum_{n \ge 0}(2q)^{-n-2} = 2(1-q)/(2q-1)$, the variance of the BGW limit $W_1(2,q)$.
\end{proof}

\Cref{fig: biased variance} shows $\Var(M_\infty)$ as a function of $q$. It increases toward both transition points, approaching about $0.894$ near $q_-$ and $1$ near $3/4$ from either side, and it tends to zero as $q \to 0$ or $1$, where $\pi_n$ becomes deterministic. Within the middle regime, its smallest value is numerically about $0.309$, near $q \approx 0.406$, which is below the value $1/3$ at $q = 1/2$.

\begin{figure}[t]
    \centering
    \subcaptionbox{$q = 0.05$\label{fig: biased hist low}}{\figorbox{0.31\textwidth}{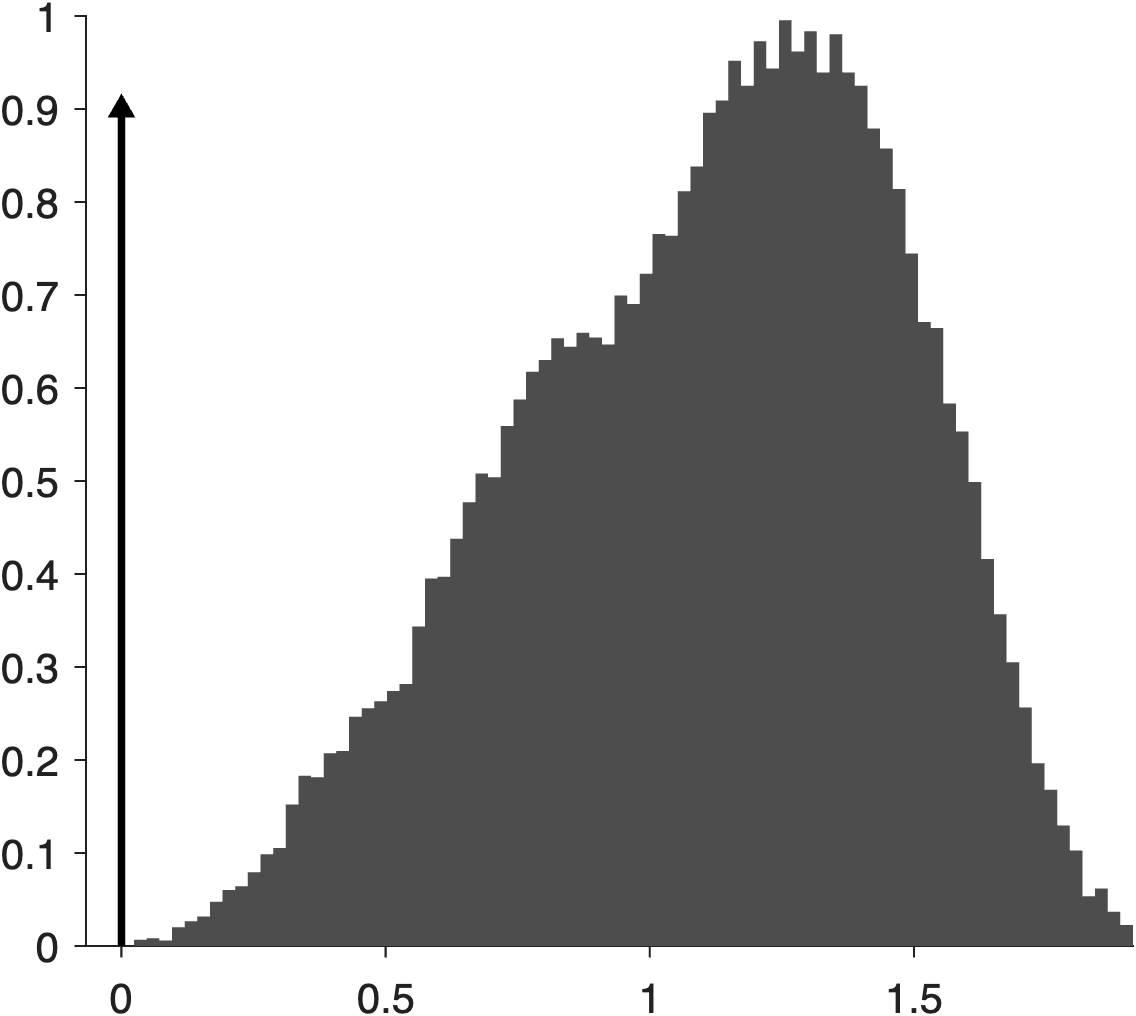}}
    \hfill
    \subcaptionbox{$q = 0.3$\label{fig: biased hist mid}}{\figorbox{0.31\textwidth}{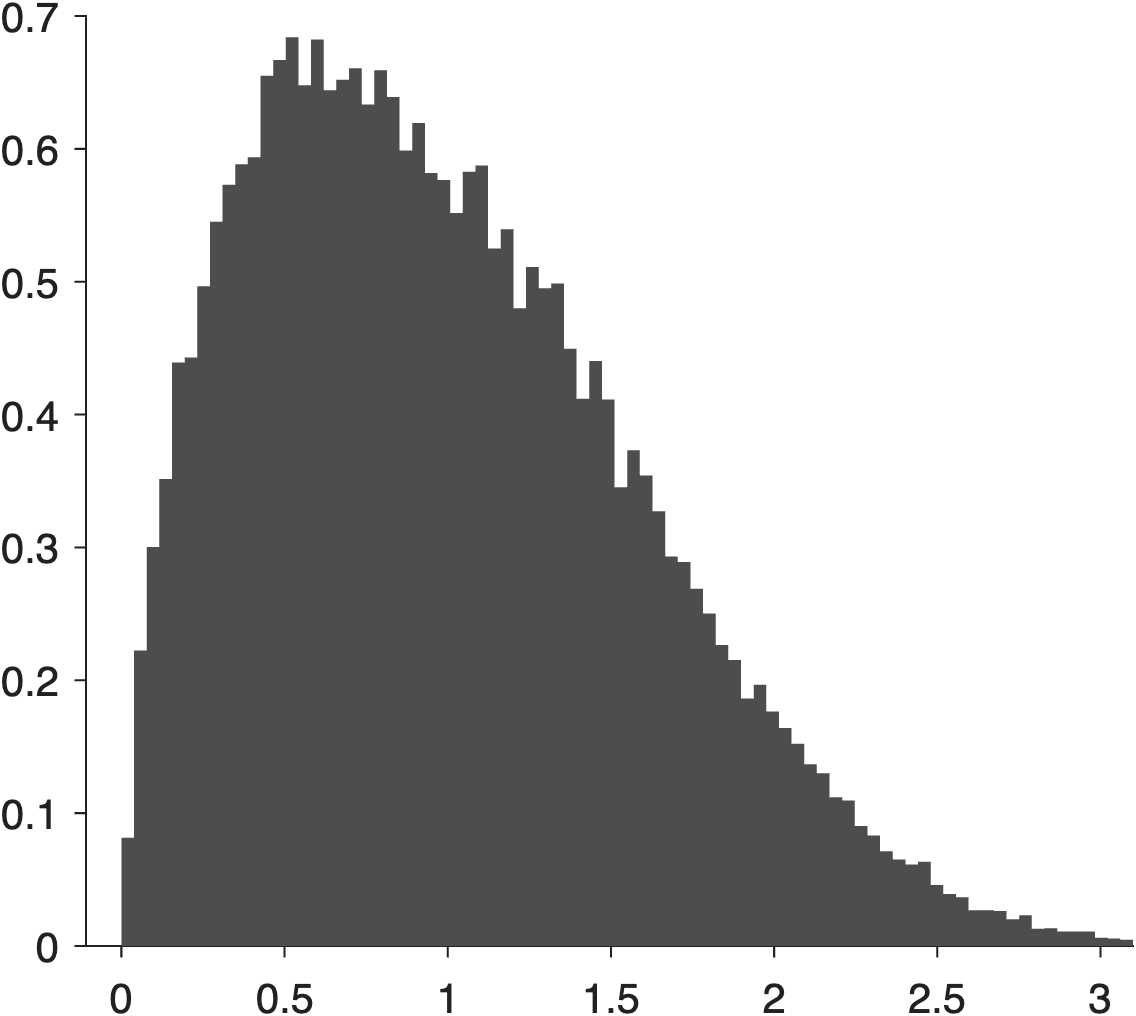}}
    \hfill
    \subcaptionbox{$q = 0.95$\label{fig: biased hist high}}{\figorbox{0.31\textwidth}{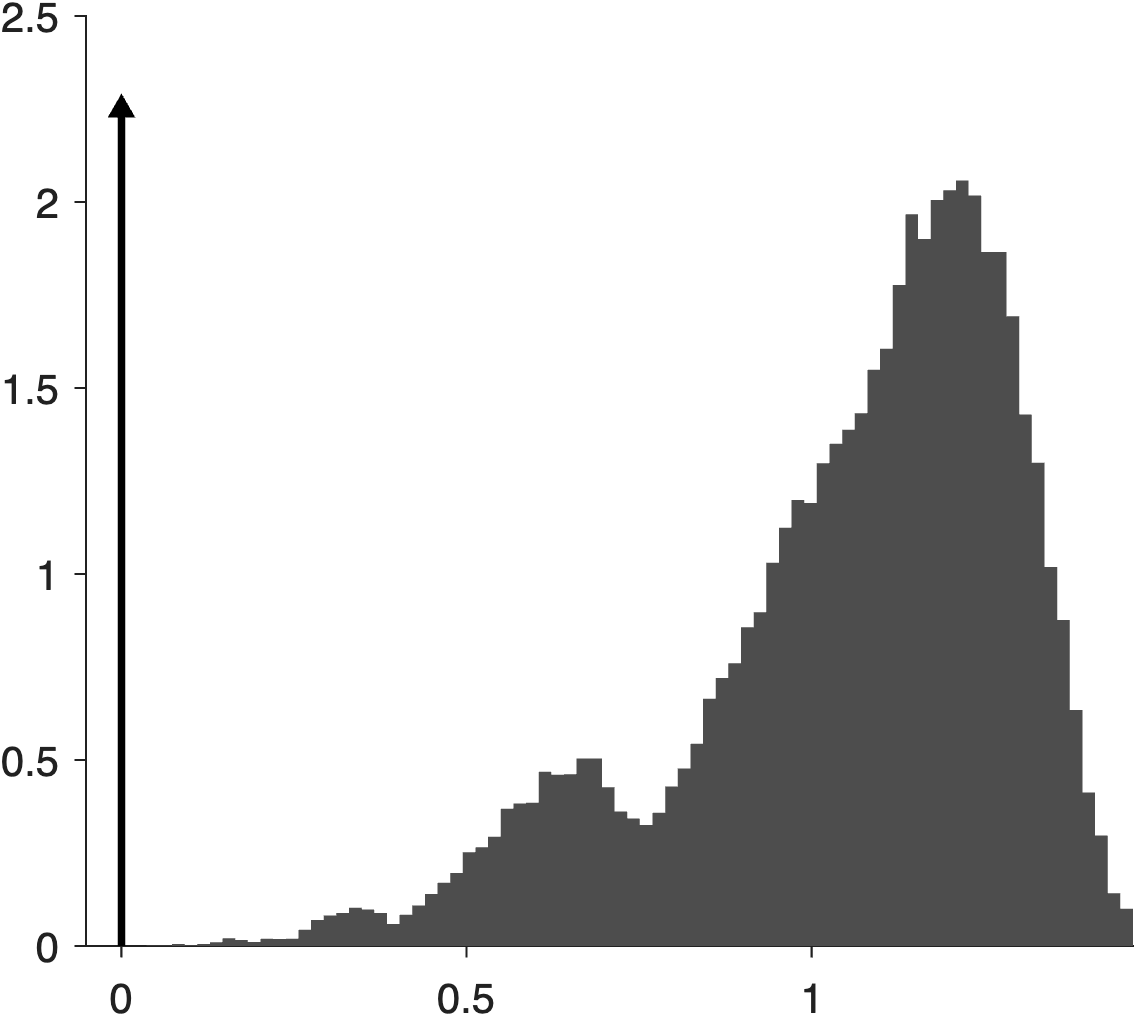}}
    \caption{Histograms of $C(\pi_n)/\E[C(\pi_n)]$ for biased binary butterfly permutations with $n = 500$, approximated by the conditional mean given the first $30$ levels (see \Cref{supp: biased numerics}). The bars show the samples between $10^{-3}$ and the $99.9\%$ quantile, normalized by the total number of samples. In (a) and (c), the atom at zero of \Cref{thm: biased limit} is marked at the origin (the height of the marker does not show its mass), and in (b) there is none.}
    \label{fig: biased limit hist}
\end{figure}

\begin{remark}
\label{rmk: biased limit law}
    \Cref{thm: biased limit} gives a family of limit laws $M_\infty(q)$ for $q \in (0,1)$, which passes through $W(2)$ at $q = 1/2$. In the middle regime, each $q_k$ is again in the middle regime, so we can also start the process from one cycle of type $k$, and we write $M_\infty^{(k)} = M_\infty(q_k)$ for its limit, with $M_\infty = M_\infty^{(0)}$. Splitting at the first step as in \Cref{prop: smoothing transform fixed point} gives
    \[
    M_\infty^{(k)} \stackrel{d}{=} \frac23\Big[\epsilon_k\cdot\big(M^{(k)}_{\infty,1} + M^{(k)}_{\infty,2}\big) + (1 - \epsilon_k)\cdot\frac{h_{k+1}}{h_k}\cdot M_\infty^{(k+1)}\Big], \qquad \epsilon_k \sim \Bern(q_k),
    \]
    where $\epsilon_k$, the two copies $M^{(k)}_{\infty,1}, M^{(k)}_{\infty,2}$ of $M_\infty^{(k)}$ and $M_\infty^{(k+1)}$ are independent. As $k \to \infty$, the coefficients converge to those of the fixed-point equation of $W(2)$, since $q_k \to 1/2$ and $h_{k+1}/h_k \to 1$, and at $q = 1/2$ the whole system is that one equation. This places the fixed-point equation of $W(2)$ inside a family of equations, with $q$ as a continuous parameter. At $q = 1/2$, \Cref{sec: W(p)} describes its solution completely, through its moments, density and tails. Doing the same for other $q$, starting with whether $M_\infty(q)$ has a density in the middle regime and how it behaves near zero, we leave for future work.

    The laws can still be told apart numerically. \Cref{fig: biased limit hist} shows histograms of $C(\pi_n)/\E[C(\pi_n)]$ for one value of $q$ in each regime, and we describe how we sampled them in \Cref{supp: biased numerics}. In the middle regime, the histogram looks much like the density of $W(2)$ in \Cref{fig:cycle limit pdf}, as one expects since the long cycles see nearly uniform labels. The variance shows the two laws differ, since $\Var(M_\infty) \approx 0.347$ at $q = 0.3$, slightly above $1/3$ (\Cref{fig: biased variance}). In the outer regimes, the limit is an atom at zero together with a continuous part, which comes from the BGW limits of the fixed points or of the 2-cycles.
\end{remark}

We leave several directions for future work. For uniform labels, \Cref{sec: W(p)} describes the limit law $W(p)$ in detail, through its moments, density and tails. We would like an analogous description of the biased limits $M_\infty(q)$, starting in the middle regime with whether $M_\infty(q)$ has a density and how it behaves near zero (\Cref{rmk: biased limit law}). In the outer regimes, we also leave open the order of $C(\pi_n)$ on the event $\{M_\infty = 0\}$, where the remaining types take over at a smaller order (at a smaller exponential rate away from the transition points). The cycle statistics of \Cref{sec: fixed lengths}, for cycles of fixed length, the longest and shortest cycles, and the profile of cycle lengths, could also be studied for biased labels, starting from the branching structure of \Cref{prop: biased multitype}. The bias could also depend on $n$, as in the results for Mallows permutations on $S_N$ \cite{gladkich2018cycle,mukherjee}. For instance, we could take $q_n$ within order $1/n$ of the transition points, or $n(1-q_n)$ converging to a constant.

Beyond the binary case, the same approach applies to $\B_n^{(m)}(\eta)$ for any arity $m$ and label law $\eta$. By \Cref{prop: orbit branching} and \Cref{rmk: composite orbit}, a cycle of length $\ell$ then becomes $\gcd(m,S)$ cycles of equal length, where $S$ has law $\eta^{*\ell}$, so the cycles again form a branching process with the cycle lengths as types. For prime $p$, the split probabilities $\eta^{*\ell}(0)$ again converge to $1/p$ along the lengths $\ell = p^k$ whenever $\eta$ is not a point mass, so we expect the same picture of competing growth rates at the shortest cycle lengths. The number of fixed points is the one statistic where the answer is already complete for every $m$ and $\eta$ (\Cref{thm: fixed points bgw}).

As noted in \Cref{sec: separable}, the biased model of this section is the separable permutation with iid $\oplus$ and $\ominus$ labels on the complete binary tree, with $q$ the probability of $\oplus$. This raises the question of cycles when the tree is random as well, as for uniform separable permutations \cite{bassino2018brownian}, their versions with biased signs \cite{BorgaSkew}, or the recursive separable permutations of \cite{FRL23}. Here the cycle recursion of \Cref{prop: number cycles butterfly} breaks down at a $\ominus$ node whose two blocks have different sizes, since the cycles then depend on more than the product of the two blocks, and such a node can even create new fixed points. For fixed points, the counts on the diagonals $\{i : \pi(i) = i + k\}$ add at a $\oplus$ node and shift by the block sizes at a $\ominus$ node, which gives a linear recursion that reduces to \Cref{thm: fixed points bgw} on the complete tree. We leave the growth of the number of cycles and fixed points in these models for future work.

\appendix
% Appendices for "Cycle statistics of butterfly permutations".
% Loaded by butterfly_cycles.tex after \appendix. No preamble here.

\section{Proofs of standard results}
\label{app: proofs}

This appendix collects the proofs that follow standard arguments, grouped by the section of the main text where the results are stated.

\subsection{Products of label fields}
\label{supp: total}

\begin{proof}[Proof of \Cref{prop: convolution}]
We induct on $n$. The case $n=0$ is trivial. For $n=1$,
\[
\B_1^{(p)} = \langle \zeta_p\rangle \cong \mathbb Z/p\mathbb Z,
\]
and $\pi(t_j)=\zeta_p^{t_j}$. Hence $$\prod_{j=1}^k \pi(t_j) = \zeta_p^{\sum_{j=1}^k t_j} = \pi(\tilde t),$$ where $\tilde t = \sum_{j=1}^k t_j \sim \eta^{*k}$, since $t_1,\ldots,t_k$ are iid with law $\eta$.

Assume the result holds for depth $n-1\ge1$. Writing $\mathbf x_j = (\mathbf y_j^{(1)},\ldots,\mathbf y_j^{(p)},t_j)$, we have
\[
\pi(\mathbf x_j) = (\zeta_p^{t_j}\otimes\mathbf 1) \cdot \bigoplus_{\ell=1}^p \pi(\mathbf y_j^{(\ell)}).
\]
Repeatedly applying the wreath-product identity
$$
\left(\bigoplus_{\ell=1}^p A_\ell\right)(\zeta_p^t \otimes \V 1) = (\zeta_p^t \otimes \V 1)\left(\bigoplus_{\ell = 1}^p A_{[\ell + t]_p}\right)
$$
and the mixed-product property yields
\begin{align*}
\prod_{j=1}^k \pi(\mathbf x_j) = \prod_{j=1}^k \left[ (\zeta_p^{t_j}\otimes\mathbf 1) \cdot \bigoplus_{\ell=1}^p \pi(\mathbf y_j^{(\ell)}) \right] = \left( \zeta_p^{\sum_{j=1}^k t_j} \otimes \mathbf 1 \right) \cdot \bigoplus_{\ell=1}^p \prod_{j=1}^k \pi\left( \mathbf y_j^{([\ell+\sum_{i=j+1}^k t_i]_p)} \right).
\end{align*}
This shows $\prod_{j=1}^k \pi(\mathbf x_j) = \pi(\tilde{\mathbf x})$, with $\tilde t$ and $\pi(\tilde{\mathbf y}^{(\ell)})$ as claimed.

It remains to identify the distribution of $\tilde{\mathbf x}$. Since $\tilde t=\sum_{j=1}^k t_j \sim \eta^{*k}$, it suffices to analyze the sub-blocks. Conditioning on $(t_1,\ldots,t_k)$, for each fixed $j$ the map
\[
\ell \mapsto \left[\ell+\sum_{i=j+1}^k t_i\right]_p
\]
is a permutation of $[p]$. Hence
\[
\left( \mathbf y_j^{([\ell+\sum_{i=j+1}^k t_i]_p)} \right)_{\ell=1}^p
\]
is simply a reordering of $(\mathbf y_j^{(1)},\ldots,\mathbf y_j^{(p)})$, and so still consists of iid $\eta$-distributed coordinates. Hence, for each $\ell$, the factors in
\[
\pi(\tilde{\mathbf y}^{(\ell)}) = \prod_{j=1}^k \pi\left( \mathbf y_j^{([\ell+\sum_{i=j+1}^k t_i]_p)} \right)
\]
are iid copies of $\B_{n-1}^{(p)}(\eta)$, independently across $j=1,\ldots,k$. By the inductive hypothesis, $\pi(\tilde{\mathbf y}^{(\ell)}) \sim \B_{n-1}^{(p)}(\eta^{*k})$, independently across $\ell=1,\ldots,p$. The conditional joint law of these $p$ blocks is the product law of independent $\eta^{*k}$ label fields and does not depend on $(t_1,\ldots,t_k)$. Thus the blocks are independent of the root labels, despite their coordinate expressions involving those labels. This shows $\pi(\tilde{\mathbf x}) \sim \B_n^{(p)}(\eta^{*k})$, completing the induction.
\end{proof}

\begin{proof}[Proof of \Cref{cor: truncation commutes}]
We induct on $m$. The case $m=0$ is trivial (since $\B_0^{(p)}$ is the trivial group). Assume the claim holds for depth $m-1$, where $m \ge 1$. By \Cref{prop: convolution},
\[
\pi(\tilde{\mathbf y}^{(\ell)}) = \prod_{j=1}^k \pi\left( \mathbf y_j^{([\ell+\sum_{i=j+1}^k t_i]_p)} \right).
\]
The shifts depend only on the root labels $t_1,\ldots,t_k$, and hence are unchanged by truncation. Applying $\tau_{m-1}$ to both sides and using the inductive hypothesis gives
\[
\tau_{m-1}\left(\pi(\tilde{\mathbf y}^{(\ell)})\right) = \prod_{j=1}^k \tau_{m-1}\left( \pi(\mathbf y_j^{([\ell+\sum_{i=j+1}^k t_i]_p)}) \right).
\]
Now the depth-$m$ truncation of an element of $\B_n^{(p)}$ is determined by its root label together with the depth-$(m-1)$ truncations of its $p$ sub-blocks. Since these satisfy exactly the same recursive product rule as multiplication in $\B_m^{(p)}$, it follows that
\[
\tau_m\left(\prod_{j=1}^k \pi(\mathbf x_j)\right) = \prod_{j=1}^k \tau_m(\pi(\mathbf x_j)).
\]
\end{proof}

\subsection{Fixed point, density and tails of the limit law}
\label{supp: W}

\begin{proof}[Proof of \Cref{cor: moment convergence cycles}]
We first bound the moments of $W_n(p)$ uniformly in $n$, and then pass to the limit. Put $m_{k,n} = \E[W_n(p)^k]$. Expanding the finite-level recursion $W_{n+1}(p) \stackrel{d}{=} \lambda_p^{-1}\sum_{j=1}^{\xi_n} W_n^{(j)}(p)$ via the multinomial theorem, the compositions of $k$ with one part equal to $k$ contribute $\lambda_p \cdot m_{k,n}$ in total, so that
\[
m_{k,n+1} = \lambda_p^{1-k}\, m_{k,n} + \frac1p \cdot \frac{1}{\lambda_p^k} \sum_{\substack{i_1+\cdots+i_p=k\\ i_j < k\ \forall j}} \binom{k}{i_1,\ldots,i_p}\prod_{j=1}^p m_{i_j,n}.
\]
For $k \ge 2$, the first coefficient is less than one. Induction on $k$ therefore yields $\sup_n m_{k,n} < \infty$, starting from $m_{0,n} = m_{1,n} = 1$. The bound at order $k+1$ gives uniform integrability at order $k$, so almost sure convergence implies $m_{k,n} \to \E[W(p)^k] < \infty$. Passing to the limit and rearranging proves \eqref{eq: final cycles moment recursion}. At $k = 2$, the sum equals $p(p-1)$, and hence
\[
m_2 = \frac{p-1}{\lambda_p^2 - \lambda_p} = \frac{p^2}{2p-1}, \qquad \Var(W(p)) = m_2 - 1 = \frac{(p-1)^2}{2p-1}.
\]
\end{proof}

\begin{proof}[Proof of \Cref{prop: W(p) density}]
    By \Cref{cor: BGW identification}, $(C(\pi_n))$ is a BGW process with offspring distribution $\xi\in\{1,p\}$, and $W(p)$ is its martingale limit. We write $(L_n)$ and $L(p)$ for this process and its limit to match the BGW literature.

    \medskip\noindent
    \textit{(i)} Since $\mathbb P(\xi=0)=0$ and $\mathbb E[\xi]=\lambda_p>1$, the process never becomes extinct, and the Kesten--Stigum theorem gives $\P(L(p)>0) = 1$, so $\P(W(p) > 0) = 1$.

    \medskip\noindent
    \textit{(ii)} Absolute continuity of $W(p)$ on $(0,\infty)$ follows from Athreya~\cite{Athreya1971}. Continuity and positivity of the density $f_p$ follow from Dubuc~\cite{Dubuc1971AIF} and Dubuc--Seneta~\cite{DubucSeneta1976}.

    \medskip\noindent
    \textit{(iii)} Following the terminology of Dubuc--Seneta~\cite{DubucSeneta1976}, the period $L$ of a BGW process with offspring distribution $\xi$ is defined by
    \[
    L = \gcd\{h-s:\mathbb P(\xi=h)>0,\ \mathbb P(\xi=s)>0\},
    \]
    and $r$ is the common residue modulo $L$ of any $k$ satisfying $\mathbb P(\xi=k)>0$. Since $\xi\in\{1,p\}$, the BGW process $(L_n)_{n\ge0}$ has type $(L,r) = (p-1,1)$. Since $L_0=1$, the local limit theorem of \cite{DubucSeneta1976} (see also \cite{AbrahamDelmas2019}) yields that whenever $(y_n)$ are positive integers with $y_n \equiv 1 \pmod{p-1}$ and $y_n/\lambda_p^n\to t>0$,
    \[
    \lim_{n\to\infty} \big[\lambda_p^n\cdot \mathbb P(L_n=y_n) - (p-1)f_p(t)\big] = 0.
    \]
    Rearranging terms, with $L_n = C(\pi_n)$, gives \eqref{eq: cycles llt}.
\end{proof}

\begin{proof}[Proof of \Cref{prop: tails}]
    By \Cref{cor: BGW identification}, $W(p)$ is the martingale limit of the BGW process with offspring generating function $f(s) = (1 - \frac1p) s + \frac{1}{p}\,s^p$. Since $\P(\xi = 0) = 0$ and $f'(0) = 1 - \frac1p \in (0,1)$, this is the Schr\"oder case of \cite{Jones2004}, which gives the distribution function in part (i) with $\sigma_p = \log(1/f'(0))/\log\lambda_p$. The density estimate is the Schr\"oder asymptotic in \cite[Section 1.3, equation (13)]{FW07}. Since $V_p$ is continuous, positive and multiplicatively periodic, it is bounded above and away from zero, which gives the limits of $f_p$ at the origin, as $\sigma_p > 1$ exactly when $p < (3+\sqrt5)/2 \approx 2.618$. For part (ii), the offspring is bounded with maximum $p$, so the right tail follows from \cite{Jones2004} with $\tau_p = \log p/\log\lambda_p > 1$ (see also \cite{AbrahamDelmas2019} for both tails).
\end{proof}

\subsection{The shortest cycle}
\label{supp: shortest}

\begin{proof}[Proof of \Cref{prop: shortest cycle}]
    Give each cycle of $\pi_n$ the position $k$ if it has length $p^k$, starting from $\pi_0 = \V 1$, a single fixed point at position $0$. By \Cref{prop: orbit branching}, conditional on $\mathcal F_n$, each cycle of $\pi_n$ is replaced in $\pi_{n+1}$, independently of the other cycles, either by $p$ cycles of the same length with probability $1/p$, or by one cycle of $p$ times the length. So the positions form a branching random walk in the sense of \cite{DekkingHost1991}, determined by the random vector $(N; D_1,\ldots,D_N)$ equal to $(p; 0,\ldots,0)$ with probability $1/p$ and to $(1; 1)$ otherwise, and $K_{\min}(\pi_n)$ is its minimal displacement at time $n$.

    In their notation, $N(0) \in \{0, p\}$ and $N(1) \in \{0,1\}$, with $\E N(0) = p\cdot\frac1p = 1$, so the walk is critical, and $\E N(1) = 1 - \frac1p > 0$. The steps are bounded by $L = 1$ and $\E N^2 < \infty$. Their other assumptions, $\P(N = 0) = 0$, $\E N = 2 - \frac1p > 1$ and $\P(N(0) = 1) = 0 < 1$, also hold. So \cite[Theorem 8]{DekkingHost1991} applies, which gives the first claim, and the second follows by dividing by $\log\log n$.
\end{proof}

\subsection{The empirical cycle profile}
\label{supp: large}

\begin{proof}[Proof of \Cref{thm: profile cycles}]
    Write $X_{n,k}=C_{p^k}(\pi_n)$ for $0 \le k \le n$ and $X_{n,k} = 0$ otherwise, and write $T_n=C(\pi_n) = \sum_k X_{n,k}$, $\lambda = \lambda_p$, and $W_n = T_n/\lambda^n$. \Cref{prop: mean fixed cycles} gives
    \[
    b_{n,k} := \frac{\E[X_{n,k}]}{\lambda^n} = \binom{n}{k}v^k(1-v)^{n-k}.
    \]
    The proportions $X_{n,k}/T_n$ are normalized by the random total $T_n$, and the $b_{n,k}$ by its mean. To compare them, we work on the event $\{W_n > a\}$ for a small $a > 0$, where $T_n > a\lambda^n$ and so $X_{n,k}/T_n \le a^{-1}X_{n,k}/\lambda^n$. This event has probability close to one for small $a$, since $W_n \to W(p) > 0$ almost surely under the generating-tree coupling by \Cref{thm: cycles uniform} and \Cref{prop: W(p) density}, so that
    \begin{equation}\label{eq: Wn small}
        \lim_{a \downarrow 0}\limsup_{n \to \infty} \P(W_n \le a) \le \lim_{a \downarrow 0} \P(W(p) \le a) = 0.
    \end{equation}
    On this event, both statements reduce to bounds on moments of the $X_{n,k}$.

    We first show the weak convergence. Fix $\varepsilon, \delta > 0$, and let $I_n = \{k : |k/n - v| > \varepsilon\}$. On $\{W_n > a\}$, we have $\mu_n(\{x: |x-v|>\varepsilon\}) \le (a\lambda^n)^{-1}\sum_{k \in I_n} X_{n,k}$, so Markov's inequality gives
    \begin{align*}
    \P\left(\mu_n(\{x: |x-v|>\varepsilon\}) > \delta\right) &\le \P(W_n \le a) + \frac{1}{a\delta}\sum_{k \in I_n} b_{n,k}\\
    &= \P(W_n \le a) + \frac{1}{a\delta}\,\P\left(\left|\Binom(n,v)/n - v\right| > \varepsilon\right).
    \end{align*}
    The last term tends to zero as $n \to \infty$ by the weak law of large numbers. Taking $n \to \infty$ and then $a \downarrow 0$ with \eqref{eq: Wn small}, the mass that $\mu_n$ puts outside of every neighborhood of $v$ vanishes in probability, which is the weak convergence.

    For \eqref{eq: profile sup}, note $\max_k b_{n,k} = O(n^{-1/2})$ by Stirling's formula. So both terms inside the supremum are small, and it suffices to show the largest proportion $\max_k X_{n,k}/T_n$ vanishes in probability. For this we use the second moments
    \[
    D_n = \frac{1}{\lambda^{2n}}\sum_k \E[X_{n,k}^2].
    \]
    By \eqref{eq: fixed cycle length recursion} and \eqref{eq: rde fixed coord}, with root label $t$ and for all $k$ at the same time,
    \[
    X_{n+1,k} = \begin{cases}
        \sum_{\ell=1}^p X_{n,k}^{(\ell)}, & t = 0,\\
        \tilde X_{n,k-1}, & t \ne 0,
    \end{cases}
    \]
    where the $X_{n,k}^{(\ell)}$ are the counts for the $p$ child permutations, which are independent, and $\tilde X_{n,k}$ are the counts for their ordered product, which is uniform given $t$. Taking second moments and summing over $k$ gives
    \[
    \sum_k \E[X_{n+1,k}^2] = \frac1p\Big(p\sum_k\E[X_{n,k}^2] + p(p-1)\sum_k \E[X_{n,k}]^2\Big) + \Big(1 - \frac1p\Big)\sum_k\E[X_{n,k}^2],
    \]
    and dividing by $\lambda^{2n+2}$,
    \[
    D_{n+1} = \frac{1}{\lambda}\cdot D_n + \frac{p-1}{\lambda^{2}}\sum_k b_{n,k}^2.
    \]
    Since $\sum_k b_{n,k} = 1$, we have $\sum_k b_{n,k}^2 \le \max_k b_{n,k} \to 0$. As $1/\lambda < 1$, it follows $D_n \to 0$.

    Now let $a, \delta > 0$. On $\{W_n > a\}$, we have $\max_k X_{n,k}/T_n \le (a\lambda^n)^{-1}(\sum_k X_{n,k}^2)^{1/2}$, so by Markov's inequality
    \[
    \P\left(\max_k \frac{X_{n,k}}{T_n} > \delta\right) \le \P(W_n \le a) + \frac{1}{a^2\delta^2}\cdot\E\left[\sum_k \left(\frac{X_{n,k}}{\lambda^n}\right)^2\right] = \P(W_n \le a) + \frac{D_n}{a^2\delta^2}.
    \]
    Taking $n \to \infty$ and then $a \downarrow 0$ with \eqref{eq: Wn small} shows $\max_k X_{n,k}/T_n \to 0$ in probability. Finally,
    \[
    \sup_k \left|\frac{X_{n,k}}{T_n} - b_{n,k}\right| \le \max_k \frac{X_{n,k}}{T_n} + \max_k b_{n,k} \xrightarrow[n \to \infty]{\P} 0.
    \]
\end{proof}

\begin{proof}[Proof of \Cref{prop: profile local}]
    We keep the notation $X_{n,k}$, $T_n$, $\lambda$, $W_n$ and $b_{n,k}$ from the proof of \Cref{thm: profile cycles}, and let $S_{n,k} = \E[X_{n,k}^2]/\lambda^{2n}$ and $M_n = \max_k S_{n,k}$. The second moment identity in that proof holds for each $k$ separately, which gives
    \[
    S_{n+1,k} = \frac{1}{\lambda^2}\Big(S_{n,k} + \Big(1 - \frac1p\Big)S_{n,k-1}\Big) + \frac{p-1}{\lambda^2}\, b_{n,k}^2.
    \]
    Since $1 + (1 - \frac1p) = \lambda$ and $\max_k b_{n,k} \le B/\sqrt{n+1}$ for a constant $B$ by Stirling's formula, we get $M_{n+1} \le M_n/\lambda + (p-1)B^2/(\lambda^2(n+1))$, and so $M_n \le B'/(n+1)$ for some constant $B'$.

    Now let $s = s_n = \lceil \log n/\log \lambda \rceil$, so $\lambda^s \ge n$. By \Cref{prop: orbit branching}, conditional on $\mathcal F_s$, the cycles of $\pi_n$ that descend from a cycle of $\pi_s$ of length $p^j$ are those of an independent copy of $\pi_{n-s}$ with all lengths multiplied by $p^j$ (see \Cref{rmk: brw comparison}). With $Z_s(j) = X_{s,j}$, this gives
    \begin{gather*}
    \frac{\E[X_{n,k} \mid \mathcal F_s]}{\lambda^n} = \frac{1}{\lambda^s}\sum_{j=0}^{s} Z_s(j)\, b_{n-s,k-j},\\
    \frac{\Var(X_{n,k} \mid \mathcal F_s)}{\lambda^{2n}} \le \frac{1}{\lambda^{2s}}\sum_{j=0}^{s} Z_s(j)\, S_{n-s,k-j} \le \frac{B' W_s}{\lambda^s (n-s+1)}.
    \end{gather*}
    For the mean, write $K_n = \{k : |k - vn| \le A\sqrt n\}$. For $k \in K_n$ and $0 \le j \le s$,
    \[
    \frac{b_{n-s,k-j}}{b_{n,k}} = \prod_{i=0}^{j-1}\frac{k-i}{v(n-i)}\cdot\prod_{i=0}^{s-j-1}\frac{n-k-i}{(1-v)(n-j-i)} = 1 + O\Big(\frac{s}{\sqrt n}\Big)
    \]
    uniformly, since each factor is $1 + O(A/\sqrt n + s/n)$. As $\sum_j Z_s(j) = T_s$, it follows that
    \[
    \sup_{k \in K_n}\left|\frac{\E[X_{n,k} \mid \mathcal F_s]}{\lambda^n b_{n,k}} - W_s\right| \le W_s \cdot O\Big(\frac{\log n}{\sqrt n}\Big) \xrightarrow[n\to\infty]{} 0 \quad \text{almost surely}.
    \]
    For the fluctuations, $b_{n,k} \ge c_A/\sqrt n$ for $k \in K_n$ and some $c_A > 0$, again by Stirling's formula. So by Chebyshev's inequality and a union bound over the at most $2A\sqrt n + 1$ values $k \in K_n$, for $\varepsilon > 0$,
    \[
    \P\left(\sup_{k \in K_n}\left|\frac{X_{n,k} - \E[X_{n,k} \mid \mathcal F_s]}{\lambda^n b_{n,k}}\right| > \varepsilon \,\middle|\, \mathcal F_s\right) \le (2A\sqrt n + 1)\cdot\frac{n}{c_A^2\varepsilon^2}\cdot\frac{B' W_s}{\lambda^s(n-s+1)} \le \frac{B'' W_s}{\sqrt n},
    \]
    using $\lambda^s \ge n$. Taking expectations, with $\E[W_s] = 1$, the left-hand side tends to zero.

    Combining the two bounds, $\sup_{k \in K_n}|X_{n,k}/(\lambda^n b_{n,k}) - W_s| \to 0$ in probability. Since $W_s$ and $W_n = T_n/\lambda^n$ both converge almost surely to $W(p) > 0$, dividing by $W_n$ gives the claim.
\end{proof}

\subsection{The growth exponent in the biased model}
\label{supp: biased exponent}

\begin{proof}[Proof of \Cref{prop: biased exponent}]
    Fix $q \in (0,1)$ and write
    \[
    R = \max(3/2,\ 2q_0,\ 2q_1).
    \]
    Since $q_j \downarrow 1/2$ for $j \ge 1$, we also have $R = \max(3/2, \sup_{j\ge0} 2q_j)$. We proceed to show $\alpha(q)$ exists and equals $\log_2 R$ by establishing matching upper and lower bounds.

    \textit{Upper bound.} Fix $\varepsilon \in (0,1/2)$ and choose $K \ge 1$ such that $q_K \le 1/2 + \varepsilon$. Note the interval $I_\varepsilon = [1/2, 1/2+\varepsilon]$ is mapped into itself by $g$. For $r \in I_\varepsilon$, the two coefficients in \eqref{eq: biased mean recursion} sum to $1 + r \le 3/2 + \varepsilon$, so induction on $n$ gives
    \[
    \sup_{r \in I_\varepsilon} m_n(r) \le (3/2+\varepsilon)^n.
    \]
    Now let $R_\varepsilon = \max(2q_0,\ldots,2q_{K-1}, 3/2+\varepsilon)$. For each $j < K$, iterating \eqref{eq: biased mean recursion} in $n$ yields
    \[
    m_n(q_j) = (2q_j)^n + (1-q_j) \sum_{\ell=0}^{n-1} (2q_j)^{n-1-\ell} \cdot m_\ell(q_{j+1}).
    \]
    We show by backward induction on $j$ that
    \[
    m_n(q_j) \le (K - j + 1) \cdot (n+1)^{K-j} \cdot R_\varepsilon^n, \qquad 0 \le j \le K,
    \]
    for all $n \ge 0$. For $j = K$ this is the bound above. Suppose it holds for $j + 1 \le K$. We use $2q_j \le R_\varepsilon$ and $(1-q_j) \le R_\varepsilon$ in the identity above and apply the inductive hypothesis to each term of the sum. Then the $\ell$th term is at most $(K-j)(\ell+1)^{K-j-1}R_\varepsilon^{n} \le (K-j)\, n^{K-j-1} R_\varepsilon^n$, and summing (the case $n = 0$ is direct) gives
    \[
    m_n(q_j) \le R_\varepsilon^n + n \cdot (K-j) \cdot n^{K-j-1} R_\varepsilon^{n} \le (K - j + 1) \cdot (n+1)^{K-j} \cdot R_\varepsilon^n.
    \]
    It follows
    \[
    \limsup_{n\to\infty} \frac1n \log_2 m_n(q) \le \log_2 R_\varepsilon,
    \]
    and letting $\varepsilon \downarrow 0$ gives the upper bound $\log_2 R$.

    \textit{Lower bound.} First, using $m_n(g(r)) \ge 0$ in \eqref{eq: biased mean recursion}, we have $m_n(r) \ge (2r)^n$ for every $r \in [0,1]$. It follows
    \[
    m_n(q) \ge (2q)^n, \qquad m_n(q) \ge (1-q)\cdot m_{n-1}(g(q)) \ge (1-q) \cdot (2g(q))^{n-1}, \qquad n \ge 1.
    \]
    For the remaining bound, note $g$ maps $[1/2,1]$ into itself. Then induction gives
    \[
    m_n(r) \ge (3/2)^n, \qquad r \in [1/2,1],
    \]
    since $2r \cdot m_n(r) + (1-r) \cdot m_n(g(r)) \ge (1 + r) \cdot (3/2)^n$ and $1 + r \ge 3/2$. As $g(q) \ge 1/2$, we obtain
    \[
    m_n(q) \ge (1-q) \cdot (3/2)^{n-1}.
    \]
    These three bounds give $\liminf_n n^{-1} \log_2 m_n(q) \ge \log_2 R$, which establishes \eqref{eq: alpha biased}. For the piecewise form, note $g(q) \le q$ for $q \ge 1/2$ and $2q \le 1$ for $q \le 1/2$. Solving $2g(q) = 3/2$ on $(0,1/2)$ gives $q_-$, and solving $2q = 3/2$ gives $3/4$.
\end{proof}

\begin{lemma}
\label{lem: biased monotone}
For each $t \ge 0$, the map $r \mapsto m_t(r)$ is nondecreasing on $[1/2,1]$.
\end{lemma}

\begin{proof}
    We induct on $t$, with $m_0 \equiv 1$. Note $g$ is nondecreasing on $[1/2,1]$ with $g(r) \le r$ there. Assume the claim holds for $t$, and let $1/2 \le r < r' \le 1$. Put $\Delta(r) = 2m_t(r) - m_t(g(r))$, which is nonnegative since $m_t(g(r)) \le m_t(r)$. Then \eqref{eq: biased mean recursion} reads $m_{t+1}(r) = r \cdot \Delta(r) + m_t(g(r))$, and so
    \begin{align*}
    m_{t+1}(r') - m_{t+1}(r) &= (r'-r)\cdot \Delta(r') + 2r\cdot\big[m_t(r') - m_t(r)\big]\\
    &\qquad + (1-r)\cdot\big[m_t(g(r')) - m_t(g(r))\big] \ge 0,
    \end{align*}
    using the inductive hypothesis for the last two terms.
\end{proof}

\subsection{Moments in the biased model}
\label{supp: biased}

\begin{proof}[Proof of \Cref{lem: biased moments}]
    For $k \ge 1$, we have $1/2 \le q_k \le q_1$, so $m_t(q_k) \le m_t(q_1)$ by \Cref{lem: biased monotone}. Thus
    \[
    B = \sup_{t \ge 0} \frac{\max\left(m_t(q), m_t(q_1)\right)}{R^t},
    \]
    which is finite by \eqref{eq: biased type means} for $k = 0,1$.

    For the second moment, put $S_t(r) = \E[X_t(r)^2]$. The root recursion from \Cref{prop: random number cycles gen} for $p = 2$ gives
    \[
    X_{t+1}(r) \stackrel{d}{=} \epsilon\cdot\big(X_t(r) + X'_t(r)\big) + (1-\epsilon)\cdot \tilde X_t(g(r)),
    \]
    with $X_t(r), X'_t(r)$ iid and independent of $\tilde X_t(g(r)) \sim X_t(g(r))$ and of $\epsilon \sim \Bern(r)$. Hence
    \[
    S_{t+1}(q_k) = 2q_k \cdot S_t(q_k) + 2q_k\cdot m_t(q_k)^2 + (1-q_k)\cdot S_t(q_{k+1}) \le 2\sup_{j \ge 0} S_t(q_j) + 2B^2R^{2t}.
    \]
    Write $A_t = \sup_j S_t(q_j)/R^{2t}$. Using $R^2 \ge 9/4$, this gives $A_{t+1} \le \frac{8}{9}(A_t + B^2)$, so that $A_t \le \max(A_0, 8B^2)$ for all $t$.
\end{proof}

\section{Exact laws and numerical values}
\label{app: numerics}

\subsection{Exact laws and the density of \texorpdfstring{$W(p)$}{W(p)}}
\label{app: exact laws}

\begin{remark}
\Cref{fig:cycle limit pdf} was generated at level $n=20$ by plotting
\[
\left(\frac{k}{(3/2)^n},\, (3/2)^n \cdot \mathbb{P}(C(\pi_n)=k)\right), \qquad 1 \le k \le \left\lfloor 4\cdot (3/2)^n \right\rfloor = 13{,}301,
\]
where $\mathbb{P}(C(\pi_n)=k)=s_2^{\B}(n,k)/2^{2^n-1}$. The values $s_2^{\B}(n,k)$ were computed in Mathematica using the recursion
\[
s_2^{\B}(n+1,k) = 2^{2^n-1}s_2^{\B}(n,k) + \sum_{j=1}^{k-1} s_2^{\B}(n,j)s_2^{\B}(n,k-j)
\]
at level $n=20$ with rational arithmetic. Note that $|\B_n^{(2)}| = 2^{2^n-1} \approx 3.37 \times 10^{315{,}652}$ for $n = 20$. \Cref{t:snk} lists exact values of $s_2^{\B}(n,k)$ for small $n$.
\end{remark}

\begin{table}[ht!]
\centering
\begin{tabular}{r|ccccccccc}
&\multicolumn{8}{c}{$k$}\\
$n$ & 1 & 2 & 3 & 4 & 5 & 6 &7& 8 & \ldots \\ \hline
1 & 1& 1\\
2 & 2& 3& 2& 1\\
3 & 16& 28& 28& 25& 16& 10& 4& 1\\
4 & 2{,}048& 3{,}840& 4{,}480& 4{,}880& 4{,}416& 3{,}976& 3{,}128& 2{,}337 &\ldots
\end{tabular}
\caption{$s_2^{\B}(n,k)$ for small $n$.}
\label{t:snk}
\end{table}

\begin{remark}
The periodicity arises for $p \ge 3$, with period $p-1$. \Cref{t:snk 3,t:snk 5} give exact values of $s_p^{\B}$ for $p=3,5$, for $k\equiv 1\pmod{p-1}$ and small $n$. \Cref{fig:cycle limit pdf-3} approximates $f_3(t)$ on $[0.1,5]$ by plotting, for $n = 9$, the points
\begin{gather*}
    \left( \frac{2j+1}{(5/3)^n},\; \frac12\left(\frac{5}{3}\right)^{n} \cdot \mathbb{P}\left(C(\pi_n) = 2j+1\right) \right),
    \\
    \left\lceil \frac{0.1\cdot\left(\frac{5}{3}\right)^{n} - 1}2\right\rceil = 5 \;\le\; j \;\le\;
    \left\lfloor \frac{5\cdot\left(\frac{5}{3}\right)^{n} - 1}2\right\rfloor = 247,
\end{gather*}
using Mathematica with rational arithmetic. Note $|\B_9^{(3)}| = 3^{(3^9-1)/2} \approx 2.24 \cdot 10^{4{,}695}$. Even for a smaller $n = 9$ (cf. $n=20$ for $p = 2$), properties of the limiting shape are apparent. For instance, the probability mass is highly concentrated on $[0,5]$, with $\mathbb{P}(W(3)\ge 5)\le m_{10}/5^{10}\approx 0.00635$, and the left truncation at $t=0.1$ is necessitated by the left-tail singularity $f_3(t)\to\infty$ as $t\to 0^+$ (see \Cref{prop: tails}). 
\end{remark}

\begin{table}[ht!]
\centering
\begin{tabular}{r|ccccccc}
&\multicolumn{6}{c}{$k$}\\
$n$ & 1 & 3 & 5 & 7 & 9 & 11 &\ldots \\ \hline
1 & 2& 1\\
2 & 36& 26& 12& 6 & 1\\
3 & 472{,}392& 387{,}828& 258{,}552& 198{,}396& 121{,}418& 77{,}472& \ldots\\
\end{tabular}
\caption{$s_3^{\B}(n,k)$ for small $n$.}
\label{t:snk 3}
\end{table}

\begin{table}[ht!]
\centering
\begin{tabular}{r|ccccccc}
&\multicolumn{7}{c}{$k$}\\
$n$ & 1 & 5 & 9 & 13 & 17 & 21 & 25  \\ \hline
1 & 4& 1\\
2 & 10{,}000& 3{,}524& 1{,}280& 640 & 160&20&1\\
3 & 2{,}384{,}185{,}791{,}015{,}625{,}000{,}000 & \ldots
\end{tabular}
\caption{$s_5^{\B}(n,k)$ for small $n$.}
\label{t:snk 5}
\end{table}

\subsection{Moments of \texorpdfstring{$W(2)$}{W(2)}}
\label{app: moments}

\begin{example}
    For $p = 2$, we have $m_1 = 1$ and $\lambda_2 = 3/2$, and for $k \ge 2$,
    \[
    m_k = \frac1{2(3/2)^k - 3} \cdot \sum_{j=1}^{k-1} \binom{k}j m_j m_{k-j}.
    \]
    It follows
    \begin{align*}
        m_2 &= \frac{\binom21 m_1^2}{2(3/2)^2 - 3}  = \frac43 \approx 1.33333,\\
        m_3 &= \frac{2 \binom31 m_1 m_2}{2(3/2)^3-3} = \frac{32}{15} \approx 2.13333,\\
        m_4 &=  \frac{2\binom41 m_1 m_3 + \binom42 m_2^2}{2(3/2)^4-3} = \frac{3{,}328}{855} \approx 3.89240,\\
        m_5 &= \frac{2 \binom51 m_1m_4 + 2 \binom52 m_2m_3}{2(3/2)^5 - 3} = \frac{262{,}144}{33{,}345} \approx 7.86157.
    \end{align*}
\end{example}

\begin{remark}
    For $p = 2$, we also obtain the Markov bounds
    \[
    \P(W(2) \ge t) \le \frac{m_k}{t^k}, \qquad t>0.
    \]
    For example,
    \[
    \P(W(2) \ge 4) \le \min_{1 \le k \le 100} \frac{m_k}{4^k} = \frac{m_{23}}{4^{23}} \approx 9.02 \cdot 10^{-5},
    \]
    where we use the exact recursion to compute all exact moments up to $100$.\footnote{Numerically, the sequence $\frac{m_k}{4^k}$ decreases through $k=23$ and then increases rapidly thereafter. In particular, $\frac{m_{63}}{4^{63}} \approx 1.11$ is the first observed value exceeding $1$, while $\frac{m_{100}}{4^{100}} \approx 1.96 \times 10^8$.} In particular, more than $99.99\%$ of the mass of $W(2)$ lies in the interval $[0,4]$, consistent with the approximate density plot shown in \Cref{fig:cycle limit pdf}. 
\end{remark}

\subsection{Tail exponents}
\label{app: tail exponents}

\begin{table}[ht]
\centering
\begin{tabular}{c|ccccccc}
    $p$ & $2$ & $3$ & $5$ & $7$ & $11$ & $13$ & $17$
    \\\hline
    $\sigma_p - 1$
        & $0.710$ & $-0.206$ & $-0.620$ & $-0.751$
        & $-0.853$ & $-0.878$ & $-0.909$
    \\[2pt]
    $\tau_p/(\tau_p-1)$
        & $2.409$ & $1.869$ & $1.575$ & $1.467$
        & $1.369$ & $1.342$ & $1.306$
\end{tabular}
\caption{Left-tail density exponent $\sigma_p-1$ and right-tail exponent $\tau_p/(\tau_p-1)$ at small primes.}
\label{tab:exponents}
\end{table}

\subsection{The constant \texorpdfstring{$z_p$}{z\_p}}
\label{app: zp}

\begin{remark}
\label{prop: first moment threshold}
    The constant $z_p$ is strictly increasing in $p$, since $\Xi_p(z)$ is increasing in $p$ for each $z$ while $\Xi_p$ is decreasing at $z_p$. Moreover, $z_p = 1 - \frac{1 + o(1)}{p \log p}$ as $p \to \infty$. To see this, write $\varepsilon = 1 - z_p$ and take logarithms in $z(1-z)^{1/z-1} = 1 - 1/p$, which gives
    \[
    \frac{\varepsilon}{1-\varepsilon}\log\varepsilon + \log(1-\varepsilon) = \log\left(1 - \frac1p\right).
    \]
    The right-hand side tends to zero, which forces $\varepsilon \to 0$, and then the left-hand side is $-(1+o(1))\,\varepsilon\log(1/\varepsilon)$. So $\varepsilon\log(1/\varepsilon) \sim 1/p$, and hence $\varepsilon \sim 1/(p\log p)$. For small primes,
    \begin{center}
    \renewcommand{\arraystretch}{1.2}
    \begin{tabular}{c|ccccccc}
    $p$ & $2$ & $3$ & $5$ & $7$ & $11$ & $13$ & $17$ \\ \hline $z_p$ & $0.7729$ & $0.8842$ & $0.9457$ & $0.9658$ & $0.9812$ & $0.9848$ & $0.9891$
    \end{tabular}
    \end{center}
\end{remark}

\subsection{Numerics for the biased model}
\label{supp: biased numerics}

\begin{remark}
For \Cref{fig: biased limit hist}, we do not generate $\pi_n$ itself. By \Cref{prop: biased multitype}, the counts $(Z_s(k))_{k \ge 0}$ form a Markov chain, and at each level the number of cycles of type $k$ that split is binomial. We sample this chain for the first $30$ levels, with one binomial draw per type at each level. The later levels only enter through the conditional mean
\[
\E[C(\pi_n) \mid \mathcal F_{30}] = \sum_{k \ge 0} Z_{30}(k)\, m_{n-30}(q_k),
\]
which we compute exactly from \eqref{eq: biased mean recursion}. Dividing by $m_n(q)$ gives the approximation to $C(\pi_n)/\E[C(\pi_n)]$ in the histograms, with $n = 500$ and $5 \cdot 10^4$ samples. For the values of $q$ shown, its mean-square error is at most about $2 \cdot 10^{-6}$.

For \Cref{fig: biased variance}, we compute $\E[Z_n]$ from \eqref{eq: biased type mean step} and sum the series of \Cref{cor: biased variance} over $n \le 400$. The terms decay geometrically in $n$, so the remaining terms are negligible.
\end{remark}

\bibliographystyle{plain}
\phantomsection
\addcontentsline{toc}{section}{References}
\bibliography{references}

\end{document}